\documentclass[a4paper,fleqn]{cas-sc}

\usepackage[numbers,sort&compress]{natbib}

\usepackage{algorithm}
\usepackage{algpseudocode}

\usepackage{subcaption} 

\newsavebox{\zoomLeftBox}
\newsavebox{\zoomTopBox}
\newsavebox{\zoomBottomBox}

\def\tsc#1{\csdef{#1}{\textsc{\lowercase{#1}}\xspace}}
\tsc{WGM}
\tsc{QE}

\newtheorem{spectraltheorem}{Theorem}

\begin{document}
\let\WriteBookmarks\relax
\def\floatpagepagefraction{1}
\def\textpagefraction{.001}

\shorttitle{Algebraically Monolithic Methods for Mixed Solid Mechanics}    

\shortauthors{A. Mullen-Hales, P. Castrillo and P. Cardiff} 

\title [mode = title]{Mixed Pressure--Displacement Finite-Volume Solid Mechanics: Algebraically Monolithic Formulations with Generalised Pressure Stabilisation and Jacobian-Free Newton--Krylov Solution}  

\author[1]{Aaron Mullen-Hales}[orcid=0009-0001-6407-1997]\credit{Investigation, Conceptualization, Methodology, Software, Formal analysis, Validation, Visualization, Writing -- original draft, Writing -- review \& editing}

\author[1,2]{Pablo Castrillo}[orcid=0000-0002-1253-745X]
\cormark[1]
\ead{pablo.castrillo@ucd.ie, pabloc@fing.edu.uy}
\credit{Conceptualization, Supervision, Methodology, Formal analysis, Visualization, Writing -- review \& editing}

\author[1]{Philip Cardiff}[orcid=0000-0002-4824-427X]
\credit{Project administration, Funding acquisition, Resources, Conceptualization, Supervision, Methodology, Software, Formal analysis, Writing -- review \& editing}

\affiliation[1]{
	organization={School of Mechanical and Materials Engineering, University College Dublin},
	addressline={Belfield},
	city={Dublin},
	postcode={D04 V1W8},
	country={Ireland}
}

\affiliation[2]{
	organization={Instituto de Estructuras y Transporte, Facultad de Ingeniería, Universidad de la República}, 
	addressline={Julio Herrera Y Reissig 565},
	city={Montevideo},
	postcode={11300},
	country={Uruguay}
}

\cortext[1]{Corresponding author}

\begin{abstract}
Cell-centred mixed pressure--displacement  finite-volume formulations require suitable stabilisation when applied to nearly incompressible solids.
This work develops an algebraically monolithic formulation for nonlinear solid mechanics and a generalised pressure-stabilisation framework based on repeated Laplacian operators. 
The coupled nonlinear residual is solved using a Jacobian-free Newton--Krylov method with a compact block-structured preconditioner. 
A Cartesian Fourier analysis distinguishes differential order, coefficient scaling and spectral selectivity. Reference normalisation enables comparisons at a common grid-scale response, and a spectral crossover theorem characterises the relative responses of coupled and directionally split operators. For a fixed full-checkerboard response, increasing the
coupled operator order reduces its response to every other non-constant mode.
A periodic verification test reproduces the analytical eigenvalues and eigenmode responses with relative errors below $10^{-10}$. 
A manufactured-solution study on regular and irregular meshes demonstrates approximately second-order convergence of the root-mean-square displacement error on all three mesh families, while pressure exhibits near-second-order convergence in the root-mean-square error on regular meshes.
Cook's membrane calculations show that coarse-mesh sensitivity depends on both pressure and momentum stabilisation, with the $m=2$ (sixth differential order) pressure operator showing comparatively low sensitivity over the tested range.
Finite-strain benchmarks extend the assessment to hyperelasticity, anisotropy and active contraction at finite bulk moduli.
The results establish a verified monolithic mixed finite-volume formulation and a spectral basis for comparing pressure-stabilisation operators in nonlinear solid mechanics.
\end{abstract}


\maketitle

\section{Introduction}\label{sec:introduction}

Near-incompressibility remains a major source of numerical difficulty in large-strain solid mechanics, often leading to volumetric locking, poor nonlinear convergence, and strong sensitivity to solver choices \citep{Whiteley2017}. In finite-volume formulations, these challenges are commonly addressed by combining mixed pressure--displacement  formulations with stabilisation techniques \citep{Bijelonja2005a}. However, fully implicit, algebraically monolithic treatments of mixed finite-volume formulations remain comparatively underexplored, particularly with respect to the role of stabilisation and its interaction with the nonlinear solution methodology.

This work introduces a generalised pressure-stabilisation framework based on repeated Laplacian operators within an algebraically monolithic mixed pressure--displacement  cell-centred finite-volume formulation. The coupled nonlinear system is solved using a Jacobian-free Newton--Krylov (JFNK) method.

Many early finite-volume formulations for solid mechanics were, at least implicitly, mixed pressure--displacement  formulations, reflecting their direct ancestry in computational fluid dynamics. As noted by Spalding and co-workers, the governing equations for solid displacement bear strong formal similarities to those for fluid velocity, such that an existing SIMPLE-type finite-volume fluid solver \citep{Caretto1973} could be adapted to solid mechanics with relatively minor modifications.
In this framework, convection terms are eliminated by operating in the low-Reynolds-number limit. Volumetric dilation is treated analogously to a mass-source error in the continuity equation, while displacement is assumed to be linearly related to pressure.
Pressure can therefore be treated as an independent volumetric variable and, in the incompressible limit, as a Lagrange multiplier enforcing volume preservation \citep{Bukhari1990, Bukhari1991, Spalding1993, Spalding2002}.
This philosophy was embodied explicitly in early versions of the PHOENICS finite-volume code, of which Spalding was a principal architect. The release notes for PHOENICS version 1.5 (1989--1990) \citep{PHOENICSv15} document the introduction of a Lagrangian formulation for a distorting medium, attributed to Spalding and Qin, and note its application to the distortion of solids under impact. These early developments demonstrate that mixed pressure--displacement  formulations arose naturally within finite-volume solid mechanics as a consequence of CFD-based solution strategies, albeit typically within structured or staggered grid frameworks.

Contemporary work followed similar lines. For example, Henry and Collins \citep{Henry1993b} introduced a mixed finite-volume formulation for incompressible linear elasticity in transient, axisymmetric analyses of arterial walls, again exploiting pressure as an independent variable to enforce incompressibility. Subsequently, Wheel \citep{Wheel1999a} generalised this class of mixed finite-volume formulations to unstructured two-dimensional grids, storing displacements at cell centres and pressures at face centres, thereby extending mixed finite-volume solid mechanics beyond regular grid topologies. As in prior staggered-grid CFD formulations, storing displacements (or velocities) and pressures at different grid locations can suppress the classical collocated checkerboard mode without an additional pressure-stabilisation term. While these approaches demonstrated the effectiveness of mixed formulations for alleviating volumetric locking, they were generally restricted to small-strain linear elasticity and relied on segregated or SIMPLE-type solution strategies.

In the late 1990s and early 2000s, fully cell-centred mixed pressure--displacement  finite-volume formulations were proposed for solid-mechanics applications, including incompressible linear elasticity and large-strain hyperelasticity \citep{Greenshields1999b, Greenshields2005, Bijelonja2005a, Bijelonja2006, Giannopapa2004b, Giannopapa2008}. \citet{Greenshields1999b} proposed a unified solution formulation for fluids and solids, where the solid was described in terms of unknown velocities and pressures at the cell centres. The proposed solution algorithm was based on the segregated SIMPLE-type algorithm, and a pressure-weighted Rhie--Chow-type \citep{Rhie1983} stabilisation approach was applied in the pressure equation. A closely related approach was employed by \citet{Giannopapa2004b, Giannopapa2008}. Bijelonja et al.\ \citep{Bijelonja2005a, Bijelonja2006} proposed a variant of this cell-centred approach, which they generalised to finite-strain problems, where the unknowns were displacement and pressure, and once again a SIMPLE-type solution algorithm was combined with a Rhie--Chow-type stabilisation. More recently, a similar mixed segregated formulation has been applied to metal-forming problems by \citet{Whelan2025}, where large isochoric plastic strains require special treatment of the hydrostatic pressure calculation, and to thermoelasticity by \citet{Bijelonja2017}. Mixed Eulerian approaches more closely related to fluid-mechanics solvers have also been proposed, for example, for metal extrusion by \citet{Basic2005}.

Beyond the classic segregated SIMPLE-type algorithms, \citet{Horvat2025} recently proposed a block-coupled cell-centred formulation for incompressible solid mechanics, in which pressure and displacement unknowns are assembled into a single block-structured linear system. In their approach, pressure--displacement  coupling is treated implicitly at the matrix level, with improved convergence rates and robustness reported relative to segregated approaches. Nonetheless, the nonlinear solution strategy remains based on SIMPLE-type iterations, and the formulation is restricted to (near-)incompressible materials by imposing an incompressible continuity equation. In addition to implicit-type finite-volume approaches, significant progress has been made in the development of explicit mixed formulations. \citet{Lee2013} proposed an explicit cell-centred formulation suitable for near-incompressibility, where the primary unknowns were momentum and the deformation gradient. \citet{Aguirre2014} proposed a similar approach based on a vertex-centred grid arrangement, and later \citet{Haider2017} and \citet{Hassan2019} extended the approach to include additional unknowns, such as the determinant of the deformation gradient, to better address incompressibility. While work to date has demonstrated the breadth of mixed finite-volume approaches, existing formulations generally rely on explicit, segregated, or partially coupled solution strategies rather than fully implicit, algebraically monolithic Newton-based methods.

From the perspective of discretisation stability, collocated finite-volume formulations may admit spurious zero-energy modes. In cell-centred finite-volume solid-mechanics formulations, these modes may manifest as checkerboard-type oscillations in the displacement or pressure fields, particularly as the incompressible limit is approached. To mitigate such behaviour, a variety of stabilisation techniques have been proposed in the finite-volume literature. In implicit cell-centred formulations derived from the work of Demird\v{z}i\'{c} and co-workers \citep{Demirdzic1988, Demirdzic1994a}, the difference between a small- and a large-stencil Laplacian (diffusion) term is added to the momentum equation to suppress such instabilities. Such a damping term decays at a second-order rate as the mesh is refined and therefore does not affect the second-order accuracy of the overall solution procedure. Related forms of numerical dissipation are widely used in finite-volume methods for fluid dynamics, including Godunov-type upwinding \citep{Trangenstein1991}, Jameson--Schmidt--Turkel dissipation \citep{Jameson1981}, and $\alpha$-scheme stabilisation \citep{Nishikawa2010}.

For mixed finite-volume solid-mechanics formulations, many of the approaches described above (e.g., \citep{Greenshields1999b, Greenshields2005, Bijelonja2005a, Bijelonja2006, Giannopapa2004b, Giannopapa2008, Bijelonja2017, Horvat2025}) follow a stabilisation approach stemming from the work of \citet{Rhie1983}. Rhie--Chow-type approaches use the semi-discrete momentum equation to construct the pressure equation from velocities (or displacements) interpolated to the cell faces, and have sometimes been referred to as \emph{pressure-weighted interpolation} \citep{Wesseling2001}. An alternative class of methods introduces explicit artificial pressure terms into the continuity equation, most commonly in the form of artificial elliptic Laplacian-type terms \citep{Oosterlee2006}. \citet{Oosterlee2006} demonstrated that Laplacian-type pressure stabilisation provides a unifying framework for a broad class of pressure-weighted interpolation and flux-based stabilisation techniques used in engineering practice. Despite their widespread use, the behaviour of different pressure-stabilisation strategies within fully implicit, algebraically monolithic mixed pressure--displacement  finite-volume formulations for solid mechanics has not been systematically examined, particularly with regard to spectral selectivity, accuracy, mesh convergence, and sensitivity to stabilisation magnitude. In addition, stabilisation and solution methodology are not always clearly separated in existing mixed finite-volume formulations, which can obscure both the discrete modes targeted by the stabilisation and its influence on accuracy and robustness.

As evident above, implicit cell-centred mixed formulations for solid mechanics are predominantly based on segregated SIMPLE-type solution algorithms. An alternative route to an algebraically monolithic treatment is provided by Jacobian-free Newton--Krylov methods. JFNK methods approximate Jacobian-vector products through finite-difference evaluations of the nonlinear residual, thereby enabling Newton-type solution without requiring explicit assembly of the exact Jacobian. Within finite-volume solid mechanics, JFNK methods have recently been shown to improve robustness and convergence relative to conventional segregated solvers while remaining compatible with compact-stencil cell-centred finite-volume discretisations \citep{Cardiff2026}, and have subsequently been extended to higher-order formulations \citep{Batistic2026}. These properties make JFNK a convenient solution strategy for the algebraically monolithic mixed formulation considered here, since the exact coupled Jacobian need not be assembled explicitly. Existing JFNK applications in finite-volume solid mechanics have, however, primarily considered displacement-based formulations rather than mixed pressure--displacement  systems.

The present work develops an algebraically monolithic cell-centred mixed pressure--displacement  finite-volume formulation for nonlinear solid mechanics, in which the displacement and pressure equations are combined within a single nonlinear residual. A central contribution is the systematic formulation, normalisation, and assessment of a family of repeated-Laplacian pressure filters within an algebraically monolithic mixed finite-volume residual. The framework encompasses second-, fourth-, sixth-, and higher-order operators within a common formulation and allows their spectral behaviour and numerical influence to be examined systematically. Particular emphasis is placed on separating the stabilisation mechanism from the nonlinear solution methodology so that its effects on accuracy, mesh convergence, and robustness can be assessed independently. The resulting algebraically monolithic system is solved using a Jacobian-free Newton--Krylov method together with a compact block-structured preconditioner, avoiding assembly of the exact coupled Jacobian. The formulation is assessed across linear and nonlinear problems ranging from compressible to strongly near-incompressible behaviour, including large-deformation, anisotropic material, and active contraction responses. Through these developments, the work provides a unified algebraic framework in which mixed finite-volume discretisation, pressure stabilisation, and nonlinear solution can be treated as distinct but compatible components.

The remainder of the paper is organised as follows. Section~\ref{sec:Mathematical_Model} introduces the governing equations and constitutive models. Section~\ref{sec:fin_vol_disc} develops the finite-volume discretisation, pressure stabilisation and spectral comparison. Section~\ref{sec:solution_strategy} describes the JFNK solution method and preconditioning strategy. Section~\ref{sec:benchmarks} presents the Fourier verification, manufactured-solution study and solid-mechanics benchmarks. Section~\ref{sec:conclusions} summarises the findings. The appendices provide the Fourier derivations and theorem proof, Jacobian linearisations, manufactured source terms and supplementary stabilisation-sensitivity results.

\section{Mathematical Model}\label{sec:Mathematical_Model}

This section presents the continuum model on which the finite-volume formulation of Section~\ref{sec:fin_vol_disc} is built. The balance of linear momentum is written in a total Lagrangian form, and the Cauchy stress is split into a deviatoric part, supplied by the constitutive law, and a volumetric part, represented by an independent pressure field. The pressure is related to the volume change through a volumetric constitutive relation, which gives the mixed pressure--displacement  system that is discretised and stabilised in the following sections. The small-strain limit of these equations, which underlies the linear benchmarks and the stabilisation analysis, is also given. The section closes with the three constitutive laws used in the benchmarks: linear elastic, neo-Hookean and Guccione-type transversely isotropic hyperelastic.

\subsection{Governing Equations}

In this work, the deformation of a continuum body $\Omega_{0} \subset \mathbb{R}^3$, bounded by the surface $\Gamma_{0}$ in the reference configuration, is considered. A total Lagrangian formulation of the conservation of linear momentum is adopted, in which all quantities are expressed with respect to the reference configuration, indicated by the subscript $(\bullet)_0$. The integral governing equations presented below are understood to hold over arbitrary admissible subdomains of the reference body. In Section~\ref{sec:fin_vol_disc}, these equations are applied to individual finite-volume control volumes. In its standard Lagrangian form, the integral balance of linear momentum is written in terms of the first Piola--Kirchhoff stress tensor $\boldsymbol{P}$ as:
\begin{equation}
	\int_{\Omega_{0}} \rho_{0}\frac{\partial^{2}\boldsymbol{u}}{\partial t^{2}}\, \mathrm{d}\Omega_{0}
	=
	\oint_{\Gamma_{0}} \boldsymbol{n}{_0}\cdot\boldsymbol{P}^{\mathrm{T}} \mathrm{d}\Gamma{_0}
	+
	\int_{\Omega_{0}} \boldsymbol{f}_\mathrm{b} \,\mathrm{d}\Omega{_0}.
\end{equation}
Using the Nanson transformation $\boldsymbol{n}\,\mathrm{d}\Gamma = J\,\boldsymbol{F}^{-\mathrm{T}}\cdot\boldsymbol{n}_{0}\,\mathrm{d}\Gamma_{0}$, the relation between the first Piola--Kirchhoff stress tensor and the Cauchy stress tensor is obtained:
\begin{equation}
	\label{eq:Nanson}
	\boldsymbol{P} = J\boldsymbol{\sigma}\boldsymbol{F}^{-\mathrm{T}}.
\end{equation}
Substituting this stress transformation into the balance of linear momentum gives:
\begin{equation}
	\int_{\Omega_{0}} \rho_{0}\frac{\partial^{2}\boldsymbol{u}}{\partial t^{2}} \ \mathrm{d}\Omega_{0}
	=
	\oint_{\Gamma_{0}}
	\left(J\boldsymbol{F}^{-\mathrm{T}}\cdot\boldsymbol{n}_{0}\right)
	\cdot\boldsymbol{\sigma}
	\;\mathrm{d}\Gamma_{0}
	+
	\int_{\Omega_{0}} \boldsymbol{f}_\mathrm{b} \ \mathrm{d}\Omega_{0},
\end{equation}
where $\boldsymbol{u}$ is the displacement field, $t$ denotes time, $\rho_{0}$ is the density in the reference configuration, $\boldsymbol{\sigma}$ is the Cauchy stress tensor, $\boldsymbol{F}$ is the deformation gradient, $J = \det(\boldsymbol{F})$, $\boldsymbol{f}_\mathrm{b}$ is a body force per unit reference volume and $\boldsymbol{n}_{0}$  is the outward unit normal to the boundary $\Gamma_0$. Consistent with the OpenFOAM \cite{Weller1998} convention, the deformation gradient is defined as:
\begin{equation}
	\boldsymbol{F} = \boldsymbol{I} + \left(\nabla_{0}\boldsymbol{u}\right)^{\mathrm{T}},
	\quad \text{i.e.} \quad F_{iJ} = \delta_{iJ} + \frac{\partial u_i}{\partial X_J}.
\end{equation}

The Cauchy stress tensor may be decomposed into deviatoric and volumetric components as:
\begin{equation}
	\label{eq:stress_decomposition}
	\boldsymbol{\sigma} = \boldsymbol{\sigma}_{\mathrm{dev}} - p\boldsymbol{I},
\end{equation}
where $p$ denotes the pressure associated with the volumetric, or spherical, component of the stress, taken here to be positive in compression, and $\boldsymbol{\sigma}_{\mathrm{dev}}$ denotes the deviatoric, or distortional, stress contribution supplied by the constitutive model. This decomposition separates the stress contribution associated with changes in shape from the volumetric contribution associated with changes in volume. Such a decomposition is commonly used in formulations for nearly incompressible materials \citep{Holzapfel2000}. In the mixed pressure--displacement  formulation adopted here, $p$ is introduced as an independent unknown associated with the volumetric response, while the constitutive law supplies $\boldsymbol{\sigma}_{\mathrm{dev}}$. Substituting the above decomposition into the total Lagrangian momentum equation yields:
\begin{equation}
	\label{eq:momentumMixedTL}
	\int_{\Omega_{0}} \rho_{0}\frac{\partial^{2}\boldsymbol{u}}{\partial t^{2}} \, \mathrm{d}\Omega_{0}
	=
	\oint_{\Gamma_{0}} \left( J \boldsymbol{F}^{-\mathrm{T}}\cdot \boldsymbol{n}_{0} \right)
	\cdot \left( \boldsymbol{\sigma}_{\mathrm{dev}} - p\boldsymbol{I} \right)\, \mathrm{d}\Gamma_{0}
	+
	\int_{\Omega_{0}} \boldsymbol{f}_\mathrm{b}\, \mathrm{d}\Omega_{0}.
\end{equation}

The pressure is obtained from the volumetric constitutive relation:
\begin{equation}
	\label{eq:pressureEqn}
	\frac{p}{\kappa} + \frac{J^2-1}{2J} = 0,
\end{equation}
where $\kappa$ is the bulk modulus. This pressure-volume relation follows from the volumetric strain-energy function:
\begin{equation}
	W_{\mathrm{vol}}(J) = \frac{\kappa}{4}\left(J^2-1-2\ln J\right),
\end{equation}
with $p=-\partial W_{\mathrm{vol}}/\partial J$ under the convention that pressure is positive in compression.
Integrating Eq.~\eqref{eq:pressureEqn} over the reference configuration gives:
\begin{equation}
	\int_{\Omega_0}
	\left(
	\frac{p}{\kappa}
	+
	\frac{J^2-1}{2J}
	\right)
	\mathrm{d}\Omega_0
	=
	0.
\end{equation}

In the incompressible limit ($\kappa\to\infty$, equivalently $1/\kappa\to 0$), the volumetric relation reduces to $(J^2-1)/(2J)=0$. For an admissible, orientation-preserving deformation with $J>0$, this implies $J=1$, and the pressure acts as a Lagrange multiplier enforcing volume preservation. For nearly incompressible materials, this limit is approached numerically using a large but finite bulk modulus, and $\kappa$ can be viewed as a penalty stiffness.

For small-strain problems, the deformation gradient satisfies $\boldsymbol{F}\approx\boldsymbol{I}$ and the traction transformation $J\boldsymbol{F}^{-\mathrm{T}}$ reduces to the identity tensor. Furthermore, the small-strain limit gives:
\begin{equation}
	\frac{J^2-1}{2J}
	\approx
	J-1
	\approx
	\nabla_0\cdot\boldsymbol{u},
\end{equation}
so that the governing equations reduce to:
\begin{equation}
	\label{eq:integralFormMomentumn}
	\int_{\Omega_{0}} \rho_{0}\frac{\partial ^{2} \boldsymbol{u}}{\partial t^{2}}\, \mathrm{d}\Omega_{0} =
	\oint_{\Gamma_{0}} \boldsymbol{n}_{0} \cdot \left( \boldsymbol{\sigma}_{\mathrm{dev}} - p \boldsymbol{I}\right)\, \mathrm{d}\Gamma_{0}
	+
	\int_{\Omega_{0}} \boldsymbol{f}_\mathrm{b}\, \mathrm{d}\Omega_{0},
\end{equation}
with the small-strain pressure response:
\begin{equation}
	\label{eq:pressureEqnSmallStrain}
	\frac{p}{\kappa} + \nabla_{0} \cdot \boldsymbol{u} = 0.
\end{equation}

The mathematical model is completed by prescribing appropriate boundary and initial conditions. Boundary conditions are prescribed on $\Gamma_0$ in the form of displacement (Dirichlet), traction (Neumann), or symmetry conditions.
For transient simulations, initial conditions for the displacement and velocity fields are prescribed. For quasi-static problems, inertial effects are neglected, and the solution is computed as a sequence of equilibrium states.

\subsection{Constitutive Laws}

The constitutive response defines the relationship between deformation and the deviatoric component of the Cauchy stress tensor. In the present mixed formulation, the constitutive models provide the distortional stress response, while the volumetric contribution is represented independently through the pressure variable and Eq.~\eqref{eq:pressureEqn}. Three constitutive models are considered in the benchmark problems: 1) a linear elastic (Hookean) model; 2) a neo-Hookean hyperelastic model; and 3) a Guccione-type exponential hyperelastic model.

\subsubsection{Linear elastic model}

For small-strain problems, the constitutively supplied deviatoric stress contribution is obtained from the linear elastic constitutive relation:
\begin{equation}
	\boldsymbol{\sigma}_{\mathrm{dev}}
	= 2\mu \, \mathrm{dev}[\boldsymbol{\epsilon}],
\end{equation}
where $\mu$ is the shear modulus, $\boldsymbol{\epsilon}$ is the infinitesimal strain tensor and $\mathrm{dev}[\bullet]$ denotes the deviatoric operator:
\begin{equation}
	\boldsymbol{\epsilon}
	=
	\frac{1}{2}
	\left(
	\nabla_{0} \boldsymbol{u}
	+
	\nabla_{0} \boldsymbol{u}^{\mathrm{T}}
	\right)\quad\text{and}\quad \mathrm{dev}[\bullet]
	=
	\bullet-\frac{1}{3}\mathrm{tr}[\bullet]\,\boldsymbol{I},
\end{equation}
with $\mathrm{tr}[\bullet]$ the trace operator. The deviatoric operator is always applied to the three-dimensional tensor: the two-dimensional benchmarks are plane strain, so the out-of-plane strain is zero and the out-of-plane stress follows from the same three-dimensional relation. No plane-stress cases are considered. For isotropic linear elasticity, the shear and bulk moduli may be expressed in terms of Young's modulus $E$ and Poisson's ratio $\nu$ as:
\begin{equation}
	\mu = \frac{E}{2(1+\nu)},
	\quad
	\kappa = \frac{E}{3(1-2\nu)}.
\end{equation}
The full stress is recovered from $\boldsymbol{\sigma} = \boldsymbol{\sigma}_{\mathrm{dev}} - p\boldsymbol{I}$, where the pressure $p$ is determined from Eq.~\eqref{eq:pressureEqnSmallStrain}.

\subsubsection{Neo-Hookean hyperelastic model}
\label{sec:neoHookean}

For finite-deformation problems, a compressible neo-Hookean hyperelastic model is commonly written in terms of the isochoric (volume-preserving) left Cauchy--Green tensor $\overline{\boldsymbol{B}} = J^{-2/3}\boldsymbol{B}$, and defines the deviatoric Cauchy stress contribution as:
\begin{equation}
	\boldsymbol{\sigma}_{\mathrm{dev}}
	=
	\frac{\mu}{J}
	\left(
	\overline{\boldsymbol{B}} - \frac{1}{3}\mathrm{tr}\left[ \overline{\boldsymbol{B}}\right]  \boldsymbol{I}
	\right),
\end{equation}
where $\boldsymbol{B} = \boldsymbol{F}\boldsymbol{F}^{\mathrm{T}}$ is the left Cauchy--Green deformation tensor and $\mu$ is the shear modulus. The pressure term again provides the volumetric contribution to the total stress, with the volumetric response governed by Eq.~\eqref{eq:pressureEqn} using the same bulk modulus $\kappa$ as defined for the linear elastic model.

\subsubsection{Guccione-type cardiac material model}
\label{sec:guccione}

For the cardiac-mechanics benchmarks, a Guccione-type transversely isotropic hyperelastic model \citep{Guccione1991} is employed. Following \citet{Cardiff2026}, the Guccione strain-energy function is defined as:
\begin{equation}
	W =	\frac{C}{2} \left( \exp[Q] - 1	\right), \quad
	\text{with} \quad
	Q =	b_\mathrm{f} E_{\mathrm{ff}}^{2}
	+
	b_\mathrm{t}(E_{\mathrm{ss}}^{2} + E_{\mathrm{nn}}^{2} + 2E_{\mathrm{sn}}^{2})
	+
	2b_{\mathrm{fs}}(E_{\mathrm{fs}}^{2} + E_{\mathrm{fn}}^{2}),
\end{equation}
where $E_{ij}$ are components of the Green--Lagrange strain tensor expressed in the local fibre coordinate system (fibre, normal, and sheet directions), and $\exp[\bullet]$ denotes the exponential function. The stiffness parameter $C$ sets the overall stress scale, while $b_\mathrm{f}$ controls the fibre contribution, $b_\mathrm{t}$ controls the transverse contributions, and $b_{\mathrm{fs}}$ controls the fibre-transverse shear contributions. Where a shear modulus is required, in the momentum stabilisation (Section~\ref{sec:momentumStabilisation}) and the approximate Jacobian (Section~\ref{sec:preconditioner}), the averaged linearised shear modulus $\mu = C(b_\mathrm{f}+b_\mathrm{t}+b_{\mathrm{fs}})/6$ is used, which reduces to the small-strain shear modulus $Cb/2$ in the isotropic case $b_\mathrm{f}=b_\mathrm{t}=b_{\mathrm{fs}}=b$. This value is also used when quoting the bulk-modulus ratio $\kappa/\mu$ for the cardiac benchmarks.
The corresponding material stress is pushed forward to the current configuration. Within the present mixed formulation, only its deviatoric part is retained, while the spherical stress contribution is represented by the independent pressure variable \(p\). The resulting deviatoric Cauchy stress contribution is obtained as:
\begin{equation}
	\boldsymbol{\sigma}_{\mathrm{dev}}
	=
	\mathrm{dev}\!\left[
	\frac{1}{J}
	\boldsymbol{F}
	\frac{\partial W}{\partial \boldsymbol{E}}
	\boldsymbol{F}^{\mathrm{T}}
	\right],
\end{equation}
where $\boldsymbol{E} = \left(\boldsymbol{F}^{\mathrm{T}} \boldsymbol{F} - \boldsymbol{I} \right)/2$ is the Green--Lagrange strain.
The spherical contribution to the total stress is provided separately through the independent pressure variable $p$, governed by Eq.~\eqref{eq:pressureEqn}. Further implementation details for the invariant-based Guccione constitutive law used are given in \citet{Cardiff2026}, including the corresponding stress construction.

The same constitutive form is used for both isotropic and transversely isotropic cardiac benchmark cases. Isotropic behaviour is recovered when $b_\mathrm{f}=b_\mathrm{t}=b_{\mathrm{fs}}$, whereas unequal values of these parameters define the anisotropic response. The active-contraction benchmark additionally augments the passive Guccione response with an active stress contribution in the fibre direction, as described in Section~\ref{sec:active_contraction}.

\section{Finite-Volume Discretisation}
\label{sec:fin_vol_disc}

The governing equations are discretised using a cell-centred finite-volume method on the reference configuration.
The momentum balance and pressure equations are integrated over each control volume, and the resulting volume and surface contributions are evaluated using standard finite-volume approximations.

For notational clarity, the subscript $(\bullet)_0$ is omitted in subsequent developments, with all quantities understood to be defined with respect to the reference configuration unless otherwise stated.

\subsection{Solution Domain Discretisation}

The reference configuration $\Omega \subset \mathbb{R}^d$ is discretised into a set of non-overlapping polyhedral control volumes $\Omega_P$ such that:
\begin{equation}
\Omega = \bigcup_{P \in \mathcal{P}} \Omega_P ,
\end{equation}
where $\mathcal{P}$ denotes the set of control-volume indices. Each control volume $\Omega_P$ is associated with a unique cell-centred point $P$ located at the volume centroid $\boldsymbol{X}_P$. All primary unknowns are stored at the cell centres using a cell-centred arrangement. The deformed position of a cell-centred point is:
\begin{equation}
\boldsymbol{x}_P = \boldsymbol{X}_P + \boldsymbol{u}_P ,
\end{equation}
where $\boldsymbol{u}_P$ is the displacement at cell centre $P$.

The boundary $\Gamma_P$ of control volume $\Omega_P$ is composed of a set of planar faces $\mathcal{F}_P$. Internal faces are shared by neighbouring control volumes $P$ and $N$, while boundary faces lie on $\Gamma$ and are classified according to the imposed boundary conditions. We denote by $V_{P}$ the scalar volume of the control volume $\Omega_{P}$.

For transient problems, the solution is advanced in time using a time-marching procedure. In the present work, only quasi-static problems are considered and inertial effects are neglected. For dynamic problems, standard time-integration schemes, such as backward differentiation formulae \citep{Gear1971} or generalised-$\alpha$ methods \citep{ChungHulbert1993}, may be employed.

\subsection{Finite-volume discretisation of the momentum balance}

The governing momentum equation, Eq.~\eqref{eq:momentumMixedTL}, is evaluated for each control volume $\Omega_P$. Discretisation of the corresponding volume and surface integrals is described below.

\subsubsection{Volume Discretisation}

Cell-volume integrals are approximated using one-point quadrature at the volume centroid:
\begin{equation}
	\int_{\Omega_P} \phi \, \mathrm{d}\Omega \approx \phi_P V_P,
\end{equation}
where $\phi_P=\phi(\boldsymbol{X}_P)$ is the value at the cell centre.

In the momentum equation, Eq.~\eqref{eq:momentumMixedTL}, the body-force term is therefore discretised as:
\begin{equation}
	\int_{\Omega_P} \boldsymbol{f}_\mathrm{b} \, \mathrm{d}\Omega
	\approx
	\boldsymbol f_{\mathrm{b},P} V_P.
\end{equation}

If inertia effects were included, the inertial term (the left-hand side of Eq.~\eqref{eq:momentumMixedTL}) would be discretised in the same manner and combined with an appropriate time discretisation (e.g., BDF2 \citep{Gear1971}).

\subsubsection{Surface Discretisation}

The surface force contribution in Eq.~\eqref{eq:momentumMixedTL} is composed of two parts: a deviatoric stress contribution ($\boldsymbol{\sigma}_{\mathrm{dev}}$) and a pressure contribution ($p \boldsymbol{I}$). The discretisation of each contribution is described below.

Applying a one-point quadrature rule on each face $f \in \mathcal{F}_P$ gives:
\begin{align}
	\label{eq:SurfaceDisc}
	\oint_{\Gamma_P}
	\left(
	J \boldsymbol{F}^{-\mathrm{T}}\cdot\boldsymbol{n}
	\right)
	\cdot
	\boldsymbol{\sigma}_{\mathrm{dev}}
	\, \mathrm{d}\Gamma
	&=
	\displaystyle\sum_{f\in\mathcal{F}_P}
	\int_{\Gamma_f}
	\left(
	J \boldsymbol{F}^{-\mathrm{T}}\cdot\boldsymbol{n}
	\right)
	\cdot
	\boldsymbol{\sigma}_{\mathrm{dev}}
	\, \mathrm{d}\Gamma
	\notag, \\
	&\approx
	\displaystyle\sum_{f\in\mathcal{F}_P}
	\left[
	\left(
	J\boldsymbol{F}^{-\mathrm{T}}
	\right)_f
	\cdot
	\boldsymbol{\Gamma}_f
	\right]
	\cdot
	\left(\boldsymbol{\sigma}_{\mathrm{dev}}\right)_f ,
\end{align}
where $\boldsymbol{\Gamma}_f := \boldsymbol{n}_f |\Gamma_f|$ denotes the reference area vector of face $f$.

The tensor $\left(\boldsymbol{\sigma}_{\mathrm{dev}}\right)_f$ represents the deviatoric stress contribution at face $f$.
Cell-centred displacement gradients are reconstructed within each control volume and are used to evaluate the deformation gradient and constitutive stress at the cell centre. At internal faces ($\mathcal{F}^{\mathrm{int}}_P$), the required face quantities are obtained by interpolation or averaging from the adjacent cell-centred values:
\begin{equation}
	\left(\boldsymbol{\sigma}_{\mathrm{dev}}\right)_f
	=
	w_f\,\left(\boldsymbol{\sigma}_{\mathrm{dev}}\right)_P
	+
	(1-w_f)\,\left(\boldsymbol{\sigma}_{\mathrm{dev}}\right)_N ,
\end{equation}
where $w_f$ is the interpolation weight associated with face $f$ and $N$ denotes the neighbouring cell. The geometric quantity $\left(J\boldsymbol{F}^{-\mathrm{T}}\right)_f$ is interpolated to the face in an analogous manner.

At boundary faces where displacement is prescribed ($\mathcal{F}_P^{\mathrm{disp}}$), the adjacent cell-centre values of $J$, $\boldsymbol{F}$, and $\boldsymbol{\sigma}_{\mathrm{dev}}$ are used in place of the face value. For symmetry-plane faces ($\mathcal{F}_P^{\mathrm{symm}}$), the average of the adjacent cell-centre value and its mirror reflection is used.
At boundary faces where traction is prescribed ($\mathcal{F}_P^{\mathrm{trac}}$), the complete stress-derived face-force contribution $\left[\left( J\boldsymbol{F}^{-\mathrm{T}} \right)_f \cdot \boldsymbol{\Gamma}_f \right] \cdot \left[\left(\boldsymbol{\sigma}_{\mathrm{dev}}\right)_f - p_f\boldsymbol{I}\right]$ is replaced with $\left| \left( J\boldsymbol{F}^{-\mathrm{T}} \right)_f \cdot \boldsymbol{\Gamma}_f \right| \, \bar{\boldsymbol{T}}_f$, where $\bar{\boldsymbol{T}}_f$ is the prescribed total Cauchy traction at the face. Consequently, the prescribed total traction replaces
both the deviatoric and pressure contributions to the face force, and no additional pressure term is assembled on faces belonging to $\mathcal{F}_P^{\mathrm{trac}}$. This treatment does not remove the influence of the pressure unknown on the boundary-value problem, since the prescribed total traction constrains the hydrostatic stress level through the momentum balance. See \citet{Cardiff2026} for further details on the inclusion of boundary-face surface-term contributions.

On faces where traction is not prescribed, the pressure contribution associated with the isotropic stress term $-p\,\boldsymbol{I}$ is discretised in an analogous manner. Applying one-point quadrature on each face gives:
\begin{equation}
	\label{eq:pressureSurfaceDisc}
	\sum_{f\in\mathcal{F}_P\setminus\mathcal{F}_P^{\mathrm{trac}}}
	\int_{\Gamma_f}
	\left(
	J\boldsymbol{F}^{-\mathrm{T}}\cdot\boldsymbol{n}
	\right)
	\cdot(-p\boldsymbol{I})
	\,\mathrm{d}\Gamma
	\approx
	-\sum_{f\in\mathcal{F}_P\setminus\mathcal{F}_P^{\mathrm{trac}}}
	p_f
	\left[
	\left(J\boldsymbol{F}^{-\mathrm{T}}\right)_f
	\cdot\boldsymbol{\Gamma}_f
	\right],
\end{equation}
where $p_f$ denotes the pressure interpolated to face $f$.

In the present formulation, pressure is incorporated into the Cauchy stress as $\boldsymbol{\sigma}=\boldsymbol{\sigma}_{\mathrm{dev}} - p\,\boldsymbol{I}$, and the momentum residual is assembled from the divergence of the corresponding face force. Consequently, the pressure contribution enters the discrete equations through the face traction in the same manner as the deviatoric stress.
This formulation is consistent with the identity $\nabla \cdot (-p\,\boldsymbol{I}) = -\nabla p$, although in the present discretisation the pressure contribution is evaluated through the surface traction rather than an explicit cell-centred gradient operator.

Where required, the displacement and pressure gradients, $(\nabla\boldsymbol{u})_P$ and $(\nabla p)_P$, are evaluated at cell centres using a least-squares reconstruction \citep{Cardiff2026}. For a generic cell-centred scalar field $\phi$, this reconstruction may be written as:
\begin{equation}
	\label{eq:leastSquaresGradient}
	(\nabla\phi)_P
	=
	\sum_{f\in\mathcal{F}_P}
	\boldsymbol{a}_{Pf}
	\left(
	\phi_{N_f}-\phi_P
	\right),
\end{equation}
where $\boldsymbol{a}_{Pf}$ denotes the corresponding geometric least-squares coefficient; boundary contributions are treated according to the prescribed boundary condition. The same reconstruction is applied component-wise to the displacement field. The deformation gradient $\boldsymbol{F}$ is subsequently obtained from the reconstructed displacement gradient.

\subsubsection{Stabilised momentum equation}
\label{sec:momentumStabilisation}

The preceding approximations provide a nominally second-order discretisation under appropriate mesh regularity and solution-smoothness assumptions.
However, cell-centred discretisations may admit spurious zero-energy checkerboard-type modes. To suppress these modes, the momentum equation is stabilised through the addition of a momentum-stabilisation term as follows:
\begin{equation}
	\label{eq:momentumMixedTLStabilised}
	\rho_P
	\left(
	\frac{\partial^{2}\boldsymbol{u}}{\partial t^{2}}
	\right)_P
	V_P
	-
	\left(
	\sum_{f\in\mathcal{F}_P}
	\left[
	\left(
	J\boldsymbol{F}^{-\mathrm{T}}
	\right)_f
	\cdot
	\boldsymbol{\Gamma}_f
	\right]
	\cdot
	\left[
	\left(\boldsymbol{\sigma}_{\mathrm{dev}}\right)_f
	-
	p_f\boldsymbol{I}
	\right]
	+
	\boldsymbol{f}_{\mathrm{b},P}V_P
	+
	\boldsymbol{\mathcal{D}}_P
	\right)
	=
	0.
\end{equation}

In the present work, $\boldsymbol{\mathcal{D}}_P$ is the Rhie--Chow-type difference-of-stencils momentum stabilisation described by \citet{Cardiff2026}. At each face, the stabilisation is constructed from the difference between a compact approximation of the face-normal displacement gradient and a wider-stencil approximation obtained from the reconstructed cell-centred displacement gradient:
\begin{equation}
	\label{eq:momentumStabilisationFace}
	\boldsymbol{\phi}^{u}_f
	=
	s_{\mathrm{m}}
	\left[
	\left(\nabla_n\boldsymbol{u}\right)^{\mathrm{c}}_f
	-
	\boldsymbol{n}_f\cdot
	\left(\nabla\boldsymbol{u}\right)^{\mathrm{w}}_f
	\right],
\end{equation}
where the superscripts $\mathrm{c}$ and $\mathrm{w}$ denote the compact- and wider-stencil approximations, respectively. For an internal face, the compact approximation is the non-orthogonal-corrected two-point gradient, $\left(\nabla_n\boldsymbol{u}\right)^{\mathrm{c}}_f =\hat{\delta}_f(\boldsymbol{u}_{N_f}-\boldsymbol{u}_P)+\boldsymbol{k}_f\cdot\left(\nabla\boldsymbol{u}\right)^{\mathrm{w}}_f$, where $\hat{\delta}_f=(\boldsymbol{n}_f\cdot\boldsymbol{d}_f)^{-1}$, $\boldsymbol{d}_f=\boldsymbol{X}_{N_f}-\boldsymbol{X}_P$ connects the centroids of the adjacent cells, $\boldsymbol{n}_f$ is the outward unit face normal and $\boldsymbol{k}_f=\boldsymbol{n}_f-\hat{\delta}_f\boldsymbol{d}_f$ is the non-orthogonal correction vector, which vanishes on orthogonal meshes, while $\left(\nabla\boldsymbol{u}\right)^{\mathrm{w}}_f$ is obtained by interpolation of the reconstructed gradients from the adjacent cells.

The corresponding extensive cell-centred momentum-stabilisation contribution is:
\begin{equation}
	\label{eq:momentumStabilisation}
	\boldsymbol{\mathcal{D}}_P
	=
	\sum_{f\in\mathcal{F}_P\setminus\mathcal{F}_P^{\mathrm{trac}}}
	A_f^{\mathrm{cur}}\,
	K_f^{\mathrm{imp}}\,
	\boldsymbol{\phi}^{u}_f,
\end{equation}
where
$A_f^{\mathrm{cur}}
=
\left|
\left(J\boldsymbol{F}^{-\mathrm{T}}\right)_f
\cdot\boldsymbol{\Gamma}_f
\right|$
is the current face area and $K_f^{\mathrm{imp}}$ is the face-interpolated implicit stiffness coefficient. Although $\boldsymbol{\phi}^{u}_f$ is constructed using reference-mesh geometry, the implementation adds this correction to the face traction before multiplication by the current face-area magnitude $A_f^{\mathrm{cur}}$. For the mixed pressure--displacement  formulation considered here, $K^{\mathrm{imp}}=2\mu$.

At prescribed-displacement faces, the compact contribution is evaluated using the prescribed face displacement and the wider-stencil contribution uses the adjacent reconstructed displacement gradient. At symmetry faces, the corresponding mirror-reflected displacement and gradient values are used. No momentum-stabilisation contribution is retained on prescribed-traction faces, for which the complete face force is replaced by the prescribed traction contribution.

The parameter $s_{\mathrm{m}}>0$ is a dimensionless, user-defined global scale factor controlling the magnitude of the momentum stabilisation. Its value is fixed within each simulation, although different values are employed for the benchmark configurations considered below. Since $s_{\mathrm{m}}$ and the displacement-gradient difference are dimensionless, $K_f^{\mathrm{imp}}$ has dimensions of stress and $A_f^{\mathrm{cur}}$ has dimensions of area, such that $\boldsymbol{\mathcal{D}}_P$ has dimensions of force, consistent with Eq.~\eqref{eq:momentumMixedTLStabilised}. At internal faces, the compact- and wider-stencil
face-normal gradient approximations coincide for an affine displacement field whenever the reconstructed gradient is exact, on orthogonal and non-orthogonal meshes alike, because the non-orthogonal correction is built from the same reconstructed gradient. For sufficiently smooth displacement fields on regular orthogonal meshes, their difference decreases at a second-order rate under mesh refinement \citep{Cardiff2026}, while providing damping of unresolved grid-scale displacement modes.

\subsection{Finite-volume discretisation of the pressure equation}

Like the momentum equation, the pressure equation, Eq.~\eqref{eq:pressureEqn}, is integrated over each control volume $\Omega_P$. Using the volumetric relation introduced in Eq.~\eqref{eq:pressureEqn}, the volume integral is evaluated using midpoint quadrature as:
\begin{equation}
	\label{eq:pressureDiscrete}
	\int_{\Omega_P}
	\left[
	\frac{p}{\kappa}
	+
	\frac{J^2-1}{2J}
	\right]
	\,\mathrm{d}\Omega
	\approx
	\left[
	\frac{p_P}{\kappa_P}
	+
	\frac{J_P^2-1}{2J_P}
	\right]
	V_P.
\end{equation}

\subsubsection{Stabilised pressure equation}
\label{sec:pressureStabilisation}

Similar to the momentum equation, a stabilisation term is added to the pressure equation to suppress spurious zero-energy checkerboard-type oscillations that may arise when displacement and pressure are stored at the same cell centres near the incompressible regime. For algebraic assembly, the negative of the volumetric constitutive relation is used, while the stabilisation contribution is added to the residual. The stabilised discrete pressure residual therefore takes the form:
\begin{equation}
	\label{eq:pressureEqnStabilised}
	-
	\left[
	\frac{p_P}{\kappa_P}
	+
	\frac{J_P^2-1}{2J_P}
	\right]
	V_P
	+
	\mathcal{S}_P
	=
	0,
\end{equation}
where the stabilisation contribution per unit volume, $\mathcal{S}_P/V_P$, should (i) vanish under mesh refinement for fixed sufficiently smooth pressure fields without introducing a truncation term of lower order than the nominal second-order discretisation, and (ii) selectively penalise high-wavenumber pressure modes. Dividing Eq.~\eqref{eq:pressureEqnStabilised} by $V_P$ gives:
\begin{equation}
	\label{eq:pressureEqnStabilisedIntensive}
	-
	\frac{p_P}{\kappa_P}
	-
	\frac{J_P^2-1}{2J_P}
	+
	\frac{\mathcal{S}_P}{V_P}
	=
	0.
\end{equation}

The stabilisation terms considered here are built from a discrete pressure Laplacian. A one-dimensional example is first used to show why a Laplacian term with a suitably mesh-scaled coefficient satisfies requirements (i) and (ii), and the finite-volume assembly that supplies this scaling is then described. Repeated Laplacians are subsequently introduced to reduce the influence of the stabilisation on smooth pressure fields, and a Fourier analysis is used to compare the resulting operators. The members of the resulting family are indexed by the number $m=0,1,2,\ldots$ of repeated Laplacian applications contained in the face flux; the member with index $m$ has differential order $2(m+1)$.

\paragraph{Laplacian stabilisation mechanism}

The basic building block is the discrete Laplacian:
\begin{equation}
	\label{eq:secondOrderPressureLaplacian}
	\mathcal{L}^{(2)}[p]_P
	=
	\frac{1}{V_P}
	\sum_{f\in\mathcal{F}_P}
	|\Gamma_f|\,\delta_f
	\left(p_{N_f}-p_P\right),
\end{equation}
with:
\begin{equation}
	\label{eq:deltaCoefficient}
	\delta_f
	=
	|\boldsymbol{d}_f|^{-1},
\end{equation}
where $\boldsymbol{d}_f=\boldsymbol{X}_{N_f}-\boldsymbol{X}_P$ connects the centroids of cells $P$ and $N_f$, and $|\Gamma_f|$ is the face area. The pressure filter uses the centroid-distance coefficient $\delta_f=|\boldsymbol{d}_f|^{-1}$ on both orthogonal and non-orthogonal meshes, without a non-orthogonal correction. This differs from the projected-distance coefficient $\hat{\delta}_f$ used in the corrected momentum operator; the two coincide on orthogonal meshes.

The pressure-stabilisation operator is introduced to suppress spurious pressure oscillations, rather than to discretise a physical pressure-diffusion term. The two-point operator provides a compact algebraic measure of local pressure variations; the refinement behaviour of the complete weighted contribution is assessed below.

These two-point expressions apply at internal faces. At a physical boundary, the corresponding face-normal gradient is obtained from the pressure boundary condition rather than from a neighbouring cell value.

To see why this operator can satisfy both requirements, consider a one-dimensional uniform grid with spacing $h$, on which the interior-cell expression reduces to:
\begin{equation}
	\label{eq:pressureLaplacian1D}
	\mathcal{L}^{(2)}[p]_i
	=
	\frac{p_{i+1}-2p_i+p_{i-1}}{h^2},
\end{equation}
and let the stabilisation contribution be $\mathcal{S}_i/V_i=\tau\mathcal{L}^{(2)}[p]_i$, where $\tau>0$ is spatially constant but may depend on $h$. For a sufficiently smooth pressure field, Taylor expansion gives:
\begin{equation}
	\label{eq:pressureStabilisationSmooth1D}
	\frac{\mathcal{S}_i}{V_i}
	=
	\tau p''(x_i)+\mathcal{O}(\tau h^2),
\end{equation}
whereas the checkerboard mode $p_i=(-1)^i\widehat{p}$ gives:
\begin{equation}
	\label{eq:pressureStabilisationCheckerboard1D}
	\frac{\mathcal{S}_i}{V_i}
	=
	-\frac{4\tau}{h^2}p_i.
\end{equation}
The Laplacian itself therefore has a bounded response to a fixed smooth pressure field, whereas its checkerboard response grows as $h^{-2}$, and the mesh dependence of $\tau$ sets the balance between the two. With $\tau=c h^2$, where $c>0$ is independent of $h$, the smooth-field contribution vanishes as $\mathcal{O}(h^2)$, the nominal truncation order of the discretisation, whereas the checkerboard contribution is $-4c p_i$ and remains non-zero for a fixed non-zero mode amplitude. Thus, in this one-dimensional setting, the $h^2$ coefficient scaling satisfies requirement (i), while retaining the non-vanishing checkerboard response sought in requirement (ii). The finite-volume construction obtains this scaling from the momentum operator, as described next.

\paragraph{Finite-volume assembly and momentum-diagonal weighting}

The stabilisation is assembled from a scalar face-normal flux $\phi_f$, where $f$ identifies a cell face, as:
\begin{equation}
	\label{eq:pressureStabilisationFaceToCell}
	\frac{\mathcal{S}_P}{V_P}
	=
	\frac{1}{V_P}
	\sum_{f\in\mathcal{F}_P}
	|\Gamma_f|\,
	r_{A,f}\,
	\phi_f.
\end{equation}
The weighted face sum forms the net stabilisation flux through the faces of the control volume, and division by $V_P$ gives the contribution per unit volume appearing in Eq.~\eqref{eq:pressureEqnStabilisedIntensive}. The flux $\phi_f$ distinguishes the formulations considered in this work, while the positive face weighting $r_{A,f}$ supplies the mesh-dependent scaling identified above and is common to all of them. For the lowest-order member ($m=0$), the flux is proportional to the two-point face-normal pressure gradient, $\phi_f=s_p\left(\nabla_n p\right)_f$, where $(\nabla_n p)_f=\delta_f(p_{N_f}-p_P)$ at internal faces is the uncorrected two-point face-normal gradient of Eq.~\eqref{eq:secondOrderPressureLaplacian}, evaluated from the pressure boundary condition at boundary faces, and $s_p>0$ is a dimensionless stabilisation coefficient that is held constant within each simulation.

The face weighting $r_{A,f}$ is the reciprocal of the face-interpolated, volume-normalised magnitude of the approximate momentum diagonal. For the quasi-static formulation with spatially uniform shear modulus and no operator under-relaxation, it takes
the form:
\begin{equation}
	\label{eq:faceWeightingGeometricFactor}
	r_{A,f}=\frac{g_f}{2\mu},
\end{equation}
where $g_f$ has dimensions of length squared and depends on the mesh geometry and displacement boundary conditions. Its exact definition, boundary-face evaluation and update policy are given with the momentum diagonal in Section~\ref{sec:preconditioner}. Under geometrically similar refinement, $g_f=\mathcal{O}(h^2)$, so $r_{A,f}=\mathcal{O}(h^2/\mu)$.

For interior faces on a uniform orthogonal $d$-dimensional grid with spacing $h$, $g_f=h^2/(2d)$ and hence:
\begin{equation}
	\label{eq:uniformGridFaceWeighting}
	r_A=\frac{h^2}{4d\mu},
\end{equation}
which is used in the constant-coefficient analysis below. On general meshes, the weighting is evaluated locally without a globally prescribed $h$. With the uniform-grid value above, the assembled Laplacian stabilisation reduces to $s_p r_A\mathcal{L}^{(2)}[p]_P$. Its full-checkerboard eigenvalue is $-s_p/\mu$, independent of mesh spacing for fixed $s_p$ and $\mu$, whereas its contribution for a fixed sufficiently smooth pressure field vanishes as $\mathcal{O}(h^2)$.

\paragraph{Higher-order members}

With the $h^2$ scaling above, the Laplacian stabilisation contributes an $\mathcal{O}(h^2)$ term for fixed smooth pressure fields on a uniform orthogonal grid. Repeated application of the discrete Laplacian, together with appropriate mesh-dependent scaling, allows higher-order members to retain a mesh-independent checkerboard response while their smooth-field contributions vanish more rapidly under refinement.

The intermediate field used to construct the face flux is obtained by applying the discrete Laplacian $m$ times to the pressure:
\begin{equation}
	\label{eq:recursiveEvenOrderLaplacian}
	\mathcal{L}^{(2m)}
	=
	\left(\mathcal{L}^{(2)}\right)^m,
	\quad m=0,1,2,\ldots,
	\quad
	\mathcal{L}^{(0)}[p]=p.
\end{equation}
Here $\mathcal{L}^{(0)}$ is the identity operator: for $m=0$, the face gradient acts directly on $p$. The face flux of the member with operator index $m$ is denoted $\phi_f^{(m)}$ and is:
\begin{equation}
	\label{eq:pressureStabilisationFaceFlux}
	\phi_f^{(m)}
	=
	(-1)^{m}s_p
	\left(\delta_f^{-2}\right)^{m}
	\left[
	\nabla_n\mathcal{L}^{(2m)}[p]
	\right]_f,
	\quad m\geq0,
\end{equation}
which reduces to the lowest-order flux $s_p(\nabla_n p)_f$ for $m=0$. The repeated Laplacians contribute differential order $2m$, while the face-normal gradient and the divergence in Eq.~\eqref{eq:pressureStabilisationFaceToCell} each contribute one additional derivative. The complete contribution therefore has differential order $2(m+1)$: a Laplacian for $m=0$, a bi-Laplacian for $m=1$, and a sixth-order operator for $m=2$. On the uniform constant-coefficient reference grid, the factor $(\delta_f^{-2})^m=h^{2m}$ offsets the $h^{-2m}$ growth introduced by the additional Laplacians on grid-scale modes. Together with $r_A=\mathcal{O}(h^2)$ at fixed material properties, it retains a mesh-independent checkerboard response for each fixed $m$. The resulting smooth-field decay is assessed below against requirement (i). The factor $(-1)^m$ gives a non-positive Fourier symbol for the assembled stabilisation contribution.

For constant-coefficient analysis, the assembled contribution is represented as:
\begin{equation}
	\label{eq:generalisedPressureStabilisation}
	\mathcal{S}_P
	=
	(-1)^{m}\,V_P\,\tau_P\,
	\mathcal{L}^{(2m+2)}[p]_P,
\end{equation}
where $\tau_P>0$ combines the stabilisation coefficient, the momentum-diagonal weighting and the relevant geometric factors. When the face coefficients vary spatially, Eq.~\eqref{eq:pressureStabilisationFaceToCell} remains the assembly definition; $\tau_P$ is used only to express the leading local coefficient scaling.

\paragraph{Boundary treatment}

The pressure unknown satisfies a homogeneous Neumann condition, $(\nabla_n p)_f=0$, on physical boundaries. For the higher-order members, the intermediate fields $\mathcal{L}^{(2)}[p],\ldots,\mathcal{L}^{(2m)}[p]$ take boundary-face values equal to the adjacent cell values, giving zero discrete normal gradients. The stabilisation flux therefore vanishes on physical boundaries for every member of the repeated-Laplacian family. Periodic and processor interfaces use neighbouring-cell values across the interface, while empty boundaries contribute no flux at any stage. Applied pressure loads enter through the prescribed momentum traction and do not impose values of the pressure unknown.

\paragraph{Coefficient conventions and reference normalisation}

Assigning the same coefficient $s_p$ to members of different order does not assign them the same stabilisation strength. Consider the fluxes of Eq.~\eqref{eq:pressureStabilisationFaceFlux} on the uniform $d$-dimensional reference grid with $r_A=h^2/(4d\mu)$. An $r_\star$-directional Nyquist mode alternates in sign between neighbouring cells in exactly $r_\star\in\{1,\ldots,d\}$ coordinate directions and is constant in the remaining directions; the case $r_\star=d$ is the full checkerboard. For such a mode, $\mathcal{L}^{(2)}$ has eigenvalue $-4\,r_\star/h^2$, so the assembled contribution per unit volume has eigenvalue $-s_p(4\,r_\star)^{m+1}/(4d\mu)$, whose magnitude grows geometrically with $m$ at fixed $s_p$ and material properties. The same difficulty arises between operators of different construction, such as the directionally split family and the Rhie--Chow-type correction compared in the Fourier analysis below.

Reference normalisation permits comparison of different operators at a prescribed spectral strength: the coefficient of each operator is divided by its dimensionless reference factor $C$, defined as the numerical response of that operator at a chosen $r_\star$-directional Nyquist mode, so that all operators have the same response at this reference mode. For the repeated-Laplacian construction, the eigenvalue above gives $C_{\mathrm{c},m}^{(r_\star)}=(4\,r_\star)^{m+1}$. The subscript c denotes that this construction is coupled: each application uses the full Laplacian, combining all coordinate directions, in contrast to the directionally split construction introduced later. The Fourier analysis below derives this factor and the corresponding factors for the other constructions in Eq.~\eqref{eq:pressureReferenceFactors}.

Two coefficient conventions are therefore used, and both appear in the benchmark comparisons. In the \emph{unnormalised} convention, the coefficient is $s_p=s_p^{\mathrm{raw}}>0$ and the flux of Eq.~\eqref{eq:pressureStabilisationFaceFlux} is used for $m\geq1$. In the \emph{reference-normalised} convention, the coefficient is $s_p=s_p^\star/C_{\mathrm{c},m}^{(r_\star)}$ for every $m\geq0$:
\begin{equation}
	\label{eq:normalisedHigherOrderFaceFlux}
	\phi_f^{(m),\star}
	=
	(-1)^{m}
	\frac{s_p^\star}{C_{\mathrm{c},m}^{(r_\star)}}
	\left(\delta_f^{-2}\right)^{m}
	\left[
	\nabla_n\mathcal{L}^{(2m)}[p]
	\right]_f,
	\quad m\geq0,
\end{equation}
which for $m=0$ reduces to:
\begin{equation}
	\label{eq:normalisedMOneFaceFlux}
	\phi_f^{(0),\star}
	=
	\frac{s_p^\star}{4r_\star}
	\left(\nabla_n p\right)_f.
\end{equation}
For $m\geq1$ and for the Rhie--Chow-type correction, the two conventions differ only by the mesh-independent factor $C$. Preserving the stabilisation contribution when changing convention therefore requires:
\begin{equation}
	\label{eq:pressureCoefficientConversion}
	s_p^{\mathrm{raw}}
	=
	\frac{s_p^\star}{C},
	\quad
	s_p^\star=C\,s_p^{\mathrm{raw}},
\end{equation}
whereas keeping the numerical coefficient unchanged reduces the contribution by the factor $C$. The unnormalised $m=0$ formulation is the one exception to this correspondence: it retains an additional dimensionless mesh factor $\eta_f=\delta_f^{-2}/\ell_0^2$, with the fixed length $\ell_0=1~\mathrm{m}$, which changes its refinement behaviour and prevents the two $m=0$ forms from being related by a mesh-independent rescaling of a single coefficient. This formulation is defined and analysed in Appendix~\ref{app:legacyLaplacian}; it is exercised only in the Fourier verification of Section~\ref{sec:fourier_verification} and is not used in any benchmark calculation. Unless stated otherwise, $m=0$ refers to the normalised member of Eq.~\eqref{eq:normalisedMOneFaceFlux}.

Full-checkerboard normalisation, $r_\star=d$, is used here to compare spectral selectivity. For common values of $s_p^\star$, $r_A$ and $h$, every normalised member then has the full-checkerboard eigenvalue $-s_p^\star r_A/h^2=-s_p^\star/(4d\mu)$, which the Fourier analysis shows to be the maximum response magnitude over all modes. The alternative choice $r_\star=1$ matches the single-direction Nyquist response and does not generally equalise the maximum responses. On mapped, non-orthogonal or non-uniform meshes, these factors provide a Cartesian reference scaling; they do not establish equal maximum eigenvalue magnitudes for the actual discrete operators on those meshes.

\paragraph{Smooth-field consistency of the complete contribution}

Requirement (i) concerns the rate at which the stabilisation vanishes under refinement for smooth fields. The relevant measure is the complete contribution $\mathcal{S}_P/V_P$ appearing in the intensive pressure residual, rather than the coefficient or the discrete operator separately. Consider sufficiently smooth pressure fields on uniform orthogonal Cartesian grids, with fixed material properties and stabilisation coefficients, and the interior stencil with spatially constant coefficients, or its periodic extension. Under geometrically similar refinement, $\delta_f=\mathcal{O}(h^{-1})$ and $r_A=\mathcal{O}(h^2/\mu)$, and the geometric factor $(\delta_f^{-2})^{m}$ contributes $\mathcal{O}(h^{2m})$. Combining these factors gives an effective coefficient $\tau_P=\mathcal{O}(h^{2m+2})$ when the material properties, stabilisation coefficient and reference factor are fixed. For sufficiently smooth pressure fields, Taylor expansion gives:
\begin{equation}
	\label{eq:smoothRepeatedLaplacianScaling}
	h^{2m+2}\mathcal{L}^{(2m+2)}[p]
	=
	h^{2m+2}(\nabla^2)^{m+1} p
	+\mathcal{O}(h^{2m+4}),
\end{equation}
so that the complete contribution satisfies:
\begin{equation}
	\label{eq:pressureStabilisationConsistency}
	\frac{\mathcal{S}_P}{V_P}
	=
	\mathcal{O}(h^{2m+2}).
\end{equation}
In particular, the normalised $m=0$ contribution vanishes as $\mathcal{O}(h^2)$, because the momentum-diagonal weighting already supplies the required $h^2$, and division by a fixed reference factor does not change any refinement exponent.

\begin{table}[tbp]
	\centering
	\caption{Smooth-field refinement rates of the complete pressure-stabilisation contribution for interior or periodic stencils with spatially constant coefficients on uniform orthogonal Cartesian grids.
		Material properties, $s_p^{\mathrm{raw}}$ or
		$s_p^\star$ and $r_\star$ are held fixed,
		and $r_A=\mathcal{O}(h^2/\mu)$. The unnormalised $m=0$ entry refers to the formulation with the additional mesh factor $\eta_f$ (Appendix~\ref{app:legacyLaplacian}).}
	\label{tab:pressureStabilisationConsistency}
	\begin{tabular}{llll}
		\hline
		Member & Differential order & Unnormalised & Normalised \\
		\hline
		$m=0$ & $2$ & $\mathcal{O}(h^4)$ (with $\eta_f$) & $\mathcal{O}(h^2)$ \\
		$m=1$ & $4$ & $\mathcal{O}(h^4)$ & $\mathcal{O}(h^4)$ \\
		$m=2$ & $6$ & $\mathcal{O}(h^6)$ & $\mathcal{O}(h^6)$ \\
		$m\geq3$ & $2(m+1)$ & $\mathcal{O}(h^{2m+2})$ & $\mathcal{O}(h^{2m+2})$ \\
		\hline
	\end{tabular}
\end{table}

Table~\ref{tab:pressureStabilisationConsistency} summarises these rates. The normalised $m=0$ contribution is of the same asymptotic order as the nominal second-order truncation error, whereas the $m\geq1$ contributions are of higher order under these assumptions. Thus, under these interior or periodic, constant-coefficient assumptions, no listed formulation introduces a smooth-field truncation term of lower order than the nominal second-order discretisation. These rates do not imply fourth- or sixth-order accuracy of the finite-volume scheme: for example, the $m=1$ bi-Laplacian is a fourth-order differential operator whose repeated centred-difference approximation is second-order accurate, while its weighted stabilisation contribution vanishes as $\mathcal{O}(h^4)$. Nor do these estimates establish the boundary truncation order or the stability and convergence of the complete mixed system. Extension to other mesh families requires assumptions on mesh grading and geometric regularity.

\paragraph{Model operators for the Fourier analysis}

Requirement (ii) concerns which modes are penalised and how strongly. This is examined by a Fourier analysis on a uniform orthogonal Cartesian grid with spacing $h$ in each of the $d$ spatial directions. Periodic boundary conditions are imposed on this reference grid and the coefficients are replaced by spatially uniform values held fixed during the analysis. These assumptions permit Fourier modes to be eigenvectors of the discrete operators; they do not prescribe the boundary conditions or coefficient variations in the benchmark simulations. Let $\mathcal{L}_{q,h}$ denote the centred second-difference operator in coordinate direction $q$, so that the full discrete Laplacian is $\mathcal{L}^{(2)}=\sum_{q=1}^{d}\mathcal{L}_{q,h}$. Two even-order operator families are distinguished:
\begin{equation}
	\label{eq:pressureOperatorFamilies}
	\mathcal{L}_{\mathrm{c},h}^{(2m+2)}
	=
	\left(\sum_{q=1}^{d}\mathcal{L}_{q,h}\right)^{m+1},
	\quad
	\mathcal{L}_{\mathrm{s},h}^{(2m+2)}
	=
	\sum_{q=1}^{d}\mathcal{L}_{q,h}^{\,m+1}.
\end{equation}
The coupled family, subscript c, is the Cartesian form of the implemented recursive construction in Eq.~\eqref{eq:recursiveEvenOrderLaplacian}. Section~\ref{sec:fourier_verification} verifies the tested members and the equivalence of the separately implemented second-order Laplacian and fourth-order JST-type stabilisers to the $m=0$ and $m=1$ members, respectively. The directionally split family, subscript s, applies repeated directional operators separately and sums their contributions. It is an analytical comparison operator, not an implemented stabilisation: it is included because, with the common prefactor used below, its $m=1$ Cartesian response is four times that of the Rhie--Chow-type correction, so it provides a directional higher-order extension of that reference model. This coupled versus directionally additive distinction refers to the present constructions; it is not a statement about every method described as JST-type. The families coincide for $m=0$. For $m=1$, their difference is:
\begin{equation}
	\label{eq:pressureMixedDirectionalTerms}
	\mathcal{L}_{\mathrm{c},h}^{(4)}
	=
	\mathcal{L}_{\mathrm{s},h}^{(4)}
	+
	2\sum_{q<\ell}
	\mathcal{L}_{q,h}\mathcal{L}_{\ell,h}.
\end{equation}
Thus, the coupled construction retains mixed directional derivatives. Its smooth-field limit is the continuum bi-Laplacian, whereas the split construction contains the sum of the pure fourth derivatives, which is generally direction dependent even in the continuum limit. The $m=0$ member has the same Laplacian differential structure as the pressure-stabilisation approaches described by \citet{Trottenberg2001,Oosterlee2006}.

The benchmark comparisons also include a Rhie--Chow-type pressure correction, following the pressure-weighted interpolation approach of \citet{Rhie1983}. By analogy with Eq.~\eqref{eq:momentumStabilisationFace}, its face flux is the difference between the compact face-normal pressure gradient and the face interpolation of the reconstructed cell-centred gradients:
\begin{equation}
	\label{eq:pressureRCFaceFlux}
	\phi_f^{\mathrm{RC}}
	=
	s_p
	\left[
	\left(\nabla_n p\right)_f
	-
	\boldsymbol{n}_f\cdot
	\left(\nabla p\right)^{\mathrm{w}}_f
	\right],
\end{equation}
assembled through Eq.~\eqref{eq:pressureStabilisationFaceToCell}. Here, $(\nabla p)^{\mathrm{w}}_f$ denotes the face interpolation of the reconstructed cell-centred pressure gradients. In the implementation these gradients, face interpolation and the Rhie--Chow normal gradient use the selected finite-volume schemes; no additional mesh factor multiplies $s_p$ in this flux. The normalised flux $\phi_f^{\mathrm{RC},\star}$ replaces $s_p$ by $s_p^\star/C_{\mathrm{RC}}^{(r_\star)}$, with $C_{\mathrm{RC}}^{(r_\star)}$ derived below. The centred Cartesian model of this correction used in the analysis is exact only under its stated reconstruction and interpolation assumptions. The label $\mathrm{RC}$ identifies this pressure correction, distinct from the momentum stabilisation $\boldsymbol{\mathcal{D}}_P$.

\paragraph{Fourier symbols and reference factors}

Consider the discrete Fourier mode:
\begin{equation}
	\label{eq:pressureFourierDefinitions}
	p_{\boldsymbol{j}}
	=
	\widehat{p}\,
	\exp\!\left(
	\mathrm{i}\sum_{q=1}^{d}j_q\theta_q
	\right),
	\quad
	a_q=\sin^2(\theta_q/2),
	\quad
	A=\sum_{q=1}^{d}a_q,
	\quad
	B_k=\sum_{q=1}^{d}a_q^k,
\end{equation}
where $\mathrm{i}^2=-1$, $\theta_q\in[-\pi,\pi]$, and the auxiliary index $k\geq1$ of $B_k$ denotes a power of the directional factors; the member with index $m$ involves $B_{m+1}$. Each directional second-difference operator has Fourier symbol $\lambda_q=-4a_q/h^2$. The Fourier mode is a common eigenvector of these directional operators, so the coupled construction gives $(\sum_q\lambda_q)^{m+1}$, whereas the split construction gives $\sum_q\lambda_q^{m+1}$. The resulting raw operator symbols are:
\begin{equation}
	\label{eq:pressureRawFamilySymbols}
	\lambda_{\mathrm{c},m}
	=
	(-1)^{m+1}\frac{4^{m+1}}{h^{2m+2}}A^{m+1},
	\quad
	\lambda_{\mathrm{s},m}
	=
	(-1)^{m+1}\frac{4^{m+1}}{h^{2m+2}}B_{m+1}.
\end{equation}
The directional symbol and both family symbols are derived explicitly in Appendix~\ref{app:fourier_stabilisation}, Eqs.~\eqref{eq:appDirectionalLaplacian}--\eqref{eq:appFamilySymbols}. For a positive constant coefficient $\tau$, multiplication by the residual factor $(-1)^{m}\tau$ gives a non-positive stabilisation symbol for both families.

To compare the operators independently of the common physical scaling, define the non-negative numerical response factors:
\begin{equation}
	\label{eq:pressureNumericalResponses}
	\rho_{\mathrm{c},m}=(4A)^{m+1},
	\quad
	\rho_{\mathrm{s},m}=4^{m+1} B_{m+1},
	\quad
	\rho_{\mathrm{RC}}=4B_2.
\end{equation}
Here, $\rho_{\mathrm{RC}}$ is the response of the centred Cartesian model of Eq.~\eqref{eq:pressureRCFaceFlux}: centred cell gradients, arithmetic face interpolation and spatially uniform, fixed $r_A$. Its symbol is derived in Appendix~\ref{app:fourier_stabilisation}, Eqs.~\eqref{eq:appRCFaceDifference}--\eqref{eq:appRCSymbol}, and is specific to these discretisation assumptions. The response factors vanish for the constant mode and describe the magnitude of the isolated stabilisation response, rather than its residual sign or a temporal decay rate. For the coupled implementation with the flux of Eq.~\eqref{eq:pressureStabilisationFaceFlux}, uniform spacing and constant $r_A$, the symbol of the contribution per unit volume is:
\begin{equation}
	\label{eq:pressureImplementedCartesianSymbol}
	\lambda_{\mathcal{S}/V,\mathrm{c},m}
	=
	-\frac{s_p r_A}{h^2}\rho_{\mathrm{c},m}
	= -\frac{s_p}{4d\mu}\rho_{\mathrm{c},m}.
\end{equation}
The second equality uses the uniform-grid weighting of Eq.~\eqref{eq:uniformGridFaceWeighting}. The same prefactor defines the comparison with the split family and the centred Cartesian Rhie--Chow correction, and Eq.~\eqref{eq:pressureImplementedCartesianSymbol} applies to the normalised member of every order with $s_p=s_p^\star/C_{\mathrm{c},m}^{(r_\star)}$ (for the unnormalised $m=0$ formulation see Appendix~\ref{app:legacyLaplacian}). Before normalisation, $A^{m+1}\geq B_{m+1}$, so the coupled family has at least as large a response as the split family at the same $m$ and common prefactor, and $\rho_{\mathrm{s},1}=4\rho_{\mathrm{RC}}$. Assigning the same raw $s_p$ to different constructions therefore does not assign them equal spectral strength, which is the difficulty that reference normalisation addresses.

The reference factors follow by evaluating the response factors at the reference mode. For an $r_\star$-directional Nyquist mode, $|\theta_q|=\pi$ in $r_\star$ directions and $\theta_q=0$ in the others, so $A=B_{k}=r_\star$ for every $k$ and:
\begin{equation}
	\label{eq:pressureReferenceFactors}
	C_{\mathrm{c},m}^{(r_\star)}=(4r_\star)^{m+1},
	\quad
	C_{\mathrm{s},m}^{(r_\star)}=4^{m+1} r_\star,
	\quad
	C_{\mathrm{RC}}^{(r_\star)}=4r_\star.
\end{equation}
Dividing each numerical response by its reference factor gives the normalised responses:
\begin{equation}
	\label{eq:pressureNormalisedFamilyResponses}
	\begin{aligned}
		\widetilde{\rho}_{\mathrm{c},m}^{(r_\star)}
		&=
		\frac{\rho_{\mathrm{c},m}}{C_{\mathrm{c},m}^{(r_\star)}}
		=
		\left(\frac{A}{r_\star}\right)^{m+1},
		\\
		\widetilde{\rho}_{\mathrm{s},m}^{(r_\star)}
		&=
		\frac{\rho_{\mathrm{s},m}}{C_{\mathrm{s},m}^{(r_\star)}}
		=
		\frac{B_{m+1}}{r_\star},
		\\
		\widetilde{\rho}_{\mathrm{RC}}^{(r_\star)}
		&=
		\frac{\rho_{\mathrm{RC}}}
		{C_{\mathrm{RC}}^{(r_\star)}}
		=
		\frac{B_2}{r_\star},
	\end{aligned}
\end{equation}
which are unity at the reference mode by construction. The normalised Rhie--Chow and split $m=1$ responses coincide under the stated Cartesian assumptions. For the normalised $m=0$ member of Eq.~\eqref{eq:normalisedMOneFaceFlux}, the symbol on the uniform reference grid is:
\begin{equation}
	\label{eq:normalisedMOneSymbol}
	\lambda_{\mathcal{S}/V,\mathrm{c},0}^{\star}
	=
	-\frac{s_p^\star r_A}{h^2}
	\frac{A}{r_\star}.
\end{equation}
For fixed $m$ and $|\boldsymbol{\theta}|\to0$:
\begin{equation}
	\label{eq:pressureLowWavenumberResponse}
	\widetilde{\rho}_{\mathrm{c},m}^{(r_\star)}
	=\left(\frac{|\boldsymbol{\theta}|^2}{4r_\star}\right)^{m+1}
	\left[1+\mathcal{O}(|\boldsymbol{\theta}|^2)\right],
\end{equation}
which makes precise the motivation for the higher-order members: increasing $m$ reduces the response to well-resolved modes while preserving unit response at the chosen Nyquist reference. With full-checkerboard normalisation, $r_\star=d$, the maximum numerical response over $\boldsymbol{\theta}\in[-\pi,\pi]^d$ is unity for every operator; on a finite periodic grid, this maximum is attained when the full-checkerboard mode is admissible. Normalising a plotted response alone does not change the stabilisation applied in a calculation: matching spectral strengths requires the corresponding normalisation of the applied operator, with all remaining prefactors accounted for.

\paragraph{Spectral selectivity and the directional trade-off}

The normalised responses also reveal how the operator order affects partially alternating pressure modes. For an $r$-directional Nyquist mode, Eq.~\eqref{eq:pressureNormalisedFamilyResponses} gives:
\begin{equation}
	\label{eq:pressureDirectionalNyquistResponses}
	\widetilde{\rho}_{\mathrm{c},m}^{(r_\star)}
	=
	\left(\frac{r}{r_\star}\right)^{m+1},
	\quad
	\widetilde{\rho}_{\mathrm{s},m}^{(r_\star)}
	=
	\widetilde{\rho}_{\mathrm{RC}}^{(r_\star)}
	=
	\frac{r}{r_\star}.
\end{equation}
For $m\geq1$, the split response is larger when $r<r_\star$, the responses agree when $r=r_\star$, and the coupled response is larger when $r>r_\star$. At fixed full-checkerboard response, $r_\star=d$, increasing $m$ therefore reduces the coupled response $(r/d)^{m+1}$ to directional Nyquist modes with $r<d$, such as stripe-type modes that alternate in a single direction, while preserving unit response at the full checkerboard. These partially alternating modes are spurious in the same sense as the full checkerboard: the centred cell-gradient symbol in direction $q$ is $\mathrm{i}\sin\theta_q/h$, which vanishes in every direction whenever each $\theta_q$ is either $0$ or $\pi$, so all admissible non-constant directional Nyquist modes lie in its null space on this periodic Cartesian grid. For requirement (ii), this shows that matching the full-checkerboard response does not also match the response to every spurious mode. By contrast, at fixed $s_p^{\mathrm{raw}}$ on the same uniform grid, the unnormalised coupled response to every non-constant directional Nyquist mode increases with $m$ for $m\geq1$. With $r_\star=1$, the coupled responses are instead $r^{m+1}\geq1$, but the maximum response is $d^{m+1}$. Every non-constant mode retains a positive response magnitude at finite $m$.

This comparison extends to general modes. For a non-constant Fourier mode and integer $m\geq1$, define the effective directional participation:
\begin{equation}
	\label{eq:appEffectiveParticipation}
	r_{\mathrm{eff},m}
	=
	\left(\frac{A^{m+1}}{B_{m+1}}\right)^{1/m}.
\end{equation}
This quantity satisfies $1\leq r_{\mathrm{eff},m}\leq d$ and measures directional participation, accounting for the relative magnitudes of the directional contributions. It is not a literal count of non-zero contributions. If exactly $r$ directions contribute, then $r_{\mathrm{eff},m}=r$ when their contributions are equal, whereas $1<r_{\mathrm{eff},m}<r$ when they are unequal and $r>1$. A mode with only one non-zero directional contribution has $r_{\mathrm{eff},m}=1$, and an $r$-directional Nyquist mode has $r_{\mathrm{eff},m}=r$.

\begin{spectraltheorem}[Spectral crossover under reference normalisation]
	\label{thm:pressureSpectralCrossover}
Under the stated Cartesian Fourier assumptions, let $m\geq1$ be an integer and let $r_\star\in\{1,\ldots,d\}$. For every non-constant Fourier mode, the coupled and directionally split numerical responses normalised at the same $r_\star$-directional Nyquist reference satisfy:
\begin{equation}
		\label{eq:appCrossoverRatio}
		\frac{
			\widetilde{\rho}_{\mathrm{c},m}^{(r_\star)}
		}{
			\widetilde{\rho}_{\mathrm{s},m}^{(r_\star)}
		}
		=
		\left(
		\frac{r_{\mathrm{eff},m}}{r_\star}
		\right)^{m}.
	\end{equation}
The split response is larger when $r_{\mathrm{eff},m}<r_\star$; the responses agree when $r_{\mathrm{eff},m}=r_\star$; and the coupled response is larger when $r_{\mathrm{eff},m}>r_\star$.
\end{spectraltheorem}

The participation bounds and the proof of Theorem~\ref{thm:pressureSpectralCrossover} are given in Appendix~\ref{app:fourier_stabilisation}. The reference $r_\star$ therefore determines the directional participation at which the two families are assigned equal normalised response. For full-checkerboard normalisation, Jensen's inequality applied to the convex scalar function $f(x)=x^{m+1}$ on $x\geq0$ gives:
\begin{equation}
	\label{eq:pressureFullCheckerboardOrdering}
	\widetilde{\rho}_{\mathrm{c},m}^{(d)}
	=
	\left(\frac{1}{d}\sum_{q=1}^{d}a_q\right)^{m+1}
	\leq
	\frac{1}{d}\sum_{q=1}^{d}a_q^{m+1}
	=
	\widetilde{\rho}_{\mathrm,m}^{(d)},
\end{equation}
with equality for $m\geq1$ precisely when all $a_q$ are equal. For the Rhie--Chow comparison with coupled $m=1$, this difference takes the particularly simple form:
\begin{equation}
	\label{eq:pressureRCVariance}
	\widetilde{\rho}_{\mathrm{RC}}^{(d)}
	-
	\widetilde{\rho}_{\mathrm{c},1}^{(d)}
	=
	\frac{1}{d}\sum_{q=1}^{d}(a_q-\overline{a})^2,
	\quad
	\overline{a}=\frac{A}{d}.
\end{equation}
The normalised Rhie--Chow response therefore exceeds the coupled fourth-order response for directionally unbalanced modes and agrees with it for balanced directional contributions.

These comparisons concern spectral response under an explicitly chosen normalisation. A larger response does not by itself establish greater accuracy, improved conditioning, or more robust nonlinear solution of the coupled mixed system, and neither does a higher differential order or a greater spectral selectivity. Changing $m$ or the stabilisation coefficient changes the operator; there is no finite-order threshold established here beyond which further changes cease to affect the solution. Detailed proofs, the smooth-field limit, and the distinction between raw and normalised order dependence are provided in Appendix~\ref{app:fourier_stabilisation}.

\paragraph{Induced higher-order volumetric displacement regularisation}

The preceding analysis concerns the stabilisation contribution to the pressure equation in isolation. In the coupled system, the pressure--displacement  coupling also permits this contribution to be interpreted as inducing a higher-order regularisation of volumetric displacement modes.

To illustrate this at the level of leading-order differential behaviour, consider the small-strain volumetric relation in Eq.~\eqref{eq:pressureEqnSmallStrain}. In the absence of pressure stabilisation, this gives:
\begin{equation}
	\label{eq:smallStrainPressureApproximation}
	p_0
	=
	-\kappa
	\nabla\cdot\boldsymbol{u},
\end{equation}
where $p_0$ denotes the pressure obtained from the unstabilised volumetric constitutive relation evaluated for the same displacement field $\boldsymbol{u}$.

For the second-order Laplacian pressure stabilisation, $m=0$, multiplying the algebraic pressure residual by $-1$ gives the equivalent schematic form:
\begin{equation}
	\label{eq:smallStrainStabilisedPressure}
	\frac{p}{\kappa}
	+
	\nabla\cdot\boldsymbol{u}
	-
	\tau_P
	\mathcal{L}^{(2)}[p]
	=
	0,
\end{equation}
where $\tau_P$ denotes the effective coefficient multiplying the discrete Laplacian and is treated locally as constant for this leading-order differential interpretation. On the uniform constant-coefficient reference grid, $\tau_P=s_p^\star r_A/(4r_\star)$ for the normalised $m=0$ member of Eq.~\eqref{eq:normalisedMOneFaceFlux}; the following differential-order argument depends only on the differential structure and applies equally to the unnormalised formulations.

To identify the leading contribution introduced by the stabilisation, write:
\begin{equation}
	p
	=
	p_0 + p_1,
\end{equation}
where $p_1$ denotes the pressure perturbation associated with the introduction of stabilisation. Substituting this decomposition into Eq.~\eqref{eq:smallStrainStabilisedPressure} and using Eq.~\eqref{eq:smallStrainPressureApproximation} gives:
\begin{equation}
	\frac{p_1}{\kappa}
	-
	\tau_P
	\mathcal{L}^{(2)}[p_0]
	-
	\tau_P
	\mathcal{L}^{(2)}[p_1]
	=
	0.
\end{equation}
For fixed finite $\kappa$, consider modes for which $\kappa\tau_P|\lambda^{(2)}|\ll1$, where $\lambda^{(2)}$ is the corresponding Laplacian eigenvalue. A first-order perturbation expansion then permits the term $\tau_P\mathcal{L}^{(2)}[p_1]$ to be neglected, giving:
\begin{equation}
	\label{eq:pressureStabilisationDisplacementForm}
	p_1
	\approx
	\kappa\tau_P
	\mathcal{L}^{(2)}[p_0]
	=
	-\kappa^2\tau_P
	\mathcal{L}^{(2)}
	\left[
	\nabla\cdot\boldsymbol{u}
	\right].
\end{equation}

Pressure enters the small-strain momentum equation through $-\nabla p$. Consequently, the momentum contribution associated with the pressure correction in Eq.~\eqref{eq:pressureStabilisationDisplacementForm} has, up to its coefficient and sign, the differential structure:
\begin{equation}
	\label{eq:inducedDisplacementStabilisation}
	\nabla
	\mathcal{L}^{(2)}
	\left[
	\nabla\cdot\boldsymbol{u}
	\right].
\end{equation}
The divergence contains one spatial derivative of the displacement, $\mathcal{L}^{(2)}$ introduces two further derivatives, and the pressure gradient introduces one additional derivative. Thus, Eq.~\eqref{eq:inducedDisplacementStabilisation} is fourth order in the displacement field. The induced operator acts specifically on the volumetric component of the displacement field and is not, in general, identical to the full vector bi-Laplacian $\nabla^4\boldsymbol{u}$. It should therefore be interpreted as a fourth-order volumetric regularisation arising through the coupled pressure--displacement  equations.

More generally, under the same constant-coefficient perturbative interpretation, a pressure-stabilisation operator of differential order $2(m+1)$ produces a leading volumetric displacement contribution of differential order $2(m+2)$. Thus, the second-, fourth-, and sixth-order pressure operators ($m=0,1,2$) correspond to fourth-, sixth-, and eighth-order leading displacement contributions, respectively.

This interpretation has three limitations. First, it describes modes for which stabilisation is a small perturbation. For example, at the full checkerboard the normalised $m=0$ member gives $\kappa\tau_P|\lambda^{(2)}|=s_p^\star\kappa/(4r_\star\mu)$, which need not be small in the nearly incompressible regime, so the leading differential-order interpretation does not describe those strongly stabilised grid-scale modes. Second, the expansion is not uniform as $\kappa\rightarrow\infty$ and does not replace an analysis of the complete stabilised mixed system. Finally, this is an interpretation of the differential structure induced through the coupled equations; no separate higher-order displacement operator of this form is added explicitly to the momentum equation.

\section{Solution Strategy}
´\label{sec:solution_strategy}

The coupled pressure--displacement  system is generally nonlinear due to the finite-deformation kinematics and constitutive response.
Here, the discrete equations are solved using an iterative Newton-type method. At each nonlinear (outer) iteration, the governing equations are linearised about the current solution state, resulting in a linear system for the correction of the primary unknowns. The resulting linearised system is solved using a Krylov subspace method, yielding a two-level iterative strategy consisting of: (i) an outer Newton iteration for the nonlinear residual, and (ii) an inner Krylov iteration for the linearised system.
The described approach is implemented in the solids4foam toolbox \citep{Cardiff2025} for OpenFOAM, using the nonlinear solver interface provided by PETSc \citep{PETSc2026}. The block preconditioning strategy is described in Section~\ref{sec:preconditioner}; the solver settings common to the benchmark calculations are summarised in Table~\ref{tab:solverSettings} at the start of Section~\ref{sec:benchmarks}.

\subsection{Newton Solution Method}

For the Newton solution procedure, the governing Eqs.~\eqref{eq:momentumMixedTLStabilised}~and~\eqref{eq:pressureEqnStabilised} are written in residual form as:
\begin{equation}
	\boldsymbol{R}(\boldsymbol{u},p)
	=
	\begin{pmatrix}
		\boldsymbol{R}_{\boldsymbol{u}} \\
		R_p
	\end{pmatrix}
	=
	\begin{pmatrix}
		\boldsymbol{0} \\
		0
	\end{pmatrix},
\end{equation}
where $\boldsymbol{R}$ denotes the nonlinear residual vector and the primary unknowns are displacement $\boldsymbol{u}$ and pressure $p$.

The residual components for the discrete, stabilised system may be expressed as:
\begin{equation}
	\label{eq:monolithicResidual}
	\boldsymbol{R}(\boldsymbol{u},p)
	=
	\begin{pmatrix}
		\boldsymbol{R}_{\boldsymbol{u}}
		\\[0.5em]
		R_p
	\end{pmatrix}
	=
	\begin{pmatrix}
		\displaystyle
		\sum_{f\in\mathcal{F}_P}
		\left[
		\left(
		J\boldsymbol{F}^{-\mathrm{T}}
		\right)_f
		\cdot
		\boldsymbol{\Gamma}_f
		\right]
		\cdot
		\left(
		\left(\boldsymbol{\sigma}_{\mathrm{dev}}\right)_f
		-
		p_f\boldsymbol{I}
		\right)
		+
		\boldsymbol{f}_{\mathrm{b},P}V_P
		+
		\boldsymbol{\mathcal{D}}_P
		-
		\rho_P
		\left(
		\frac{\partial^2\boldsymbol{u}}{\partial t^2}
		\right)_P
		V_P
		\\[1.2em]
		\displaystyle
		-
		\left[
		\frac{p_P}{\kappa_P}
		+
		\frac{J_P^2-1}{2J_P}
		\right]
		V_P
		+
		\mathcal{S}_P
	\end{pmatrix}.
\end{equation}

To derive the Newton update, we perform a Taylor expansion of the discrete residual about the current iterate $(\boldsymbol{u}_k, p_k)$:
\begin{equation}
	\boldsymbol{R}(\boldsymbol{u}_{k+1}, p_{k+1})
	=
	\boldsymbol{R}(\boldsymbol{u}_{k}, p_{k})
	+
	\boldsymbol{R}'(\boldsymbol{u}_{k}, p_{k})
	\begin{pmatrix}
		\delta \boldsymbol{u}_{k} \\
		\delta p_{k}
	\end{pmatrix}
	+ \mathcal{O}\left( \|(\delta \boldsymbol{u}_{k}, \delta p_{k})\|^2\right) ,
\end{equation}
where the increments are:
\begin{equation}
\delta \boldsymbol{u}_{k} = \boldsymbol{u}_{k+1} - \boldsymbol{u}_{k},
\quad
\delta p_{k} = p_{k+1} - p_{k}.
\end{equation}

The Jacobian matrix is defined as:
\begin{equation}
	\boldsymbol{J}_{k}
	=
	\boldsymbol{R}'(\boldsymbol{u}_{k}, p_{k})
	=
	\begin{pmatrix}
		\displaystyle \frac{\partial \boldsymbol{R}_{\boldsymbol{u}}}{\partial \boldsymbol{u}}
		&
		\displaystyle \frac{\partial \boldsymbol{R}_{\boldsymbol{u}}}{\partial p}
		\\[10pt]
		\displaystyle \frac{\partial R_{p}}{\partial \boldsymbol{u}}
		&
		\displaystyle \frac{\partial R_{p}}{\partial p}
	\end{pmatrix}_{k}.
\end{equation}
The Jacobian, therefore, has a block structure corresponding to the coupling between displacement and pressure. Neglecting higher-order terms yields the Newton linearisation:
\begin{equation}
	\boldsymbol{J}_{k}
	\begin{pmatrix}
		\delta \boldsymbol{u}_{k} \\
		\delta p_{k}
	\end{pmatrix}
	=
	-
	\boldsymbol{R}(\boldsymbol{u}_{k}, p_{k}).
\end{equation}

The solution is then updated according to:
\begin{equation}
	\begin{pmatrix}
		\boldsymbol{u}^{k+1}\\
		p^{k+1}
	\end{pmatrix}
	=
	\begin{pmatrix}
		\boldsymbol{u}^{k}\\
		p^{k}
	\end{pmatrix}
	+
	\alpha_k
	\begin{pmatrix}
		\delta\boldsymbol{u}^{k}\\
		\delta p^{k}
	\end{pmatrix},
	\quad
	k=0,1,2,\ldots
\end{equation}
where $\alpha_k$ is the Newton step-length parameter at iteration $k$. When no line search is employed, $\alpha_k=1$ and the full Newton step is accepted. If a line search is used, $\alpha_k$ may be reduced below unity to obtain a damped Newton step. Thus, at each Newton iteration, a linear system is solved for the correction $(\delta \boldsymbol{u}_{k}, \delta p_{k})$ to the primary unknowns.

\subsection{Jacobian-Free Newton--Krylov Method}
\label{sec:jfnk}

The nonlinear system is solved using a Jacobian-free Newton--Krylov (JFNK) method, in which Newton's method is combined with a Krylov subspace solver without forming the Jacobian matrix explicitly.

At Newton iteration $k$, the correction $\delta\boldsymbol{z}$ is obtained from the linearised system:
\begin{equation}
	\label{eq:newton_linear_system}
	\boldsymbol{J}_k \, \delta \boldsymbol{z}
	=
	- \boldsymbol{R}(\boldsymbol{z}_k),
\end{equation}
in which the vector of unknowns is:
\begin{equation}
\boldsymbol{z}
=
\begin{pmatrix}
	\boldsymbol{u} \\
	p
\end{pmatrix}.
\end{equation}
The solver applies separate scalings to the pressure unknown and the pressure residual:
\begin{equation}
	\label{eq:solverVariableResidualScaling}
	\widehat{\boldsymbol{z}}
	=
	\begin{pmatrix}
		\boldsymbol{u} \\
		p/p_{\mathrm{scale}}
	\end{pmatrix},
	\quad
	\widehat{\boldsymbol{R}}
	(\widehat{\boldsymbol{z}})
	=
	\begin{pmatrix}
		\boldsymbol{R}_{\boldsymbol{u}}
		(\boldsymbol{u},p_{\mathrm{scale}}\widehat{p}) \\
		c_{\mathrm{scale}}\,
		R_p(\boldsymbol{u},p_{\mathrm{scale}}\widehat{p})
	\end{pmatrix},
	\quad
	\widehat{p}=\frac{p}{p_{\mathrm{scale}}}.
\end{equation}
The default scaling factors are:
\begin{equation}
	\label{eq:solverPressureScale}
	p_{\mathrm{scale}}
	=
	c_{\mathrm{scale}}
	=
	\frac{\displaystyle\sum_P 2\mu_P V_P}
	{\displaystyle\sum_P V_P},
\end{equation}
evaluated at initialisation and subsequently held fixed. The pressure-residual scaling applies to the complete extensive residual in Eq.~\eqref{eq:monolithicResidual}, including its stabilisation contribution. No additional scaling is applied to the displacement unknowns or momentum residuals. This is a numerical block scaling rather than a complete nondimensionalisation: the combined norms used in the convergence tests and the matrix-free perturbation of Eq.~\eqref{eq:Jv_fd} still depend on the unit convention of the remaining quantities.

The nonlinear convergence tests use Euclidean norms of the scaled algebraic residual, solution and step vectors. The Jacobian-free products are evaluated in these scaled variables, and the approximate Jacobian includes the corresponding row and column scalings. For clarity, the following derivation retains the physical-variable notation; the solver applies its scaled equivalent.

The linear system in Eq.~\eqref{eq:newton_linear_system} is solved iteratively using LGMRES \citep{Baker2005}, which augments restarted GMRES with approximate error directions obtained from previous restart cycles to accelerate convergence. Like GMRES, it requires only the action of the Jacobian on a vector, rather than explicit access to the Jacobian matrix.

To improve Krylov convergence, a preconditioner $\boldsymbol{M}$ is introduced and constructed from an approximate Jacobian. The operator $\boldsymbol{M}$ represents the action of an approximate inverse of the Jacobian, i.e.:
\begin{equation}
	\boldsymbol{M} \approx \boldsymbol{J}^{-1}.
\end{equation}
Left preconditioning is employed: the Krylov method is applied to the equivalent system:
\begin{equation}
	\label{eq:preconditionedNewtonSystem}
	\boldsymbol{M}\boldsymbol{J}_k\,\delta\boldsymbol{z}
	=
	- \boldsymbol{M}\boldsymbol{R}(\boldsymbol{z}_k),
\end{equation}
whose Krylov iterates approximate the Newton correction $\delta\boldsymbol{z}$ directly, so that no subsequent recovery of the correction is required. The linear iteration is terminated when the preconditioned residual norm, $\|\boldsymbol{M}[\boldsymbol{R}(\boldsymbol{z}_k)+\boldsymbol{J}_k\delta\boldsymbol{z}]\|$, has decreased by the prescribed relative tolerance with respect to its initial value (Table~\ref{tab:solverSettings}).

The Krylov solver requires the action of the preconditioned operator $\boldsymbol{M}\boldsymbol{J}_k$ on a Krylov basis vector $\boldsymbol{v}$. The Jacobian action on $\boldsymbol{v}$ is evaluated first, using a finite-difference directional derivative:
\begin{equation}
	\label{eq:Jv_fd}
	\boldsymbol{J}_k\boldsymbol{v}
	\approx
	\frac{
		\boldsymbol{R}(\boldsymbol{z}_k+\epsilon\boldsymbol{v})
		-
		\boldsymbol{R}(\boldsymbol{z}_k)
	}{\epsilon},
\end{equation}
and the preconditioner is then applied to the result,
$\boldsymbol{M}(\boldsymbol{J}_k\boldsymbol{v})$.

The perturbation parameter $\epsilon$ must balance truncation and round-off errors and is determined from the direction $\boldsymbol{v}$ passed to the Jacobian action. A perturbation rule available in PETSc \citep{PETSc2026} scales the step with the current solution norm and inversely with the norm of the perturbation direction:
\begin{equation}
	\epsilon
	\sim
	e_{\mathrm{rel}}
	\frac{
		\sqrt{1+\|\boldsymbol{z}_k\|}
	}{
		\|\boldsymbol{v}\|
	},
\end{equation}
where $e_{\mathrm{rel}}$ estimates the square root of the relative error in the nonlinear residual evaluation. For residuals evaluated to floating-point accuracy, it is typically of order $\sqrt{\epsilon_{\mathrm{mach}}}$.

\subsection{Preconditioning strategy}
\label{sec:preconditioner}

In the current work, the preconditioner is defined by an approximate compact-stencil block Jacobian, in which each block of the displacement--pressure system is represented by a low-order finite-volume approximation, yielding a sparse block-structured operator. The approximate Jacobian provides the operator from which the preconditioning action is constructed, while the Jacobian-vector products used by the Krylov method continue to be evaluated matrix-free about the current nonlinear iterate. The compact preconditioning operator uses coefficients that are independent of the evolving nonlinear solution state. Unless otherwise stated in the benchmark description, the preconditioning matrix and its associated setup are constructed once and reused across Newton iterations and load increments. The manufactured-solution calculations instead reassemble the preconditioner at every Newton iteration. In either case, the Jacobian-free products are evaluated about the current nonlinear iterate.

A block-split preconditioning strategy is employed, in which the displacement and pressure components are treated separately. The resulting block subproblems are solved approximately using algebraic multigrid methods, as described in Section~\ref{sec:formation_of_the_block_preconditioner}.

\subsubsection{Approximate Jacobian Discretisation}

The nonlinear residual in Eq.~\eqref{eq:monolithicResidual} contains the momentum component $\boldsymbol{R}_{\boldsymbol{u}}(\boldsymbol{u},p)$ and the pressure component $R_p(\boldsymbol{u},p)$. The corresponding preconditioning matrix therefore has a $2\times2$ block structure with respect to the primary unknowns $\boldsymbol{u}$ and $p$.

The assembled block approximation is denoted by:
\begin{equation}
	\label{eq:approximateJacobian}
	\tilde{\boldsymbol{J}}
	=
	\begin{pmatrix}
		\tilde{\boldsymbol{J}}_{\boldsymbol{u}\boldsymbol{u}} &
		\tilde{\boldsymbol{J}}_{\boldsymbol{u}p} \\
		\tilde{\boldsymbol{J}}_{p\boldsymbol{u}} &
		\tilde{\boldsymbol{J}}_{pp}
	\end{pmatrix}
	\;\approx\;
	\begin{pmatrix}
		\dfrac{\partial \boldsymbol{R}_{\boldsymbol{u}}}{\partial \boldsymbol{u}} &
		\dfrac{\partial \boldsymbol{R}_{\boldsymbol{u}}}{\partial p} \\
		\dfrac{\partial R_{p}}{\partial \boldsymbol{u}} &
		\dfrac{\partial R_{p}}{\partial p}
	\end{pmatrix},
\end{equation}
where the four block approximations are defined below. For comparison, the corresponding exact finite-strain block linearisations are derived in Appendix~\ref{app:jacobianBlocks}, making explicit the geometric and constitutive terms omitted from the compact preconditioning operator.

The $\tilde{\boldsymbol{J}}_{\boldsymbol{u}\boldsymbol{u}}$ block approximates the discrete derivative of the momentum residual with respect to the displacement unknowns. Entrywise, for cells $P,Q\in\mathcal{P}$ and displacement components $i,j$:
\begin{equation}
	\left( \tilde{\boldsymbol{J}}_{\boldsymbol{u}\boldsymbol{u}} \right)_{P_i,Q_j}
	\approx
	\frac{\partial (\boldsymbol{R}_{\boldsymbol{u}})_{P_i}}{\partial u_{Q_j}} .
\end{equation}

The displacement block is based on the compact diffusion operator used in the standard segregated finite-volume solid-mechanics procedure and previously employed as a JFNK preconditioner by \citet{Cardiff2026} and \citet{Batistic2026}. For the mixed formulation considered here, the implicit stiffness coefficient is $K^{\mathrm{imp}}=2\mu$, as defined in Section~\ref{sec:momentumStabilisation}. The quasi-static displacement block acts on a perturbation $\delta\boldsymbol{u}$ as:
\begin{equation}
	\label{eq:Juu_pc_discrete}
	\left(
	\tilde{\boldsymbol{J}}_{\boldsymbol{u}\boldsymbol{u}}
	\,\delta\boldsymbol{u}
	\right)_P
	\approx
	\sum_{f\in\mathcal{F}_P}
	K_f^{\mathrm{imp}}
	|\Gamma_f|
	\hat{\delta}_f
	\left(
	\delta\boldsymbol{u}_{N_f}
	-
	\delta\boldsymbol{u}_P
	\right),
\end{equation}
with the corresponding boundary-face contributions imposed according to the displacement boundary conditions. Here $K_f^{\mathrm{imp}}$ is the face-interpolated implicit stiffness coefficient and $\hat{\delta}_f=(\boldsymbol{n}_f\cdot\boldsymbol{d}_f)^{-1}$ is the coefficient of the non-orthogonal-corrected two-point gradient of Section~\ref{sec:momentumStabilisation}; the explicit non-orthogonal correction is not included in the preconditioning matrix. Thus, Eq.~\eqref{eq:Juu_pc_discrete} is the vector counterpart, with $\hat{\delta}_f$ in place of $\delta_f$, of the compact two-point Laplacian discretisation introduced in Eq.~\eqref{eq:secondOrderPressureLaplacian}.

The magnitude of the cell diagonal of this block also defines the face weighting of the pressure stabilisation (Section~\ref{sec:pressureStabilisation}). Let $\mathcal{F}_P^{\mathrm{i}}$ denote the internal faces of cell $P$, including faces on periodic and processor interfaces, and $\mathcal{F}_P^{\mathrm{u}}$ its boundary faces on which displacement is prescribed. The positive diagonal magnitude is:
\begin{equation}
	\label{eq:approximateMomentumDiagonal}
	a_{\boldsymbol{u},P}
	=
	\sum_{f\in\mathcal{F}_P^{\mathrm{i}}}
	2\mu_f\,|\Gamma_f|\,\hat{\delta}_f
	+
	\sum_{f\in\mathcal{F}_P^{\mathrm{u}}}
	2\mu_f\,|\Gamma_f|\,\hat{\delta}_f^{\,\mathrm{b}},
\end{equation}
where $\hat{\delta}_f^{\,\mathrm{b}}$ is the two-point coefficient based on the normal distance from the cell centroid to a prescribed-displacement face. Boundary faces on which a traction is prescribed impose a face-normal gradient rather than a value and contribute no term, and neither do the empty faces of two-dimensional cases. No under-relaxation of the operator is applied in the calculations reported here. The face weighting is the reciprocal of the linearly interpolated positive coefficient $a_{\boldsymbol{u},P}/V_P$:
\begin{equation}
	\label{eq:pressureFaceWeighting}
	r_{A,f}
	=
	\left[
	w_f\frac{a_{\boldsymbol{u},P}}{V_P}
	+(1-w_f)\frac{a_{\boldsymbol{u},N_f}}{V_{N_f}}
	\right]^{-1},
\end{equation}
at internal faces, where $w_f$ is the face interpolation weight. At an uncoupled physical boundary face, $a_{\boldsymbol{u},P}/V_P$ is extrapolated from the owner cell, giving $r_{A,f}=V_P/a_{\boldsymbol{u},P}$; periodic and processor interfaces use the neighbouring values across the interface. The weighting has dimensions $\mathrm{m^2/Pa}$ and is evaluated on first use, recomputed when the time index or time-step size changes, and otherwise held fixed.

For spatially uniform $\mu$, the geometric factor introduced in Eq.~\eqref{eq:faceWeightingGeometricFactor} is therefore:
\begin{equation}
G_P=\frac{a_{\boldsymbol{u},P}}{2\mu V_P},
\quad
g_f=\left[w_fG_P+(1-w_f)G_{N_f}\right]^{-1},
\end{equation}
at internal faces, with $g_f=G_P^{-1}$ at uncoupled physical boundary faces. Together with Eq.~\eqref{eq:approximateMomentumDiagonal}, these expressions define $g_f$ entirely in terms of the mesh geometry and displacement boundary conditions.

All calculations reported in the present work are quasi-static, so no inertial contribution appears in Eq.~\eqref{eq:Juu_pc_discrete}. For transient applications, the implementation augments this block with the linearised temporal contribution associated with the selected time discretisation, together with an optional damping contribution; see \citet{Cardiff2026}.

The $\tilde{\boldsymbol{J}}_{\boldsymbol{u}p}$ block approximates the discrete derivative of the momentum residual with respect to the pressure unknowns. Entrywise, for cells $P,Q\in\mathcal{P}$ and displacement component $i$:
\begin{equation}
	\left( \tilde{\boldsymbol{J}}_{\boldsymbol{u}p} \right)_{P_i,Q}
	\approx
	\frac{\partial (\boldsymbol{R}_{\boldsymbol{u}})_{P_i}}{\partial p_Q}.
\end{equation}

As shown in Eq.~\eqref{eq:pressureSurfaceDisc}, pressure enters the momentum residual through the divergence of the isotropic stress contribution $-p\boldsymbol{I}$. The corresponding compact pressure-to-displacement coupling used in the preconditioner is therefore written as:
\begin{equation}
	\label{eq:Jup_divergence}
	\left(
	\tilde{\boldsymbol{J}}_{\boldsymbol{u}p}\,\delta p
	\right)_P
	\approx
	V_P
	\left[
	\nabla_h\cdot
	\left(
	-\delta p\,\boldsymbol{I}
	\right)
	\right]_P.
\end{equation}

The preconditioning block approximates this coupling using the least-squares pressure gradient defined in Eq.~\eqref{eq:leastSquaresGradient}:
\begin{equation}
	\label{eq:Jup_discrete}
	\left(
	\tilde{\boldsymbol{J}}_{\boldsymbol{u}p}\,\delta p
	\right)_P
	\approx
	-\,V_P
	\sum_{f\in\mathcal{F}_P}
	\boldsymbol{a}_{Pf}
	\left(
	\delta p_{N_f}
	-
	\delta p_P
	\right).
\end{equation}

This compact block represents the pressure contribution to the momentum equation within the preconditioning operator.

The nonlinear residual retains the deformation-dependent $J\boldsymbol{F}^{-\mathrm{T}}$ weighting in the pressure traction, whereas the preconditioning block employs the compact small-deformation coupling in Eqs.~\eqref{eq:Jup_divergence} and \eqref{eq:Jup_discrete}.

The $\tilde{\boldsymbol{J}}_{pp}$ block approximates the discrete derivative of the pressure residual with respect to the pressure unknowns. Entrywise, for cells $P,Q\in\mathcal{P}$:
\begin{equation}
	\left( \tilde{\boldsymbol{J}}_{pp} \right)_{PQ}
	\approx
	\frac{\partial (R_p)_P}{\partial p_Q}.
\end{equation}

Using the pressure residual in Eq.~\eqref{eq:monolithicResidual}, and noting that $J_P$ depends on $\boldsymbol{u}$ but not on $p$, the pressure derivative is:
\begin{equation}
	\label{eq:Jpp_exact_compact}
	\frac{\partial (R_p)_P}{\partial p_Q}
	=
	-
	\frac{V_P}{\kappa_P}\,\delta_{PQ}
	+
	\frac{\partial \mathcal S_P}{\partial p_Q},
\end{equation}
where $\delta_{PQ}$ is the Kronecker delta.

The first term in Eq.~\eqref{eq:Jpp_exact_compact} is a negative diagonal compressibility contribution, while the second term depends on the chosen pressure stabilisation. Under the constant-coefficient analytical representation introduced in Eq.~\eqref{eq:generalisedPressureStabilisation}, differentiation of the stabilisation contribution gives:
\begin{equation}
	\label{eq:JppGeneralStabilisationDerivative}
	\frac{\partial\mathcal{S}_P}{\partial p_Q}
	=
	(-1)^{m}
	V_P\tau_P
	\frac{
		\partial\mathcal{L}^{(2m+2)}[p]_P
	}{
		\partial p_Q
	}.
\end{equation}

The assembled pressure block used for preconditioning is not formed from the full derivative of order $2(m+1)$ in Eq.~\eqref{eq:JppGeneralStabilisationDerivative}. Instead, irrespective of the order of the pressure-stabilisation operator used in the nonlinear residual, a compact second-order weighted Laplacian is employed for the pressure-block approximation. Entrywise, this gives:
\begin{equation}
	\label{eq:JppApprox}
	\left(
	\widetilde{\boldsymbol{J}}_{pp}
	\right)_{PQ}
	=
	-
	\frac{V_P}{\kappa_P}\delta_{PQ}
	+
	s_{p,\mathrm{J}}
	\sum_{f\in\mathcal{F}_P}
	|\Gamma_f|\,
	r_{A,f}\,
	\hat{\delta}_f
	\left(
	\delta_{N_fQ}
	-
	\delta_{PQ}
	\right),
\end{equation}
where $s_{p,\mathrm{J}}>0$ denotes the independent scale factor for the pressure-stabilisation contribution in the approximate Jacobian and $\hat{\delta}_f$ is the non-orthogonal-corrected two-point coefficient of Section~\ref{sec:momentumStabilisation}, so that this block shares the implicit coefficients of the momentum Laplacian; the explicit non-orthogonal correction is not included in the preconditioning matrix. The default value of $s_{p,\mathrm{J}}$ is unity. It is independent of the nonlinear-residual coefficient, $s_p^{\mathrm{raw}}$ or $s_p^\star$. The coefficients entering Eq.~\eqref{eq:JppApprox}, including $r_{A,f}$ and the material-dependent quantities used in its construction, are evaluated when the preconditioning matrix is assembled and are subsequently held fixed with that matrix. Since the discrete Laplacian stencil has a negative cell diagonal, its contribution has the same diagonal sign as the compressibility term $-V_P/\kappa_P$.

In the formal incompressible limit $\kappa\rightarrow\infty$, the compressibility contribution vanishes. The remaining compact pressure-Laplacian block admits a constant null mode if its boundary treatment preserves constants. This property must be distinguished from the pressure null space of the complete coupled problem. With displacement prescribed on the entire boundary and no pressure datum imposed, the incompressible pressure is determined only up to an additive constant. By contrast, a prescribed total traction that constrains the normal component fixes the pressure level: the shift $p\mapsto p+C$ changes the total traction by $-C\boldsymbol{n}$. Such a boundary condition therefore removes the constant-pressure gauge freedom from the coupled problem, even if the approximate pressure block retains a constant null mode. All calculations reported here use finite bulk moduli.

The $\tilde{\boldsymbol{J}}_{p\boldsymbol{u}}$ block approximates the discrete derivative of the pressure residual with respect to the displacement unknowns. Entrywise, for cells $P,Q\in\mathcal{P}$ and displacement component $i$:
\begin{equation}
	\left( \tilde{\boldsymbol{J}}_{p\boldsymbol{u}} \right)_{P,Q_i}
	\approx
	\frac{\partial (R_{p})_{P}}{\partial u_{Q_i}} .
\end{equation}

Using the pressure residual in Eq.~\eqref{eq:monolithicResidual}, the direct pressure term is independent of the displacement unknowns, and the coefficients of the pressure-stabilisation operator are held fixed when forming the preconditioning matrix. Consequently, the retained displacement dependence of the pressure residual enters through the volumetric term $(J_P^2-1)/(2J_P)$, giving:
\begin{equation}
	\label{eq:JpuVolumetricDerivative}
	\frac{\partial(R_p)_P}{\partial u_{Qi}}
	=
	-
	V_P
	\frac{1}{2}
	\left(
	1+\frac{1}{J_P^2}
	\right)
	\frac{\partial J_P}{\partial u_{Qi}}.
\end{equation}

For a perturbation direction $\delta\boldsymbol{u}$, the linearised volumetric contribution, with the stabilisation coefficients held fixed, is:
\begin{equation}
	\label{eq:JpuExactAction}
	(\delta R_p)_P
	=
	-
	V_P
	\frac{1}{2}
	\left(
	1+\frac{1}{J_P^2}
	\right)
	J_P
	\left[
	\boldsymbol{F}^{-\mathrm{T}}
	:
	(\nabla\delta\boldsymbol{u})^{\mathrm{T}}
	\right]_P.
\end{equation}
A detailed derivation of this expression is provided in Appendix~\ref{app:Jpu_derivation}.

In the present work, a simplified, small-deformation approximation of this operator is
employed within the preconditioner: 
\begin{equation}
	\boldsymbol{F} \approx \boldsymbol{I},
	\quad
	J \approx 1,
\end{equation}
so that the linearised operator reduces to a divergence form:
\begin{equation}
	(\delta R_p)_P
	\approx
	-
	V_P
	\nabla\cdot\delta\boldsymbol{u}.
\end{equation}

The resulting discrete operator is therefore given by the standard finite-volume divergence stencil:
\begin{equation}
	\left(
	\widetilde{\boldsymbol{J}}_{p\boldsymbol{u}}
	\delta\boldsymbol{u}
	\right)_P
	\approx
	-
	\sum_{f\in\mathcal{F}^{\mathrm{int}}_P}
	\boldsymbol{\Gamma}_f
	\cdot
	\left[
	w_f\delta\boldsymbol{u}_P
	+
	(1-w_f)\delta\boldsymbol{u}_{N_f}
	\right]
	-
	\sum_{f\in\mathcal{F}_P\setminus\mathcal{F}^{\mathrm{int}}_P}
	\boldsymbol{\Gamma}_f
	\cdot
	\delta\boldsymbol{u}_f .
\end{equation}
where $w_f$ is the interpolation weight on internal faces and $\delta\boldsymbol{u}_f$ denotes the displacement perturbation at a boundary face, determined by the corresponding linearised boundary condition.

A deliberate difference in the discrete operators is introduced here: the nonlinear residual evaluates $J$ from the least-squares reconstructed displacement gradient, whereas the approximate $\widetilde{\boldsymbol{J}}_{p\boldsymbol{u}}$ block employs the simpler Gauss face-interpolation divergence in the expression above. This provides a cheaper compact preconditioning operator while retaining the dominant pressure-volumetric-deformation coupling.

This divergence-based approximation also avoids the deformation-dependent tensor weighting present in the exact finite-strain linearisation. Since the Jacobian-free Newton--Krylov method retains the current nonlinear residual in the matrix-free Jacobian action, the preconditioner need only provide an effective approximation to the coupled Jacobian rather than a fully consistent finite-strain linearisation.

\subsubsection{Formation of the block preconditioner}
\label{sec:formation_of_the_block_preconditioner}

The calculations use a lower block-factorisation field-split preconditioner. For the displacement--pressure ordering in Eq.~\eqref{eq:approximateJacobian}, the Schur complement of the assembled approximate Jacobian is:
\begin{equation}
	\label{eq:schurOperator}
	\widetilde{\boldsymbol{S}}
	=
	\widetilde{\boldsymbol{J}}_{pp}
	-
	\widetilde{\boldsymbol{J}}_{p\boldsymbol{u}}
	\widetilde{\boldsymbol{J}}_{\boldsymbol{u}\boldsymbol{u}}^{-1}
	\widetilde{\boldsymbol{J}}_{\boldsymbol{u}p}.
\end{equation}
The inverse in this expression is formal and is not assembled.

The pressure-field preconditioning action is constructed from $\widetilde{\boldsymbol{J}}_{pp}$, following the PETSc pressure-block Schur-preconditioning option \citep{PETSc2026}. This block does not include the displacement-mediated contribution in Eq.~\eqref{eq:schurOperator}. Let $\boldsymbol{B}_{\boldsymbol{u}}$ and $\boldsymbol{B}_p$ denote single applications of HYPRE's BoomerAMG algebraic multigrid preconditioner \citep{HensonYang2002}, constructed from $\widetilde{\boldsymbol{J}}_{\boldsymbol{u}\boldsymbol{u}}$ and $\widetilde{\boldsymbol{J}}_{pp}$, respectively. The resulting approximate inverse action is:
\begin{equation}
	\label{eq:lowerBlockPreconditioner}
	\boldsymbol{M}_{\mathrm{lower}}
	=
	\begin{pmatrix}
		\boldsymbol{B}_{\boldsymbol{u}} & \boldsymbol{0}
		\\[0.5em]
		-\boldsymbol{B}_p
		\widetilde{\boldsymbol{J}}_{p\boldsymbol{u}}
		\boldsymbol{B}_{\boldsymbol{u}}
		&
		\boldsymbol{B}_p
	\end{pmatrix}.
\end{equation}
The preconditioning matrix and its associated setup are reused as described above.

This compact pressure-block approximation avoids constructing the displacement-mediated Schur contribution. Mesh-independent and bulk-modulus-independent iteration counts are not established here, and no comparison with alternative preconditioners is undertaken. Nevertheless, the numerical benchmarks demonstrate that this block approximation supports the algebraically monolithic JFNK solution of the tested linear and nonlinear solid-mechanics problems at the reported finite bulk moduli and stabilisation settings.

\subsection{Full solution algorithm}

Algorithm~\ref{alg:fullJFNK} summarises the monolithic mixed pressure--displacement  JFNK procedure with the default preconditioner-reuse policy. Benchmark-specific departures are stated in Section~\ref{sec:benchmarks}. Although the reported benchmarks are quasi-static, the procedure is expressed in terms of a time step or load increment.
\begin{algorithm}[H]
	\caption{Monolithic mixed pressure--displacement  JFNK solution procedure}
	\label{alg:fullJFNK}
	\begin{algorithmic}[1]
		
		\State Given initial fields $\left(\boldsymbol{u}^{(0)},p^{(0)}\right)$ for the current time step or load increment
		\If{the preconditioning matrix has not yet been constructed}
		\State Assemble $\widetilde{\boldsymbol{J}}$ and construct the block preconditioner $\boldsymbol{M}$
		\EndIf
		\State Set $k \leftarrow 0$
		
		\Loop
		
		\State Evaluate
		$\boldsymbol{R}	\left(\boldsymbol{u}^{(k)},p^{(k)}\right)$ using Eq.~\eqref{eq:monolithicResidual}
		
		\If{a nonlinear convergence criterion specified in Table~\ref{tab:solverSettings}, with any benchmark-specific modification, is satisfied}
		\State Accept the converged solution $\left(\boldsymbol{u}^{(k)},p^{(k)}\right)$ and exit
		\EndIf

		\State Iteratively solve Eq.~\eqref{eq:preconditionedNewtonSystem} for the correction $\left(\delta\boldsymbol{u}^{(k)},\delta p^{(k)}\right)$ using LGMRES, with each Jacobian action evaluated using Eq.~\eqref{eq:Jv_fd} and the preconditioner $\boldsymbol{M}$ applied to the result
		
		\State If a line search is employed, determine $\alpha_k$;
		otherwise set $\alpha_k=1$
		
		\State Update the nonlinear solution
		\[
		\begin{pmatrix}
			\boldsymbol{u}^{(k+1)}
			\\
			p^{(k+1)}
		\end{pmatrix}
		=
		\begin{pmatrix}
			\boldsymbol{u}^{(k)}
			\\
			p^{(k)}
		\end{pmatrix}
		+
		\alpha_k
		\begin{pmatrix}
			\delta\boldsymbol{u}^{(k)}
			\\
			\delta p^{(k)}
		\end{pmatrix}
		\]
		
		\State Set $k \leftarrow k+1$
		
		\EndLoop
		
	\end{algorithmic}
\end{algorithm}

\section{Benchmark Cases}
\label{sec:benchmarks}

This section presents benchmark cases designed to assess complementary aspects of the proposed mixed pressure--displacement  formulation and pressure-stabilisation framework.
A periodic Fourier-mode test first verifies the implemented pressure-stabilisation operators and their reference normalisation. A manufactured-solution problem then verifies spatial accuracy on regular and irregular meshes, including polyhedral cells. The linear Cook's membrane benchmark then examines performance in the near-incompressible regime and the sensitivity to the choice of pressure stabilisation.
Next, the nonlinear (large-strain) Cook's membrane problem extends the assessment to hyperelasticity for both compressible and strongly near-incompressible responses.
Finally, the three cardiac-mechanics benchmarks of \citet{Land2015} (tissue-beam extension, idealised left-ventricle inflation, and active contraction) assess incompressible large-deformation behaviour with transversely isotropic material response, pressure loading on curved three-dimensional geometries, spatially varying fibre architecture, and active contraction.
Together, these cases assess spatial accuracy, stabilisation behaviour, mesh robustness, and applicability of the algebraically monolithic formulation across increasingly challenging material, geometric, and deformation regimes.

Throughout this section, mesh resolution is reported using either a characteristic cell spacing or the number of cells per side, depending on the mesh family and benchmark convention. Consequently, in plots against cell spacing, mesh refinement proceeds towards decreasing values on the horizontal axis, whereas in plots against the number of cells per side, refinement proceeds towards increasing values. This difference in plotting convention should be kept in mind when comparing mesh-refinement trends between the benchmark cases.

Unless a departure is stated in the corresponding benchmark subsection, all coupled calculations use the nonlinear- and linear-solver settings listed in Table~\ref{tab:solverSettings}.

\begin{table}[tbp]
	\centering
	\caption{Solver settings common to the benchmark calculations. The nonlinear convergence tests use the Euclidean norms of the scaled residual, solution and step vectors of Section~\ref{sec:jfnk}.}
	\label{tab:solverSettings}
	\begin{tabular}{p{0.44\linewidth}p{0.50\linewidth}}
		\hline
		Setting & Value \\
		\hline
		Nonlinear solver & Newton's method with the full step, $\alpha_k=1$; no line search \\
		Nonlinear residual tolerance, relative to the initial residual norm & $10^{-6}$ \\
		Nonlinear step tolerance, relative to the solution norm & $10^{-6}$ \\
		Nonlinear absolute residual tolerance & $10^{-50}$, inactive in practice \\
		Maximum nonlinear iterations per time step or load increment & $1000$ \\
		Linear solver & LGMRES \\
		Preconditioning side and linear convergence norm & left preconditioning; preconditioned residual norm \\
		Linear relative tolerance, applied to the preconditioned residual norm & $10^{-3}$ \\
		Linear absolute and divergence tolerances & $10^{-50}$ and $10^{4}$ \\
		Maximum linear iterations per solve & $10\,000$ \\
		Approximation-space dimension per restart cycle & $200$ in total, of which $2$ are augmentation (error-approximation) vectors and $198$ are Krylov directions \\
		Jacobian action & matrix-free finite difference, Eq.~\eqref{eq:Jv_fd}, with the PETSc default step rule $\epsilon=e_{\mathrm{rel}}\sqrt{1+\|\boldsymbol{z}_k\|}/\|\boldsymbol{v}\|$ and $e_{\mathrm{rel}}=\sqrt{\epsilon_{\mathrm{mach}}}$ \\
		Preconditioner & block-split Schur form of Section~\ref{sec:preconditioner}, lower triangular, with one BoomerAMG application per block; assembled once and reused for all Newton iterations and increments \\
		\hline
	\end{tabular}
\end{table}

\subsection{Fourier verification of the pressure-stabilisation operators}
\label{sec:fourier_verification}

This test verifies the discrete spectral response and reference normalisation of the pressure-stabilisation operators introduced in Section~\ref{sec:pressureStabilisation}.
Prescribed Fourier modes are used to compare the computed stabilisation contribution with the analytical symbols derived in Appendix~\ref{app:fourier_stabilisation}. The test isolates the pressure operator: no coupled pressure--displacement  problem is solved.

\subsubsection{Problem definition}
\label{sec:fourier_verification_problem}

The test is defined on the two-dimensional square domain $\Omega=[0,L]^2$, with $L=1~\mathrm{m}$, discretised using uniform $N\times N$ Cartesian meshes with $N=16,32,64$ and spacing $h=L/N$. Opposite boundaries are paired periodically, so that:
\begin{equation}
p(0,y)=p(L,y),
\quad
p(x,0)=p(x,L).
\end{equation}
Discrete stencils crossing a boundary use neighbouring values from the opposite side of the domain. The same periodic treatment is applied to the intermediate fields in the repeated-Laplacian operators.

The face weighting is prescribed as the spatially constant value $r_{A,f}=1~\mathrm{m^2/Pa}$ and is held fixed across the mesh sequence. It is therefore independent of a momentum solve in this test. For the Rhie--Chow-type correction, cell gradients are evaluated by Gauss integration with linear face interpolation, and the compact face-normal gradient uses the orthogonal two-point approximation.

The comparison considers the coupled repeated-Laplacian operators with $m=0,1,2$ and the Rhie--Chow-type difference-of-gradients correction. The separately implemented second-order Laplacian and fourth-order JST-type stabilisers are also evaluated against the $m=0$ and coupled bi-Laplacian ($m=1$) members, respectively, to verify their equivalence under these conditions.

Each operator is evaluated in unnormalised and normalised form, using $s_p^{\mathrm{raw}}=0.37$ and $s_p^\star=0.37$, respectively. The normalised calculations use the two-dimensional full-checkerboard reference, $r_\star=2$. These equal numerical coefficient values do not assign equal strength to the unnormalised and normalised operators. For $m=0$, the unnormalised calculation uses the unnormalised Laplacian with the additional mesh factor $\eta_f$ (Appendix~\ref{app:legacyLaplacian}), whereas the normalised calculation uses Eq.~\eqref{eq:normalisedMOneFaceFlux}, which omits it.

The prescribed cell-centred pressure field is:
\begin{equation}
	\label{eq:fourierVerificationMode}
	p_{i,j}
	=
	\widehat{p}\cos(i\theta_x+j\theta_y),
	\quad
	\widehat{p}=1~\mathrm{Pa},
	\quad
	\theta_q=\frac{2\pi \ell_q}{N},
\end{equation}
where $i,j$ are integer cell indices, $q\in\{x,y\}$, and $\ell_q$ is an integer mode index. The tested dimensionless wavenumbers are:
\begin{equation}
\frac{(\theta_x,\theta_y)}{\pi}
\in
\left\{
( 0,0) ,
\left(\tfrac12,0\right),
(1,0),
\left(\tfrac12,\tfrac12\right),
\left(1,\tfrac12\right),
\left(\tfrac12,1\right),
(1,1),
\left(\tfrac18,0\right)
\right\}.
\end{equation}
All of these modes are admissible on each mesh. They include the constant mode, the full checkerboard, and modes with balanced and unbalanced directional contributions.

\subsubsection{Verification measures}
\label{sec:fourier_verification_measures}

For each prescribed mode, the face stabilisation flux and its weighted discrete divergence are evaluated using the discretisation employed in the mixed formulation. Let $S_{h,P}=\mathcal{S}_P/V_P$ denote the resulting stabilisation contribution per unit volume. Under the stated Cartesian and constant-coefficient assumptions, the analytical response satisfies $S_h=\lambda_{\mathrm{ex}}p$, where $\lambda_{\mathrm{ex}}$ is the Fourier eigenvalue including the coefficient scaling of the operator being tested.

The computed eigenvalue is measured using the volume-weighted Rayleigh quotient:
\begin{equation}
	\label{eq:fourierVerificationRayleigh}
	\lambda_h
	=
	\frac{\sum_P V_P p_P S_{h,P}}
	{\sum_P V_P p_P^2}.
\end{equation}
For non-constant modes, two errors are evaluated:
\begin{equation}
	\label{eq:fourierVerificationErrors}
	\begin{aligned}
		E_\lambda
		&=
		\frac{|\lambda_h-\lambda_{\mathrm{ex}}|}
		{|\lambda_{\mathrm{ex}}|},
		\\
		E_{\mathrm{mode}}
		&=
		\frac{\|S_h-\lambda_{\mathrm{ex}}p\|_V}
		{|\lambda_{\mathrm{ex}}|\|p\|_V},
		\quad
		\|v\|_V^2=\sum_P V_Pv_P^2.
	\end{aligned}
\end{equation}
The first measures agreement of the eigenvalue. The second checks the complete response field and therefore also detects departures from the prescribed Fourier mode that the Rayleigh quotient alone could miss.

The constant mode has $\lambda_{\mathrm{ex}}=0$. To include it in the verification, reference-scaled errors are also evaluated by replacing $|\lambda_{\mathrm{ex}}|$ in Eq.~\eqref{eq:fourierVerificationErrors} with $|\lambda_{\mathrm{ref}}|$. Here $\lambda_{\mathrm{ref}}$ is the analytical full-checkerboard eigenvalue for the same operator, mesh and coefficient settings.

\subsubsection{Verification results}
\label{sec:fourier_verification_results}

Table~\ref{tab:fourier_verification_errors} reports the maximum discrepancies between the computed responses and their corresponding analytical predictions. The unnormalised and normalised formulations are each compared with their own analytical symbols; the columns therefore assess implementation agreement rather than compare stabilisation strength. All applicable error measures satisfy the prescribed tolerance of $10^{-9}$. The maximum relative eigenvalue error is $5.60\times10^{-14}$, while the maximum relative eigenmode error is $4.16\times10^{-11}$. The latter occurs for the sixth-order operator at the smallest tested non-zero grid wavenumber, where the comparatively small eigenvalue amplifies the relative effect of floating-point round-off. The reported discrepancies are therefore consistent with numerical round-off effects rather than a systematic difference between the implemented and analytical discrete operators.

\begin{table}[tbp]
	\centering
	\caption{Maximum errors in the Fourier verification over the tested operators, meshes and modes. Relative errors exclude the constant mode; the reference-scaled eigenmode error includes it.}
	\label{tab:fourier_verification_errors}
	\begin{tabular}{lcc}
		\hline
		Error measure & Unnormalised operators & Normalised operators \\
		\hline
		$E_\lambda$
		& $5.60\times10^{-14}$ & $5.55\times10^{-14}$ \\
		$E_{\mathrm{mode}}$
		& $4.16\times10^{-11}$ & $4.16\times10^{-11}$ \\
		Reference-scaled eigenmode error
		& $5.77\times10^{-15}$ & $5.74\times10^{-15}$ \\
		\hline
	\end{tabular}
\end{table}

The separately implemented Laplacian and generalised $m=0$ operators produce identical response fields in both coefficient conventions. The separately implemented JST-type stabilisation likewise produces the same response as the coupled bi-Laplacian ($m=1$) member. These equalities hold for the discretisations and periodic Cartesian setting tested here. Additional evaluations confirm that the response scales linearly with the prescribed spatially constant face weighting.

\begin{figure}[tbp]
	\centering
	\includegraphics[scale=1]{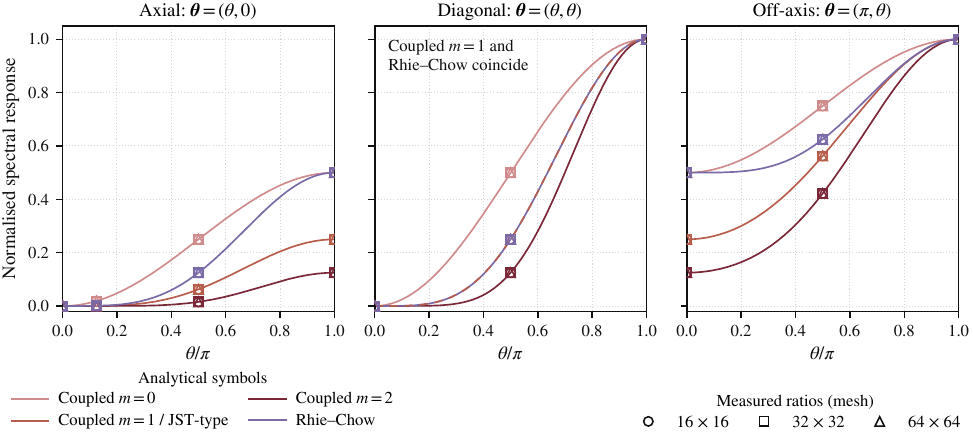}
	\caption{Fourier verification of the pressure stabilisation with full-checkerboard normalisation, $r_\star=2$. Curves show analytical eigenvalue magnitudes divided by the corresponding checkerboard magnitude; markers show the measured ratios on the three meshes. From left to right, the cuts are $(\theta,0)$, $(\theta,\theta)$ and $(\pi,\theta)$.}
	\label{fig:fourier_verification_cuts}
\end{figure}

Figure~\ref{fig:fourier_verification_cuts} compares the analytical spectra with the measured responses of the normalised operators on the three meshes. The plotted quantity is $|\lambda_h|/|\lambda_{\mathrm{ref}}|$ for the measurements, with the corresponding analytical ratio shown by the curves. Since $S_h=\lambda p$ for a Fourier eigenmode, this ratio expresses the stabilisation-response magnitude relative to that of the full checkerboard. The axial, diagonal and off-axis cuts show how the stabilisation response depends on the directional wavenumber contributions. For the axial and diagonal cuts, the response vanishes as the wavenumber approaches zero, corresponding to a spatially constant pressure mode. The response increases towards grid-scale oscillations, reaching the common reference value at the full checkerboard. At intermediate wavenumbers, the higher-order coupled operators exhibit smaller normalised responses, indicating greater selectivity towards the highest-wavenumber pressure modes. The off-axis cut retains a non-zero response at $\theta=0$, since one coordinate direction is already at its Nyquist wavenumber.

Normalising each response by its corresponding full-checkerboard magnitude allows the relative spectral behaviour of the operators to be compared independently of differences in their reference magnitudes. The plotted ratios therefore highlight spectral selectivity, while Table~\ref{tab:fourier_verification_errors} verifies the complete analytical response, including coefficient scaling, for both the unnormalised and normalised implementations. This plotting normalisation does not itself modify the implemented stabilisation operators.

At the full-checkerboard reference, all normalised operators give $\lambda_h=-s_p^\star r_A/h^2$ to the reported numerical accuracy. The reference scaling therefore matches their response at this mode, while their responses elsewhere differ. For the axial Nyquist mode $(\theta_x,\theta_y)=(\pi,0)$, the normalised coupled responses are $1/2$, $1/4$ and $1/8$ for $m=0,1,2$, respectively, whereas the Rhie--Chow response is $1/2$. These values demonstrate the different directional selectivity at a common full-checkerboard response. Among the coupled operators considered, $m=0$ is the least selective, producing the largest relative response to intermediate-wavenumber modes, whereas $m=2$ is the most selective, producing a smaller response to these modes while retaining the same full-checkerboard response. The $m=1$ operator exhibits intermediate behaviour. This distinction concerns the relative spectral response and does not by itself establish greater accuracy or solver robustness.

Along the diagonal cut, $\theta_x=\theta_y$, the normalised coupled $m=1$ and Rhie--Chow responses coincide. This follows from the equal directional contributions and the variance identity in Eq.~\eqref{eq:pressureRCVariance}. Both responses equal $1/4$ at $(\pi/2,\pi/2)$. Their separation on the axial and off-axis cuts distinguishes the coupled dependence on $A^2$ from the Rhie--Chow dependence on $B_2$.

The mesh sequence also verifies the response scaling at fixed dimensionless wavenumber and fixed $r_A$. Doubling $N$ increases the eigenvalue magnitude by a factor of four for every normalised operator and for the unnormalised operators with the exception of the unnormalised $m=0$ formulation. For that formulation, the additional factor $\eta\propto h^2$ cancels the $h^{-2}$ dependence, giving a mesh-independent eigenvalue at fixed dimensionless wavenumber. This comparison checks operator scaling rather than smooth-solution convergence, because the physical wavelength changes as the mesh is refined.

The results verify the analytical symbols, reference normalisation and stated operator equivalences under periodic Cartesian conditions with constant coefficients. The convergence of the complete mixed formulation is examined separately in the following manufactured-solution test.

\subsection{Manufactured solution}
\label{sec:mms}

The method of manufactured solutions is used to verify the spatial accuracy of the mixed pressure--displacement  formulation. Since the purpose of this test is to assess spatial convergence rather than compare stabilisation strategies, the $m=1$ member (coupled bi-Laplacian, fourth differential order) is employed throughout in its unnormalised form, Eq.~\eqref{eq:pressureStabilisationFaceFlux}. The pressure- and momentum-stabilisation coefficients are $s_p^{\mathrm{raw}}=0.125$ and $s_{\mathrm{m}}=0.1$, respectively. The pressure-stabilisation coefficient in the approximate Jacobian, defined in Eq.~\eqref{eq:JppApprox}, is $s_{p,\mathrm{J}}=1$.
These calculations depart from the common solver settings of Table~\ref{tab:solverSettings} as follows: the linear relative tolerance is $10^{-4}$ with at most $100$ iterations per solve, the nonlinear step tolerance and iteration limit take the PETSc defaults of $10^{-8}$ and $50$, respectively, the preconditioner is re-assembled at every Newton iteration, and the algebraic multigrid uses tuned coarsening and interpolation parameters.

\subsubsection{Problem definition}
\label{sec:mms_problem}

The problem consists of a $0.2 \times 0.2 \times 0.2~\mathrm{m}^3$ cube composed of a linear elastic material with:
\begin{equation}
E = 200~\mathrm{GPa},
\quad
\nu = 0.3.
\end{equation}
Inertial effects are neglected, giving a quasi-static equilibrium
problem.

The prescribed manufactured displacement field follows the trigonometric verification problem employed by \citet{Cardiff2026}, which originates from the work of \citet{MazzantiThesis2025}. Related manufactured-solution verification is also presented by \citet{Mazzanti2025}. Throughout this section,  the superscript $\mathrm{MMS}$ denotes an analytical manufactured field, against which the corresponding numerical solution is compared. The manufactured displacement field is prescribed as:

\begin{equation}
	\label{eq:mmsDisplacement}
	\boldsymbol{u}^{\mathrm{MMS}}
	=
	\begin{pmatrix}
		a_x \sin(k_x x)\sin(k_y y)\sin(k_z z)\\
		a_y \sin(k_x x)\sin(k_y y)\sin(k_z z)\\
		a_z \sin(k_x x)\sin(k_y y)\sin(k_z z)
	\end{pmatrix},
\end{equation}
where $x$, $y$ and $z$ denote reference coordinates. The amplitudes are:
\begin{equation}
a_x = 2\,\text{\textmu m},
\quad
a_y = 4\,\text{\textmu m},
\quad
a_z = 6\,\text{\textmu m}.
\end{equation}

To express the trigonometric arguments in dimensionless form, the spatial wavenumbers are defined as:
\begin{equation}
	k_x = 4\pi~\mathrm{m}^{-1},
	\quad
	k_y = 2\pi~\mathrm{m}^{-1},
	\quad
	k_z = \pi~\mathrm{m}^{-1}.
\end{equation}

The corresponding manufactured pressure follows from the small-strain volumetric relation in Eq.~\eqref{eq:pressureEqnSmallStrain}:
\begin{equation}
	\label{eq:mmsPressure}
	p^{\mathrm{MMS}}
	=
	-\kappa
	\nabla\cdot\boldsymbol{u}^{\mathrm{MMS}}.
\end{equation}
The manufactured strain is:
\begin{equation}
	\label{eq:mmsStrain}
	\boldsymbol{\epsilon}^{\mathrm{MMS}}
	=
	\frac{1}{2}
	\left[
	\nabla\boldsymbol{u}^{\mathrm{MMS}}
	+
	\left(
	\nabla\boldsymbol{u}^{\mathrm{MMS}}
	\right)^{\mathrm{T}}
	\right],
\end{equation}
and the corresponding stress is:
\begin{equation}
	\label{eq:mmsStress}
	\boldsymbol{\sigma}^{\mathrm{MMS}}
	=
	2\mu
	\mathrm{dev}
	\left[
	\boldsymbol{\epsilon}^{\mathrm{MMS}}
	\right]
	-
	p^{\mathrm{MMS}}\boldsymbol{I}.
\end{equation}

The manufactured source term is constructed from the prescribed analytical stress field. Following the manufactured-solution implementation of \citet{Cardiff2026}, we define:
\begin{equation}
	\label{eq:mmsBodyForce}
	\boldsymbol{b}^{\mathrm{MMS}}
	=
	\nabla\cdot\boldsymbol{\sigma}^{\mathrm{MMS}},
\end{equation}
such that the quasi-static momentum equation becomes:
\begin{equation}
	\nabla\cdot\boldsymbol{\sigma}
	-
	\boldsymbol{b}^{\mathrm{MMS}}
	=
	\boldsymbol{0}.
\end{equation}
The manufactured source is evaluated analytically at the cell centres and subtracted from the discrete momentum equation. Equivalently, under the conventional physical body-force definition, $\boldsymbol{f}_\mathrm{b}=-\boldsymbol{b}^{\mathrm{MMS}}$. The component-wise expressions for $\boldsymbol{b}^{\mathrm{MMS}}$ are provided in Appendix~\ref{app:mms_body_force}.

\begin{figure}[tbp]
	\centering
	\begin{subfigure}[t]{0.49\linewidth}\centering
		\includegraphics{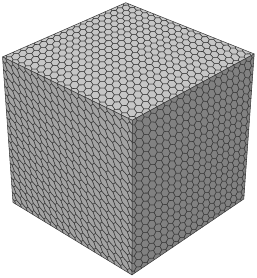}\caption{Cube geometry.}
		\label{fig:MMS_Cube_SigmaXX_a}
	\end{subfigure}\hfill
	\begin{subfigure}[t]{0.49\linewidth}\centering
		\includegraphics{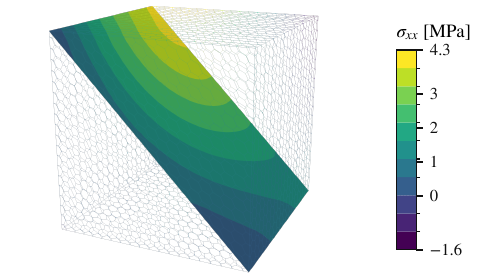}\caption{Representative $\sigma_{xx}$ field.}
		\label{fig:MMS_Cube_SigmaXX_b}
	\end{subfigure}
	
	\caption{Manufactured solution: cube geometry and representative $\sigma_{xx}$ stress field.}
	\label{fig:MMS_Cube_SigmaXX}
\end{figure}

The manufactured displacement field in Eq.~\eqref{eq:mmsDisplacement} is imposed as a Dirichlet boundary condition on all boundaries of the domain. Figure~\ref{fig:MMS_Cube_SigmaXX} illustrates the cubic computational domain and a representative distribution of the $\sigma_{xx}$ stress component.

\subsubsection{Spatial convergence}
\label{sec:mms_convergence}

Three mesh families are considered to assess spatial convergence on both regular and irregular cell arrangements: structured hexahedral, distorted hexahedral, and polyhedral meshes. Following the mesh-generation procedure described by \citet{Cardiff2026}, the structured hexahedral meshes are generated using the OpenFOAM \texttt{blockMesh} utility. The distorted hexahedral meshes are obtained by perturbing the vertices of the corresponding regular meshes, while the polyhedral meshes are constructed from tetrahedral meshes generated using Gmsh and subsequently converted to dual polyhedral meshes using the OpenFOAM \texttt{polyDualMesh} utility.

The initial nominal mesh spacing is $0.04~\mathrm{m}$, and successive refinement levels are generated by halving this spacing. The same unnormalised fourth-order pressure-stabilisation configuration is used for all three mesh families.

\begin{figure}[tbp]
	\centering
	\begin{subfigure}[t]{0.49\linewidth}\centering
		\includegraphics{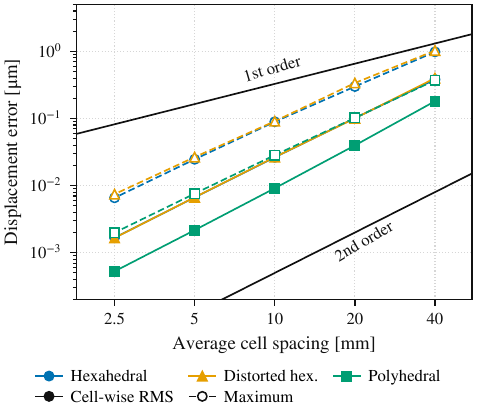}\caption{Displacement error [\textmu m].}
		\label{fig:MMS_Disp_graphs_a}
	\end{subfigure}\hfill
	\begin{subfigure}[t]{0.49\linewidth}\centering
		\includegraphics{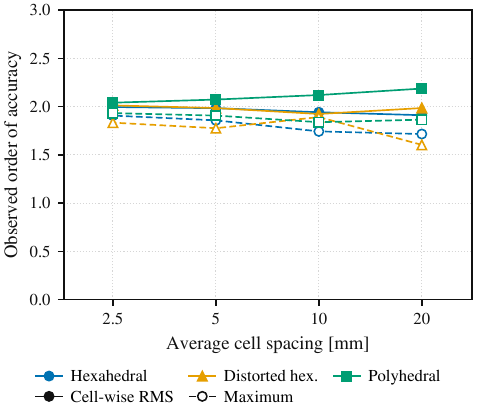}\caption{Observed order of accuracy for displacement.}
		\label{fig:MMS_Disp_graphs_b}
	\end{subfigure}
	
\caption{Displacement errors and observed orders of	accuracy for the three mesh families. Filled symbols with solid	lines show the cell-wise RMS error and open symbols with dashed	lines the maximum error; colours identify the mesh family. The black lines in the error plot indicate first- and second-order slopes.}
\label{fig:MMS_Disp_graphs}
\end{figure}

\begin{figure}[tbp]
	\centering
	\begin{subfigure}[t]{0.49\linewidth}\centering
		\includegraphics{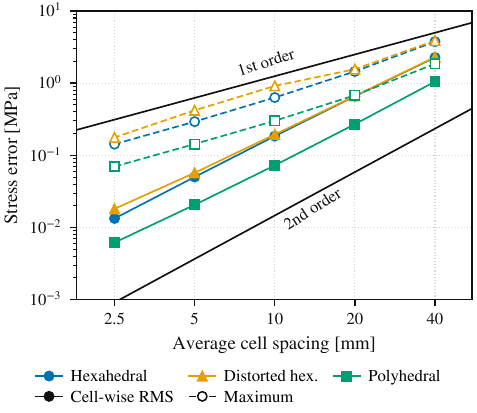}\caption{Stress error [MPa].}
		\label{fig:MMS_stress_graphs_a}
	\end{subfigure}\hfill
	\begin{subfigure}[t]{0.49\linewidth}\centering
		\includegraphics{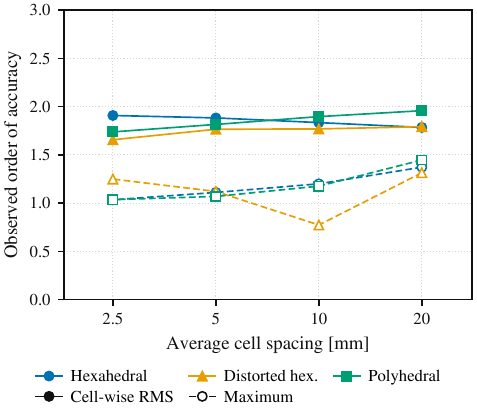}\caption{Observed order of accuracy for stress.}
		\label{fig:MMS_stress_graphs_b}
	\end{subfigure}
	
	\caption{Stress errors and observed orders of accuracy for the three mesh families; symbols and lines as in Figure~\ref{fig:MMS_Disp_graphs}.}
	\label{fig:MMS_stress_graphs}
\end{figure}

\begin{figure}[tbp]
	\centering
	\begin{subfigure}[t]{0.49\linewidth}\centering
		\includegraphics{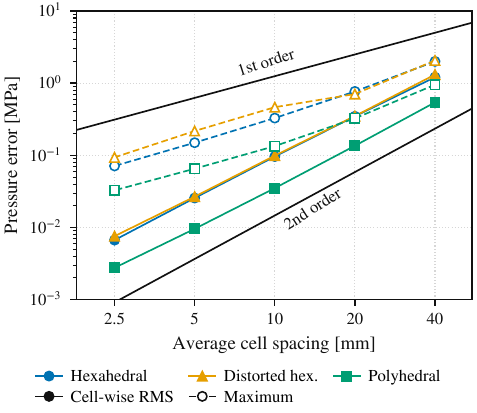}\caption{Pressure error [MPa].}
		\label{fig:MMS_pressure_graphs_a}
	\end{subfigure}\hfill
	\begin{subfigure}[t]{0.49\linewidth}\centering
		\includegraphics{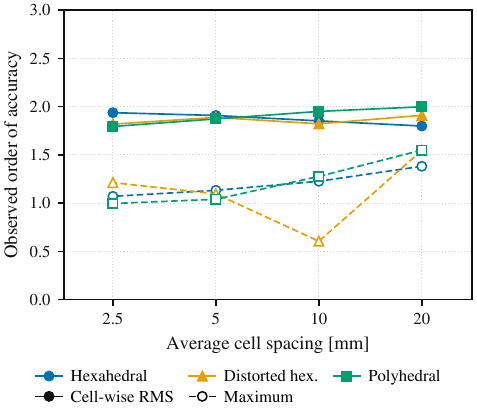}\caption{Observed order of accuracy for pressure.}
		\label{fig:MMS_pressure_graphs_b}
	\end{subfigure}
	
	\caption{Pressure errors and observed orders of accuracy for the three mesh families. The cell-wise RMS error $e_{p,2}$ and the maximum error $e_{p,\infty}$ are defined in	Eq.~\eqref{eq:mmsPressureErrors}; symbols and lines as in Figure~\ref{fig:MMS_Disp_graphs}.}
	\label{fig:MMS_pressure_graphs}
\end{figure}

For each mesh, the numerical displacement, stress and pressure fields are compared with their manufactured counterparts; the resulting errors are reported in Figures~\ref{fig:MMS_Disp_graphs}--\ref{fig:MMS_pressure_graphs}. The pressure error is calculated from the cell-centred pressure $p_h$, obtained as a primary variable of the coupled mixed solve, and the analytical manufactured pressure in Eq.~\eqref{eq:mmsPressure}.
Equivalently, the analytical pressure is obtained from the analytical stress field as $p^{\mathrm{MMS}}=-\mathrm{tr}\left[ \boldsymbol{\sigma}^{\mathrm{MMS}}\right]  /3$. Since the finite bulk modulus fixes the absolute pressure in this case, no mean-pressure correction is applied.

For the pressure field, the cell-wise root-mean-square and maximum errors are:
\begin{equation}
	\label{eq:mmsPressureErrors}
	e_{p,2}
	=
	\left[
	\frac{1}{N}
	\sum_{P=1}^{N}
	\left(
	p_{h,P}
	-
	p^{\mathrm{MMS}}(\boldsymbol{X}_P)
	\right)^2
	\right]^{1/2},
	\quad
	e_{p,\infty}
	=
	\max_{1\leq P\leq N}
	\left|
	p_{h,P}
	-
	p^{\mathrm{MMS}}(\boldsymbol{X}_P)
	\right|,
\end{equation}
where $N$ is the number of cells and $\boldsymbol{X}_P$ is the reference centroid of cell $P$. The quantity $e_{p,2}$ is the normalised discrete $\ell^2$ error, or cell-wise root-mean-square (RMS) error, with equal weight assigned to each cell. It coincides with the volume-weighted RMS error on equal-volume meshes, but generally differs from it on unequal-volume meshes. In Figure~\ref{fig:MMS_pressure_graphs}, $e_{p,2}$ is labelled ``cell-wise RMS'' and $e_{p,\infty}$ ``maximum''; the former is not a volume-weighted approximation of the continuous spatial $L^2$ norm.

For two successive mesh levels with characteristic spacings $h_i$ and $h_{i+1}$, the observed order of accuracy is evaluated as:
\begin{equation}
	q
	=
	\frac{
		\log\left(e_i/e_{i+1}\right)
	}{
		\log\left(h_i/h_{i+1}\right)
	},
\end{equation}
where $e_i$ and $e_{i+1}$ denote the corresponding error norms on two successive mesh levels. Mesh $i$ is the coarser mesh and mesh $i+1$ is the finer mesh, such that $h_i>h_{i+1}$.

Figures~\ref{fig:MMS_Disp_graphs}~and~\ref{fig:MMS_stress_graphs} show systematic error reduction for all three mesh families. The cell-wise RMS displacement error converges at approximately second order on all three mesh families, including the distorted-hexahedral and polyhedral meshes, while the maximum displacement error converges at observed orders between about 1.6 and 1.9. The stress errors also decrease under refinement, although their observed convergence rates are generally lower and show greater dependence on the mesh family and error norm.

This behaviour can be partly explained by the accuracy of the least-squares displacement-gradient reconstruction. The reconstruction is exact for linear fields and is generally first-order accurate on irregular stencils. On regular and sufficiently symmetric meshes, cancellation of the leading truncation-error contributions from opposing neighbours can yield second-order gradient accuracy \citep{Cardiff2026}. Consequently, the reconstructed strain and stress fields can exhibit greater sensitivity to mesh regularity than the primary displacement field.

Figure~\ref{fig:MMS_pressure_graphs} shows that the error in the pressure field, obtained as a primary variable of the coupled mixed solve, decreases under refinement for all three mesh families. The cell-wise RMS pressure error converges at an observed order close to two on the regular hexahedral meshes, with somewhat lower orders on the finest polyhedral and distorted-hexahedral mesh comparisons. The maximum pressure error exhibits generally lower and less uniform convergence orders, particularly on the distorted-hexahedral meshes. Thus the displacement results are accompanied by direct evidence of convergence of the other primary solution variable.

In the present mixed formulation, the stress is reconstructed from both the displacement gradient and the pressure field obtained from the same coupled solve. Its convergence therefore depends on the accuracy of both quantities. The pressure results establish convergence of the primary pressure field, but do not isolate its contribution to the total stress error from the contribution of the reconstructed displacement gradient.

Overall, the results demonstrate convergence of both primary fields, displacement and pressure, on the three mesh families considered using the unnormalised fourth-order pressure-stabilisation operator.

\subsection{Linear Cook's membrane}
\label{sec:linear_cooks_membrane}

The small-strain, plane-strain Cook's membrane benchmark is used to examine the nearly incompressible response of the mixed pressure--displacement  formulation. The tapered panel is clamped along its left edge and subjected to a uniform vertical shear traction on its right edge. The quantity of interest is the vertical displacement of the upper-right corner.

The study examines structured mesh refinement, sensitivity to the pressure-stabilisation coefficient, and the response on an unstructured mesh family. The principal structured comparisons use $s_{\mathrm{m}}=1$, with $s_{\mathrm{m}}=0.1$ providing a supplementary assessment of momentum-stabilisation sensitivity. The momentum and pressure scale factors are defined in Sections~\ref{sec:momentumStabilisation} and~\ref{sec:pressureStabilisation}, respectively.

\subsubsection{Problem definition}
\label{sec:linear_cooks_problem}

\begin{figure}[tbp]
	\centering
	\begin{subfigure}[t]{0.49\linewidth}\centering
		\includegraphics{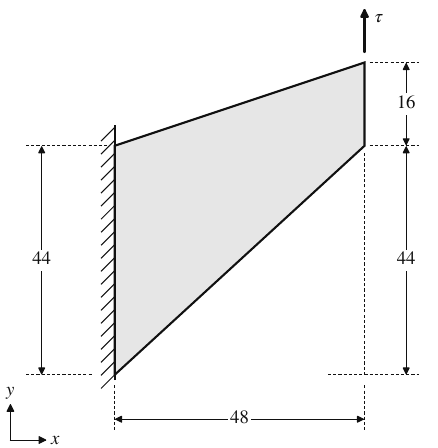}\caption{Case geometry and dimensions.}
		\label{fig:linear_cooks_geometry_a}
	\end{subfigure}\hfill
	\begin{subfigure}[t]{0.49\linewidth}\centering
		\includegraphics{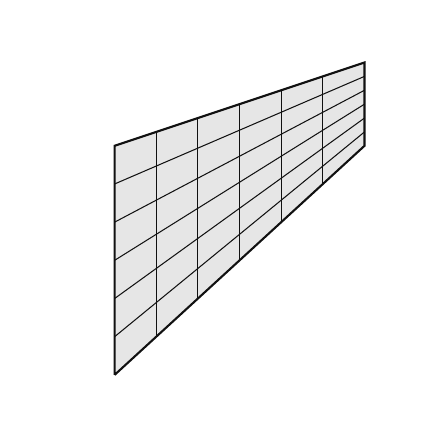}\caption{Mesh 2: $6\times6$ quadrilateral cells.}
		\label{fig:linear_cooks_geometry_b}
	\end{subfigure}
	
	\caption{Linear Cook's membrane: (\subref{fig:linear_cooks_geometry_a}) geometry and boundary conditions for the benchmark configuration \citep{Bijelonja2006,KasperTaylor2000};	(\subref{fig:linear_cooks_geometry_b}) the second structured mesh, containing 36 in-plane cells.}
		\label{fig:linear_cooks_geometry}
\end{figure}

The geometry and boundary conditions follow the linear Cook's membrane configuration considered by \citet{Bijelonja2006} and \citet{KasperTaylor2000}. The dimensions, clamped boundary and applied traction are shown in Figure~\ref{fig:linear_cooks_geometry}. The dimensions in Figure~\ref{fig:linear_cooks_geometry_a} are in metres, as in \citet{Bijelonja2006}; the reported displacements are in millimetres, obtained by rescaling the linear solution to the modulus and traction given below. The remaining in-plane boundaries are traction-free.

For the linear elastic study, the material parameters are:
\begin{equation}
E = 250~\text{MPa}, \quad \nu = 0.4999,
\end{equation}
corresponding to a nearly incompressible response. The applied traction is:
\begin{equation}
\tau = 6.25~\text{kPa},
\end{equation}
where the traction acts in the vertical direction on the free edge. Although this load differs from some benchmark values, the response is linear and the reported displacements have therefore been rescaled for direct comparison.

All simulations are performed using a quasi-static formulation.
The principal pressure-stabilisation comparison considers Rhie--Chow and the coupled generalised even-order Laplacian members $m=0,1,2$. The separately implemented Laplacian and JST-type variants are also retained in the mesh-refinement plots. The connections between these constructions are discussed in Section~\ref{sec:pressureStabilisation}.

The structured comparisons enable the reference normalisation with $r_\star=d=2$, and their pressure coefficients are denoted by $s_p^\star$. The coupled reference divisors for $m=0,1,2$ are $8$, $64$ and $512$, respectively, while the centred Cartesian Rhie--Chow divisor is $8$. For $m=0$, these calculations use the normalised member of Eq.~\eqref{eq:normalisedMOneFaceFlux}. For $m\geq1$ and the Rhie--Chow correction, the coefficient conversion follows Eq.~\eqref{eq:pressureCoefficientConversion}. These choices provide a common Cartesian reference scaling. Because the mapped Cook's membrane meshes do not satisfy the uniform orthogonal-grid assumptions of the Fourier analysis, they do not imply identical spectral radii on the benchmark meshes.

\subsubsection{Structured mesh refinement and stabilisation comparison}
\label{sec:linear_cooks_refinement}

The structured quadrilateral mesh sequence contains $n\times n$ in-plane cells, with $n=3,6,12,24,48,96$. The corresponding cell counts are $9$, $36$, $144$, $576$, $2304$ and $9216$. Successive meshes double the number of subdivisions in each in-plane direction.

The principal comparison uses the normalised pressure coefficient $s_p^\star=10$ and momentum coefficient $s_{\mathrm{m}}=1$. Sensitivity to these coefficients is examined in Section~\ref{sec:linear_cooks_scale_factor}. The upper-right corner displacement is compared with the published mesh-refinement results of \citet{Bijelonja2006}. For the execution-time comparison, the displacement error is defined as:
\begin{equation}
e_d=\left|d_y-d_y^{\mathrm{ref}}\right|,
\end{equation}
where $d_y^{\mathrm{ref}}$ is the displacement obtained with the coupled $m=2$ operator on a $192\times192$ mesh, one refinement level finer than the finest mesh included in the plots, at the corresponding momentum-stabilisation setting. This finer-mesh numerical reference is distinct from the published benchmark curve.

\begin{figure}[tbp]
	\centering
	\begin{subfigure}[t]{0.49\linewidth}\centering
		\includegraphics{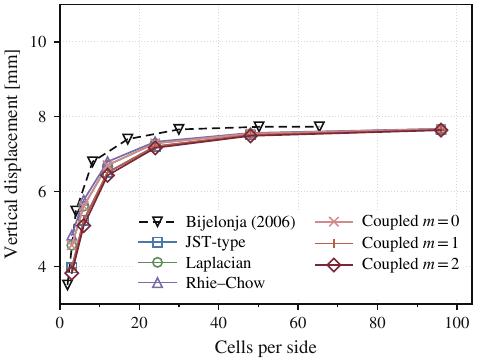}\caption{Upper-right corner displacement.}
		\label{fig:linear_cooks_refinement_a}
	\end{subfigure}\hfill
	\begin{subfigure}[t]{0.49\linewidth}\centering
		\includegraphics{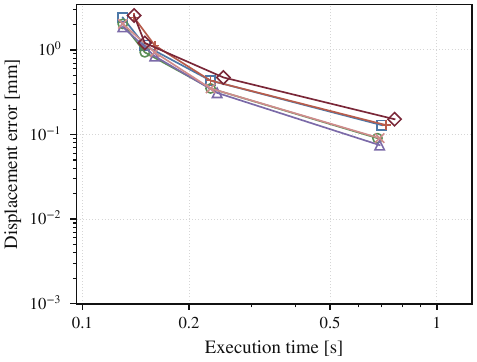}\caption{Execution time and displacement error.}
		\label{fig:linear_cooks_refinement_b}
	\end{subfigure}
	
	\caption{Structured mesh-refinement results for linear Cook's membrane at $s_p^\star=10$ and $s_{\mathrm{m}}=1$. Panel~(\subref{fig:linear_cooks_refinement_a}) includes the published reference results of \citet{Bijelonja2006}. Panel~(\subref{fig:linear_cooks_refinement_b}) uses the numerical displacement reference defined in the text; curve colours and symbols identify the same implementations as in panel~(\subref{fig:linear_cooks_refinement_a}).}
		\label{fig:linear_cooks_refinement}
\end{figure}

Figure~\ref{fig:linear_cooks_refinement_a} shows that the computed displacements increase towards the fine-mesh benchmark response. The methods differ most on the coarser meshes. At this coefficient setting, the Laplacian and generalised $m=0$ curves are nearly coincident, as are the JST-type and generalised $m=1$ curves. These similarities are consistent with their respective second- and fourth-order filtering structures, discussed in Section~\ref{sec:pressureStabilisation}. Exact agreement would additionally require matching discrete stencils, coefficient scaling and boundary treatments. The $m=2$ results lie slightly below the other generalised members on the coarser meshes, while the differences between the implementations decrease with refinement.

The execution-time results in Figure~\ref{fig:linear_cooks_refinement_b} show decreasing displacement error across the displayed refinement points. The methods occupy a similar range of computational cost. However, the plotted execution times are short, so timing variability and fixed computational overheads can influence the apparent differences between methods. Moreover, the error is measured against a numerical reference, rather than a known analytical solution. The cost--error comparison is therefore indicative and is restricted to the chosen stabilisation coefficients, mesh sequence and solver configuration. The corresponding mesh-refinement and cost--error results at the reduced momentum coefficient $s_{\mathrm{m}}=0.1$ are given in Figure~\ref{fig:linear_cooks_refinement_sm01} of Appendix~\ref{app:cooksMomentumSensitivity}.

The corresponding results for $s_{\mathrm{m}}=0.1$ are presented in Appendix~\ref{app:cooksMomentumSensitivity}. The reduced momentum coefficient changes both the coarse-mesh displacement response and the cost--error curves. In particular, some error curves are non-monotone, so a small error at an intermediate mesh should not be interpreted as evidence of uniformly better refinement behaviour.

\subsubsection{Sensitivity to pressure and momentum stabilisation}
\label{sec:linear_cooks_scale_factor}

The pressure-coefficient sensitivity is examined for the coupled members $m=0,1,2$ and the Rhie--Chow correction. The normalised coefficient takes the values $s_p^\star=0.01,0.1,1,10,100,1000$. The principal comparison uses $s_{\mathrm{m}}=1$; the same pressure sweep is repeated at $s_{\mathrm{m}}=0.1$ to assess the dependence on momentum stabilisation. These two momentum settings provide a sensitivity comparison rather than an optimisation of $s_{\mathrm{m}}$ or a complete characterisation of its interaction with $s_p^\star$.

\begin{figure}[tbp]
	\centering
	\begin{subfigure}[t]{0.49\linewidth}\centering
		\includegraphics{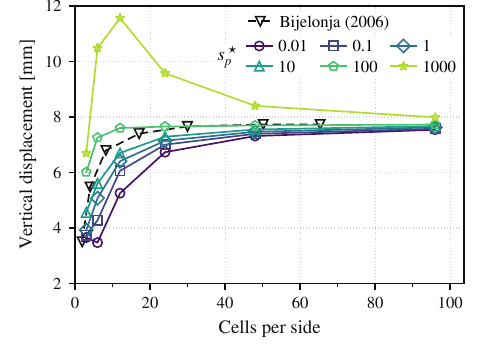}\caption{Coupled $m=0$.}
	\end{subfigure}\hfill
	\begin{subfigure}[t]{0.49\linewidth}\centering
		\includegraphics{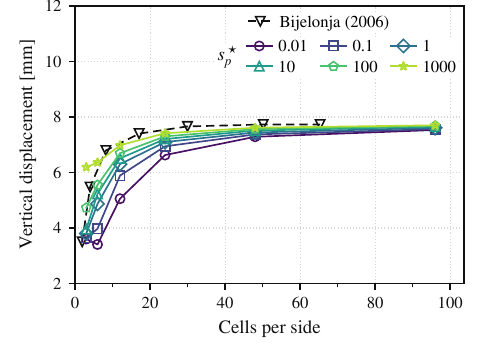}\caption{Coupled $m=1$.}
	\end{subfigure}
	
	\medskip
	\begin{subfigure}[t]{0.49\linewidth}\centering
		\includegraphics{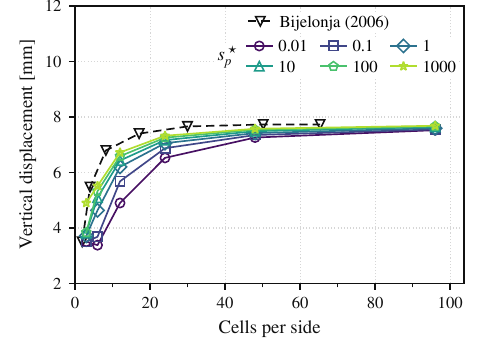}\caption{Coupled $m=2$.}
	\end{subfigure}\hfill
	\begin{subfigure}[t]{0.49\linewidth}\centering
		\includegraphics{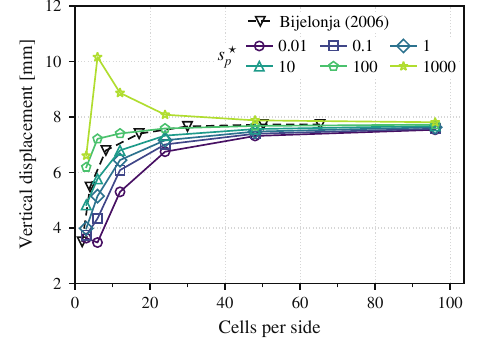}\caption{Rhie--Chow.}
	\end{subfigure}
	\caption{Sensitivity of the upper-right corner displacement	to the normalised pressure-stabilisation coefficient for linear Cook's membrane at $s_{\mathrm{m}}=1$. The legend values denote $s_p^\star=0.01,0.1,1,10,100,1000$. The published benchmark results of \citet{Bijelonja2006} are included for comparison. The normalisation uses the two-dimensional Cartesian full-checkerboard reference. The $m=0$ calculations use the normalised member of Eq.~\eqref{eq:normalisedMOneFaceFlux}.}
		\label{fig:linear_cooks_pressure_scale}
\end{figure}

Figure~\ref{fig:linear_cooks_pressure_scale} shows that the pressure coefficient has its largest influence on the coarse-mesh response, but the magnitude and form of this sensitivity differ between schemes. For $m=0$, the largest coefficient, $s_p^\star=1000$, produces a pronounced non-monotone overshoot, with a peak around the $12\times12$ mesh. Rhie--Chow also produces a coarse-mesh overshoot at this coefficient, with its peak occurring on the $6\times6$ mesh.

The $m=1$ and $m=2$ responses show a smaller spread over the same coefficient range and no comparable overshoot. For these operators, increasing the pressure coefficient generally raises the coarse-mesh displacement, while the curves become closely grouped on the finer meshes. The response therefore depends on the operator as well as its prescribed coefficient; the schemes do not exhibit a common sensitivity curve.

The results at $s_{\mathrm{m}}=0.1$, shown in Figure~\ref{fig:linear_cooks_pressure_scale_sm01}, exhibit a different coarse-mesh behaviour. The large-coefficient overshoots are substantially greater for $m=0$ and Rhie--Chow, and a pronounced overshoot also appears for $m=1$ on the coarsest mesh. The $m=2$ response remains comparatively less sensitive, although it also changes with the momentum coefficient. Thus, the influence of $s_p^\star$ cannot be assessed independently of the momentum-stabilisation setting.

For both momentum settings, the spread between pressure coefficients generally decreases with refinement. Some separation remains at the largest coefficient, particularly for $m=0$, so the finite mesh sequence does not establish coefficient-independent results in every case. The displacement trends are compatible with a diminishing stabilisation influence under refinement, but do not independently verify pressure accuracy or the Cartesian consistency estimates on these mapped meshes.

The Fourier analysis explains differences in the spectral responses of the isolated operators. It does not prescribe a universal ranking of their displacement accuracy in the coupled problem. In particular, the smaller sensitivity observed for some higher-order members in this example does not establish an optimal operator or coefficient for other meshes and loading conditions.

\subsubsection{Unstructured mesh assessment}
\label{sec:linear_cooks_unstructured}

The same material parameters, loading, boundary conditions and upper-right corner displacement measure are used to assess the formulation on an unstructured mesh sequence.

These calculations use the same reference-normalised formulations and coefficients as the structured comparison, $s_p^\star=10$ with $r_\star=2$ and $s_{\mathrm{m}}=1$. The normalisation provides a common Cartesian reference scaling only; it does not establish equal spectral radii of the discrete operators on the unstructured meshes (Section~\ref{sec:pressureStabilisation}). This study therefore assesses the mesh-refinement behaviour of the operators at a common reference coefficient.

\begin{figure}[tbp]
	\centering
	\begin{subfigure}[t]{0.3\linewidth}\centering
		\includegraphics{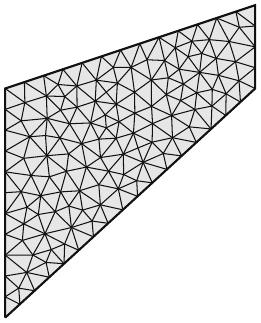}\caption{Unstructured mesh.}
		\label{fig:linear_cooks_unstructured_a}
	\end{subfigure}\hfill
	\begin{subfigure}[t]{0.69\linewidth}\centering
		\includegraphics{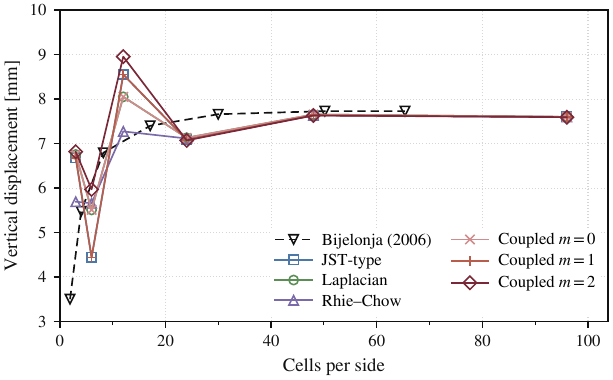}\caption{Displacement under mesh refinement.}
		\label{fig:linear_cooks_unstructured_b}
	\end{subfigure}
	
	\caption{Unstructured-mesh results for linear Cook's membrane using the normalised pressure coefficient $s_p^\star=10$ ($r_\star=2$) and $s_{\mathrm{m}}=1$. Panel~(\subref{fig:linear_cooks_unstructured_b}) includes the published benchmark results of \citet{Bijelonja2006}.}
		\label{fig:linear_cooks_unstructured}
\end{figure}

Figure~\ref{fig:linear_cooks_unstructured} shows the unstructured mesh and the corresponding displacement results, together with the published benchmark results of \citet{Bijelonja2006}.

The coarse-mesh displacements depend on the pressure operator and vary non-monotonically across the first mesh levels. The differences between the implementations decrease on the finer meshes, where their displacements approach the fine-mesh benchmark response. These results demonstrate that the formulation can also recover the benchmark displacement on the tested unstructured sequence.

\subsection{Nonlinear Cook's membrane}
\label{sec:large_strain_cooks_membrane}

The nonlinear Cook's membrane benchmark, which extends the case to the finite strain regime, uses the same tapered plane-strain geometry and boundary conditions as the linear case in Section~\ref{sec:linear_cooks_membrane}, with the dimensions of 	Figure~\ref{fig:linear_cooks_geometry_a} in millimetres (48~mm along the horizontal direction). The left edge is fixed and a uniform vertical traction is applied to the shorter right edge. For the finite-strain hyperelastic problem, the displacement response is evaluated at the midpoint of the loaded edge:
\begin{equation}
\boldsymbol{X}_{\mathrm{mid}}
=
(0.048,\;0.052)~\mathrm{m}.
\end{equation}

The material response is described using the finite-deformation neo-Hookean constitutive law introduced in the mathematical model, with Young's modulus $E = 1.0985\,\mathrm{MPa}$. Two compressibility regimes are considered: a compressible case with $\nu = 0.3$, and a near-incompressible case with $\nu = 0.4999$. The applied vertical traction is $\tau = 62.5\,\mathrm{kPa}$.

A structured quadrilateral mesh sequence is used for both mesh-refinement studies.
For both compressibility regimes, the pressure equation is stabilised using the $m=2$ member of the generalised even-order Laplacian framework in Section~\ref{sec:pressureStabilisation}, corresponding to a sixth-order differential operator, with $s_p^{\mathrm{raw}}=0.125$ and $s_{\mathrm{m}} = 0.1$; the pressure-stabilisation coefficient in the approximate Jacobian is $s_{p,\mathrm{J}}=0.125$.

The traction is applied in 30 load increments, using the common solver settings of Table~\ref{tab:solverSettings}.

\subsubsection{Compressible response}
\label{sec:large_strain_cooks_compressible}

\begin{figure}[tbp]
	\centering
	\begin{subfigure}[t]{0.39\linewidth}\centering
		\includegraphics{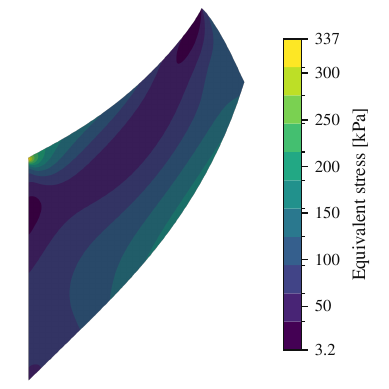}\caption{Equivalent (von Mises) stress field.}
		\label{fig:large_strain_cooks_compressible_a}
	\end{subfigure}\hfill
	\begin{subfigure}[t]{0.59\linewidth}\centering
		\includegraphics{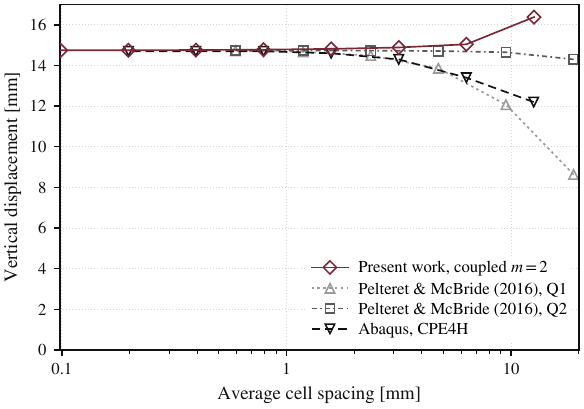}\caption{Reference-point displacement under mesh refinement.}
		\label{fig:large_strain_cooks_compressible_b}
	\end{subfigure}
	
	\caption{Compressible nonlinear Cook's membrane benchmark for $\nu=0.3$: (\subref{fig:large_strain_cooks_compressible_a}) representative deformed configuration coloured by the equivalent (von Mises) Cauchy stress and (\subref{fig:large_strain_cooks_compressible_b}) vertical displacement at the loaded-edge midpoint under mesh refinement, compared with the reference solutions.}
		\label{fig:large_strain_cooks_compressible}
\end{figure}

A representative deformed configuration and the equivalent (von Mises) stress distribution are shown in Figure~\ref{fig:large_strain_cooks_compressible_a}, while the corresponding mesh-refinement behaviour is shown in Figure~\ref{fig:large_strain_cooks_compressible_b}. Reference results from \citet{Pelteret2016} and Abaqus \citep{Abaqus} are included for comparison.

The refined-mesh results are in close agreement with the reference data, providing a benchmark comparison for the compressible finite-strain implementation.

\subsubsection{Strongly near-incompressible response}
\label{sec:large_strain_cooks_incompressible}

\begin{figure}[tbp]
	\centering
	\includegraphics[scale=1]{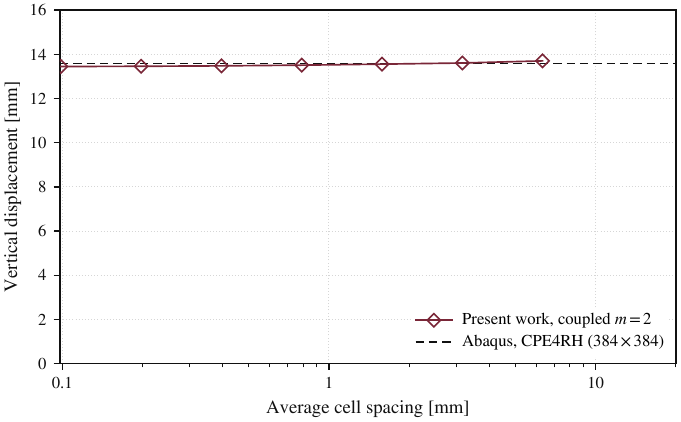}
	\caption{Strongly near-incompressible nonlinear Cook's membrane mesh-refinement result for $\nu=0.4999$ using the $m=2$ sixth-order generalised even-order Laplacian pressure stabilisation. The vertical displacement at $\boldsymbol{X}_{\mathrm{mid}}$ is compared with the independent Abaqus CPE4RH reference result.}
	\label{fig:large_strain_cooks_incompressible}
\end{figure}

For comparison, the displacement prediction from an Abaqus \citep{Abaqus} finite-element simulation is included in Figure~\ref{fig:large_strain_cooks_incompressible}.
The Abaqus analysis used $384\times384$ four-node bilinear plane-strain quadrilateral hybrid elements with reduced integration and hourglass control (Abaqus element type CPE4RH).

Figure~\ref{fig:large_strain_cooks_incompressible} shows that the computed loaded-edge midpoint displacement approaches the independent Abaqus hybrid finite-element result under mesh refinement, with only a small difference remaining on the finest meshes considered. These calculations demonstrate the applicability of the formulation with the $m=2$ pressure-stabilisation operator to the tested strongly near-incompressible finite-strain problem.

\subsection{Heart tissue beam benchmark}
\label{sec:land_beam}

The first benchmark problem of \citet{Land2015}, referred to here as the heart tissue beam benchmark, is considered to assess the mixed pressure--displacement  formulation for incompressible transversely isotropic hyperelasticity. In contrast to the Cook's membrane benchmarks, this case introduces an anisotropic constitutive response and examines large-deformation bending under a pressure load acting normal to the deformed configuration. The benchmark therefore provides a first assessment of the formulation for incompressible cardiac-type tissue mechanics before considering the ventricular geometries in the subsequent test cases.

\subsubsection{Problem definition}
\label{sec:land_beam_problem}

\begin{figure}[tbp]
	\centering
	\begin{subfigure}[t]{0.49\linewidth}\centering
		\includegraphics{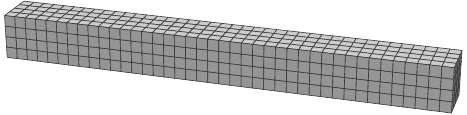}\caption{Reference geometry.}
		\label{fig:land_beam_geometry_a}
	\end{subfigure}\hfill
	\begin{subfigure}[t]{0.49\linewidth}\centering
		\includegraphics{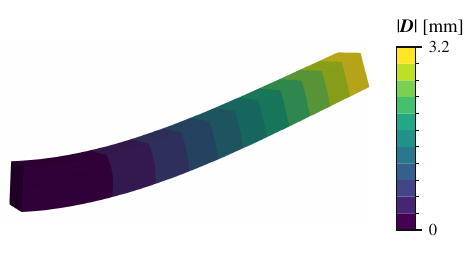}\caption{Representative deformed configuration.}
		\label{fig:land_beam_geometry_b}
	\end{subfigure}
	
	\caption{Heart tissue beam benchmark (\citet{Land2015}, problem 1): reference geometry and representative deformed configuration coloured by the displacement magnitude $|\boldsymbol{D}|$.}
		\label{fig:land_beam_geometry}
\end{figure}

The undeformed geometry is a rectangular beam defined by $x \in [0,10]\,\mathrm{mm}$, $y \in [0,1]\,\mathrm{mm}$ and $z \in [0,1]\,\mathrm{mm}$. The left face, $x=0$, is fixed in all displacement components, and a pressure of $p = 0.004\,\mathrm{kPa}$ is applied to the bottom face, $z=0$, acting normal to the deformed surface (a follower load). The reference geometry and a representative deformed configuration are shown in Figure~\ref{fig:land_beam_geometry}.

The material follows the Guccione-type transversely isotropic constitutive law defined in Section~\ref{sec:guccione}.
The material parameters are $C = 2\,\mathrm{kPa}$, $b_\mathrm{f} = 8$, $b_\mathrm{t} = 2$ and $b_{\mathrm{fs}} = 4$, and the fibre direction is constant and aligned with the long axis of the beam, $\boldsymbol{f}_0 = (1,0,0)$.
The benchmark assumes an incompressible material, which is approximated here using a finite bulk modulus $\kappa = 16\,\mathrm{MPa}$, corresponding to $\kappa/\mu \approx 3.4\times10^{3}$.
The pressure equation is stabilised using the $m=2$ member of the generalised even-order Laplacian framework, corresponding to a sixth-order differential operator, in the unnormalised convention with $s_p^{\mathrm{raw}}=0.1$, and the momentum-stabilisation scale factor is $s_{\mathrm{m}}=0.1$.
Since the influence of pressure-stabilisation order and magnitude has already been examined systematically using the linear Cook's membrane benchmark, the present case uses a single stabilisation configuration and focuses instead on the incompressible transversely isotropic cardiac-material response.

\subsubsection{Benchmark comparison}
\label{sec:land_beam_results}

The primary comparison quantity is the deformed $z$-coordinate of the material point $\boldsymbol{X}_{\mathrm{tip}} = (10,\,0.5,\,1)\,\mathrm{mm}$, which corresponds to the maximum-deflection location used in the benchmark study of \citet{Land2015}. In the reference configuration, this point has $z_{\mathrm{tip}}^{0}=1\,\mathrm{mm}$, so its deformed $z$-coordinate is $z_{\mathrm{tip}} = z_{\mathrm{tip}}^{0} + D_{z,\mathrm{tip}}$, where $D_{z,\mathrm{tip}}$ is the vertical displacement of the monitored point.

Mesh refinement is assessed using $z_{\mathrm{tip}}$ at the stabilisation settings specified above.

\begin{figure}[tbp]
	\centering
	\includegraphics[scale=1]{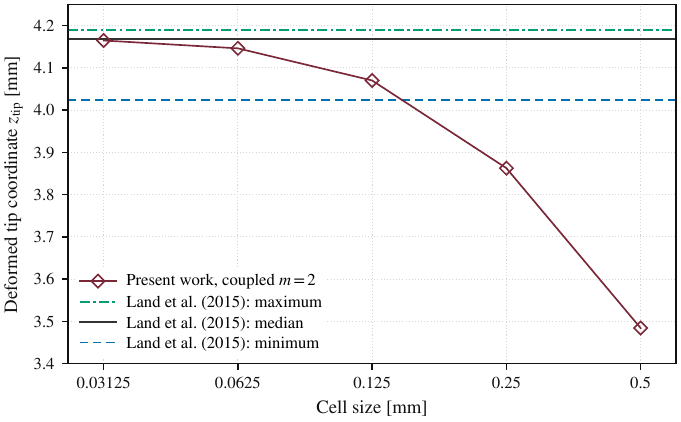}
	\caption{Mesh-refinement convergence of the deformed $z$-coordinate of the monitored point in the heart tissue beam benchmark using the $m=2$ sixth-order generalised even-order Laplacian pressure stabilisation with $s_p^{\mathrm{raw}}=0.1$ and $s_{\mathrm{m}}=0.1$. The horizontal lines indicate the minimum, median and maximum of the 23 reference points extracted from the benchmark results of \citet{Land2015}.}
	\label{fig:land_beam_tip_deflection}
\end{figure}

For comparison with \citet{Land2015}, the minimum, median and maximum deformed tip coordinates are calculated from all 23 extracted reference points. These values are approximately $4.025$, $4.168$ and $4.189~\mathrm{mm}$, respectively, and are shown as horizontal lines in Figure~\ref{fig:land_beam_tip_deflection}. This comparison summarises the extracted reference responses without mapping the degrees of freedom used in the published study onto the cell-size axis used here.

Figure~\ref{fig:land_beam_tip_deflection} shows that the predicted deformed tip coordinate increases under mesh refinement. The three finest-mesh predictions lie within the extracted reference interval, with the finest-mesh prediction close to its median.

\subsection{Idealised left-ventricle inflation benchmark}
\label{sec:land_lv_inflation}

The second benchmark problem of \citet{Land2015} is 
the inflation of an idealised ventricular geometry.
This case extends the heart tissue beam benchmark to a curved three-dimensional ventricular geometry.
In contrast to the transversely isotropic beam case, isotropic material behaviour is recovered here, while the geometry is a truncated ellipsoid representing a simplified left-ventricle-like domain. The pressure load is applied to the inner surface and acts on the deformed configuration.
The purpose of this test is to assess the proposed formulation for near-incompressible large-deformation inflation on a curved three-dimensional geometry, using mesh-refinement behaviour and comparison with published benchmark responses at the stated material and stabilisation settings.

\subsubsection{Problem definition}
\label{sec:land_lv_problem}

The undeformed ventricular geometry is defined analytically as a truncated ellipsoid:
\begin{equation}
	\label{eq:land_lv_geometry}
	\boldsymbol{x}(u,v) =
	\begin{pmatrix}
		r_\mathrm{s} \sin (u) \cos (v) \\
		r_\mathrm{s} \sin (u) \sin (v) \\
		r_\mathrm{l} \cos (u)
	\end{pmatrix},
\end{equation}
where $u$ and $v$ are the longitudinal and circumferential coordinates, respectively. In Eq.~\eqref{eq:land_lv_geometry} $r_\mathrm{s}$ and $r_\mathrm{l}$ are the short- and long-axis radii, respectively. The computational domain is bounded by an inner surface, an outer surface, and an upper (basal) plane. The inner surface is defined using $r_\mathrm{s} = 7\,\mathrm{mm}$ and $r_\mathrm{l} = 17\,\mathrm{mm}$, and the outer surface using $r_\mathrm{s} = 10\,\mathrm{mm}$ and $r_\mathrm{l} = 20\,\mathrm{mm}$. The circumferential coordinate spans $v \in [-\pi,\pi]$, and the longitudinal coordinate is restricted to:
\begin{equation}
u \in
\left[-\pi,-\arccos\left(\frac{5~\mathrm{mm}}{r_\mathrm{l}}\right)\right],
\end{equation}
which defines the basal truncation at $z = 5\,\mathrm{mm}$.

The ventricular wall is modelled using the Guccione-type strain-energy function introduced in Section~\ref{sec:guccione}. Isotropic behaviour is recovered by setting $C=10\,\text{kPa}$ and $b_\mathrm{f}=b_\mathrm{t}=b_{\mathrm{fs}}=1$. The benchmark assumes an incompressible material, which is approximated here using a finite bulk modulus $\kappa=1\,\mathrm{MPa}$, corresponding to $\kappa/\mu=200$.

All displacement components are fixed on the basal plane $z=5\,\mathrm{mm}$. The pressure on the inner surface is increased from zero to $p=10\,\mathrm{kPa}$ in 100 equal load increments and acts normal to the deformed surface. The outer surface is traction-free. The calculations are quasi-static: at each load increment the equilibrium equations are solved with inertia neglected, as for the other benchmarks.

The pressure equation uses the $m=2$ generalised even-order Laplacian stabilisation in the unnormalised convention with $s_p^{\mathrm{raw}}=0.1$, while the momentum-stabilisation coefficient is $s_{\mathrm{m}}=20$. This setting completed the reported mesh-refinement sequence. Preliminary calculations at $s_{\mathrm{m}}=0.1$ did not reliably complete the corresponding loading sequence.

The Cook's membrane study in Section~\ref{sec:linear_cooks_scale_factor} demonstrates sensitivity to both stabilisation coefficients, but does not determine suitable parameter ranges for this finite-strain ventricular problem. The value $s_{\mathrm{m}}=20$ is therefore reported as a configuration that successfully completed the present ventricular mesh-refinement study, rather than as an optimised stabilisation parameter. Although the results demonstrate successful nonlinear calculations at this setting, a systematic assessment of the parameter interval providing robust and efficient convergence for this finite-strain problem is beyond the scope of the present study.

\begin{figure}[tbp]
	\centering
	\begin{subfigure}[t]{0.49\linewidth}\centering
		\includegraphics{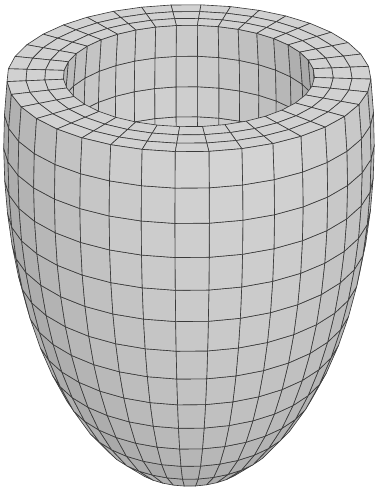}\caption{Reference ventricular geometry.}
		\label{fig:land_lv_geometry_a}
	\end{subfigure}\hfill
	\begin{subfigure}[t]{0.49\linewidth}\centering
		\includegraphics{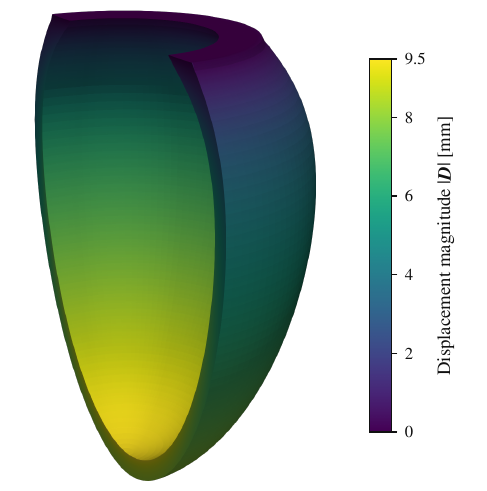}\caption{Inflated configuration.}
		\label{fig:land_lv_geometry_b}
	\end{subfigure}
	
	\caption{Idealised left-ventricle inflation benchmark: (\subref{fig:land_lv_geometry_a}) reference ventricular geometry and (\subref{fig:land_lv_geometry_b}) representative inflated configuration showing the displacement magnitude field $|\boldsymbol{D}|$.}
		\label{fig:land_lv_geometry}
\end{figure}

The ventricular meshes are constructed by generating a structured meridional mesh, spanning the longitudinal and through-wall directions, using the OpenFOAM \texttt{blockMesh} utility; this mesh is then revolved through $360^\circ$ about the ventricular axis with uniform circumferential spacing using the \texttt{extrudeMesh} utility. The resulting meshes are predominantly hexahedral, with triangular-prism cells arising locally at the collapsed apical region. The three mesh levels use $15\times3\times36$, $30\times6\times72$, and $60\times12\times144$ cells in the longitudinal, through-wall, and circumferential directions, respectively, giving $1{,}620$, $12{,}960$, and $103{,}680$ control volumes. These are denoted mesh~1, mesh~2, and mesh~3. The reference geometry and a representative inflated configuration are shown in Figures~\ref{fig:land_lv_geometry_a} and~\ref{fig:land_lv_geometry_b}, respectively.

\subsubsection{Benchmark comparison}
\label{sec:land_lv_results}

The benchmark comparison follows the deformation measures reported by \citet{Land2015}. The primary comparison is the deformation of a longitudinal mid-wall line extending from the apex towards the base. The apical and inflection regions of this line are additionally shown at increased magnification to highlight local differences between the three mesh levels.

\begin{figure}[tbp]
	\centering
	\savebox{\zoomLeftBox}{\begin{subfigure}[t]{184pt}\vspace{0pt}\centering
			\includegraphics{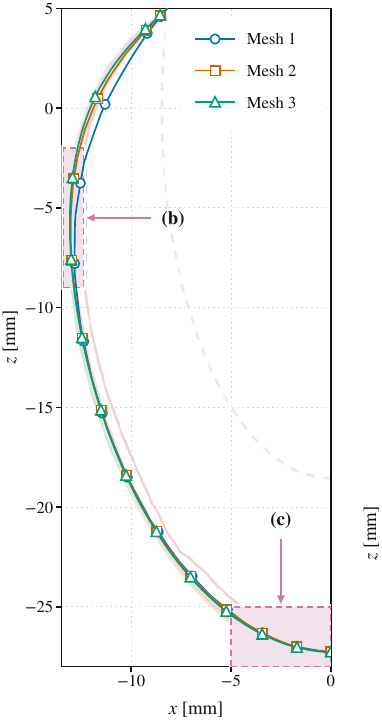}
			\caption{Complete mid-wall line.}\label{fig:land_lv_refinement_a}
	\end{subfigure}}\savebox{\zoomTopBox}{\begin{subfigure}[t]{165pt}\vspace{0pt}\centering
			\includegraphics{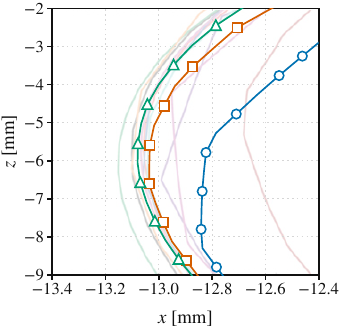}
			\caption{Inflection region.}\label{fig:land_lv_refinement_b}
	\end{subfigure}}\savebox{\zoomBottomBox}{\begin{subfigure}[t]{165pt}\vspace{0pt}\centering
			\includegraphics{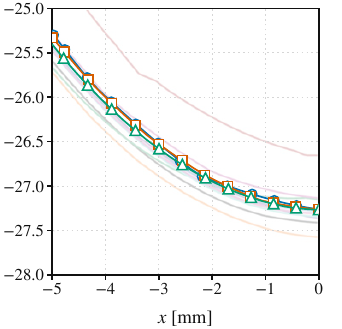}
			\caption{Apical region.}\label{fig:land_lv_refinement_c}
	\end{subfigure}}\usebox{\zoomLeftBox}\hspace{1.5em}\begin{minipage}[t]{165pt}\vspace{0pt}\offinterlineskip
		\usebox{\zoomTopBox}\par
		\vspace{\dimexpr\ht\zoomLeftBox+\dp\zoomLeftBox-\ht\zoomTopBox-\dp\zoomTopBox-\ht\zoomBottomBox-\dp\zoomBottomBox\relax}
		\usebox{\zoomBottomBox}
	\end{minipage}
	\caption{Mesh-refinement response of the idealised left-ventricle inflation benchmark using the $m=2$ sixth-order generalised even-order Laplacian pressure stabilisation with $s_p^{\mathrm{raw}}=0.1$ and $s_{\mathrm{m}}=20$: (\subref{fig:land_lv_refinement_a}) deformation of the complete longitudinal mid-wall line, (\subref{fig:land_lv_refinement_b}) magnified view of the inflection region, and (\subref{fig:land_lv_refinement_c}) magnified view of the apical region. Meshes~1--3 contain 1{,}620, 12{,}960, and 103{,}680 control volumes, respectively. The present results (lines with markers) are overlaid on the published benchmark results of \citet{Land2015} (faint lines without markers).}
	\label{fig:land_lv_refinement}
\end{figure}

Figure~\ref{fig:land_lv_refinement_a} shows the mesh-refinement behaviour of the complete longitudinal mid-wall line, while panels~(\subref{fig:land_lv_refinement_b}) and~(\subref{fig:land_lv_refinement_c}) provide magnified views of the inflection and apical regions, respectively. The deformation profiles become progressively less sensitive to mesh resolution under refinement, with the differences between meshes most apparent in the local apical and inflection regions.

Meshes~2 and~3 lie within the cluster of published results along the complete line, including both magnified regions. The mesh~1 profile departs from the published results in the inflection region, see Figure~\ref{fig:land_lv_refinement_b}, but moves into the cluster under refinement.

\subsection{Idealised left-ventricle active-contraction benchmark}
\label{sec:active_contraction}

The third benchmark problem of \citet{Land2015} is considered to assess the mixed pressure--displacement  formulation for an incompressible, transversely isotropic, actively contracting ventricular geometry. This case extends the idealised left-ventricle inflation benchmark by retaining the same truncated ellipsoidal geometry while introducing anisotropic properties, a non-uniform fibre distribution, and an active stress contribution in the fibre direction.

\subsubsection{Problem definition}
\label{sec:active_contraction_problem}

The undeformed ventricular geometry is identical to that used for the passive inflation benchmark in Section~\ref{sec:land_lv_inflation}. To define the fibre field, a through-wall coordinate $t\in[0,1]$ is introduced, with $t=0$ on the inner surface and $t=1$ on the outer surface, such that $r_\mathrm{s}(t)=7+3t\,\mathrm{mm}$ and $r_\mathrm{l}(t)=17+3t\,\mathrm{mm}$ in Eq.~\eqref{eq:land_lv_geometry}. The fibre angle varies through the wall from $+90^\circ$ on the inner surface to $-90^\circ$ on the outer surface, as $\alpha(t)=90^\circ-180^\circ t$.

The local fibre direction is constructed from the longitudinal and circumferential directions of the ellipsoidal parametrisation as:
\begin{equation}
\boldsymbol{f}_0
=
n\left(
\frac{\partial\boldsymbol{x}}{\partial u}
\right)\sin\left( \alpha(t)\right) 
+
n\left(
\frac{\partial\boldsymbol{x}}{\partial v}
\right)\cos\left( \alpha(t)\right) ,
\end{equation}
where the normalisation operator is:
\begin{equation}
n(\boldsymbol{a})
=
\frac{\boldsymbol{a}}{|\boldsymbol{a}|}.
\end{equation}
The required derivatives are:
\begin{equation}
\frac{\partial\boldsymbol{x}}{\partial u}
=
\begin{pmatrix}
	r_\mathrm{s}(t)\cos (u)\cos (v) \\
	r_\mathrm{s}(t)\cos (u)\sin (v) \\
	-r_\mathrm{l}(t)\sin (u)
\end{pmatrix},
\quad
\frac{\partial\boldsymbol{x}}{\partial v}
=
\begin{pmatrix}
	-r_\mathrm{s}(t)\sin (u)\sin (v) \\
	r_\mathrm{s}(t)\sin (u)\cos (v) \\
	0
\end{pmatrix}.
\end{equation}
The apex, corresponding to $u=-\pi$, is associated with a fibre-direction singularity in this parametrisation, for which the benchmark does not prescribe a particular treatment \citep{Land2015}. Here, the fibre direction is evaluated from the expression above at each cell centre. Cells whose centres lie on the ventricular axis would be assigned the average fibre direction of their neighbouring cells, but no such cells occur in the meshes used.

The ventricular wall is modelled using the transversely isotropic Guccione-type strain-energy function introduced in Section~\ref{sec:guccione}, with $C=2\,\mathrm{kPa}$, $b_\mathrm{f}=8$, $b_\mathrm{t}=2$, and $b_{\mathrm{fs}}=4$. The benchmark assumes an incompressible material, which is approximated here using a finite bulk modulus $\kappa=160\,\mathrm{MPa}$, corresponding to $\kappa/\mu \approx 3.4\times10^{4}$.

Active contraction is introduced through a homogeneous active second Piola--Kirchhoff stress acting in the local fibre direction. The total second Piola--Kirchhoff stress is:
\begin{equation}
	\boldsymbol{S}
	=
	\boldsymbol{S}_{\mathrm{pass}}
	+
	T_\mathrm{a}
	\boldsymbol{f}_0\otimes\boldsymbol{f}_0,
\end{equation}
where $\boldsymbol{S}_{\mathrm{pass}}$ denotes the passive stress contribution and $T_\mathrm{a}$ is the prescribed active fibre tension.

The total second Piola--Kirchhoff stress is pushed forward to the current configuration, and its deviatoric part is retained in the mixed formulation. The resulting Cauchy stress is:
\begin{equation}
	\label{eq:activeMixedCauchyStress}
	\boldsymbol{\sigma}
	=
	\mathrm{dev}\left[
	\frac{1}{J}
	\boldsymbol{F}
	\left(
	\boldsymbol{S}_{\mathrm{pass}}
	+
	T_\mathrm{a}
	\boldsymbol{f}_0\otimes\boldsymbol{f}_0
	\right)
	\boldsymbol{F}^{\mathrm{T}}
	\right]
	-
	p\boldsymbol{I}.
\end{equation}
The spherical stress contribution is represented independently by the pressure unknown $p$.

All displacement components are fixed on the basal plane $z=5\,\mathrm{mm}$, and a pressure acting normal to the deformed inner surface is applied. The benchmark allows the pressure and active tension to be applied in either order or simultaneously \citep{Land2015}; here, both are ramped linearly and simultaneously from zero to their final values, $p=15\,\mathrm{kPa}$ and $T_\mathrm{a}=60\,\mathrm{kPa}$, over 100 equal load increments.

The same stabilisation configuration employed for the passive ventricular inflation benchmark is retained: the $m=2$ sixth-order generalised even-order Laplacian pressure stabilisation is used in the unnormalised convention with $s_p^{\mathrm{raw}}=0.1$ and $s_{\mathrm{m}}=20$.

The meshes are constructed using the same procedure as for the passive inflation benchmark, with $15\times6\times36$, $30\times12\times72$, and $60\times12\times144$ cells in the longitudinal, through-wall, and circumferential directions, respectively, giving $3{,}240$, $25{,}920$, and $103{,}680$ control volumes. Mesh~3 is identical to the finest passive-inflation mesh, while meshes~1 and~2 use twice the through-wall resolution of their passive-inflation counterparts.

\subsubsection{Benchmark comparison}
\label{sec:active_contraction_results}

The benchmark comparison follows the deformation measures reported by \citet{Land2015}. As in the passive inflation problem, the primary comparison is the deformation of a longitudinal mid-wall line extending from the apex towards the base. Magnified views of the apical and inflection regions are additionally considered to highlight local differences between the three mesh levels.

\begin{figure}[tbp]
	\centering
	\savebox{\zoomLeftBox}{\begin{subfigure}[t]{184pt}\vspace{0pt}\centering
			\includegraphics{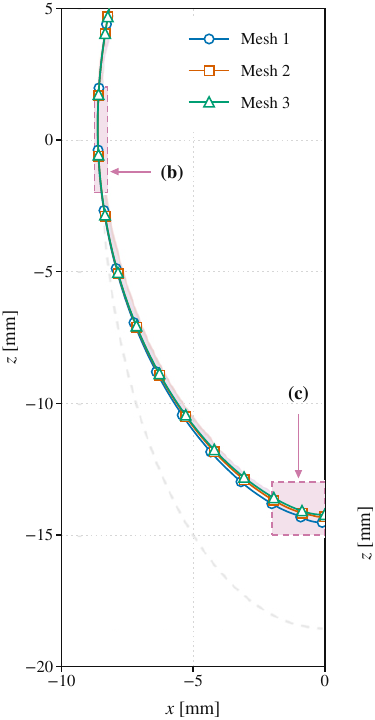}
			\caption{Complete mid-wall line.}\label{fig:land_active_refinement_a}
	\end{subfigure}}\savebox{\zoomTopBox}{\begin{subfigure}[t]{165pt}\vspace{0pt}\centering
			\includegraphics{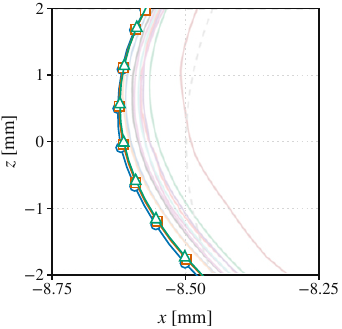}
			\caption{Inflection region.}\label{fig:land_active_refinement_b}
	\end{subfigure}}\savebox{\zoomBottomBox}{\begin{subfigure}[t]{165pt}\vspace{0pt}\centering
			\includegraphics{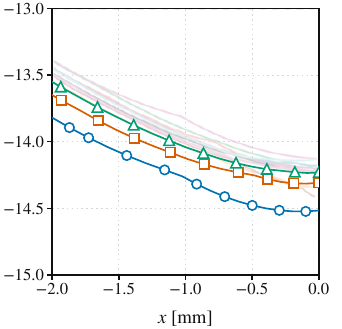}
			\caption{Apical region.}\label{fig:land_active_refinement_c}
	\end{subfigure}}\usebox{\zoomLeftBox}\hspace{1.5em}\begin{minipage}[t]{165pt}\vspace{0pt}\offinterlineskip
		\usebox{\zoomTopBox}\par
		\vspace{\dimexpr\ht\zoomLeftBox+\dp\zoomLeftBox-\ht\zoomTopBox-\dp\zoomTopBox-\ht\zoomBottomBox-\dp\zoomBottomBox\relax}
		\usebox{\zoomBottomBox}
	\end{minipage}
	\caption{Mesh-refinement response of the idealised left-ventricle active-contraction benchmark using the $m=2$ sixth-order generalised even-order Laplacian pressure stabilisation with $s_p^{\mathrm{raw}}=0.1$ and $s_{\mathrm{m}}=20$: (\subref{fig:land_active_refinement_a}) deformation of the complete longitudinal mid-wall line, (\subref{fig:land_active_refinement_b}) magnified view of the inflection region, and (\subref{fig:land_active_refinement_c}) magnified view of the apical region. Meshes~1--3 contain 3{,}240, 25{,}920, and 103{,}680 control volumes, respectively. The present results (lines with markers) are overlaid on the published benchmark results of \citet{Land2015} (faint lines without markers).}
	\label{fig:land_active_refinement}
\end{figure}

Figure~\ref{fig:land_active_refinement_a} shows the mesh-refinement behaviour of the complete longitudinal mid-wall line, while panels~(\subref{fig:land_active_refinement_b}) and~(\subref{fig:land_active_refinement_c}) provide magnified views of the inflection and apical regions, respectively. The global deformation profiles are similar across the three mesh levels, with the remaining mesh dependence most apparent in the magnified apical region. The inflection-region profiles show substantially smaller differences between the refined meshes.

The present predictions lie towards the outer edge of the range of published results. At the apex, the mesh~3 profile lies at the lower edge of the published solutions, with the coarser meshes below it (Figure~\ref{fig:land_active_refinement_c}); in the inflection region, the profiles lie at the more negative-$x$ edge of the published range (Figure~\ref{fig:land_active_refinement_b}). This contrasts with the passive inflation benchmark, where the present results lie within the cluster of published results. The origin of the remaining differences has not been isolated. Identifying their contributions would require a dedicated sensitivity study examining the material parameters, discretisation and other modelling choices.

\section{Conclusions}
\label{sec:conclusions}

An algebraically monolithic cell-centred mixed pressure--displacement  finite-volume formulation has been developed for nonlinear solid mechanics. The formulation combines generalised pressure stabilisation with a Jacobian-free Newton--Krylov (JFNK) solution strategy and a compact block-structured preconditioner.

The principal contributions and findings are:
\begin{itemize}
	
	\item
	A generalised framework for constructing even-order	pressure-stabilisation operators has been introduced using repeated discrete Laplacians. The framework encompasses the classical Laplacian and coupled bi-Laplacian filtering mechanisms, while providing a systematic construction of higher-order members. A complementary directionally split family is introduced for analytical comparison, allowing connections with Rhie--Chow-type stabilisation to be examined under Cartesian assumptions.
	
	\item
	Fourier analysis and reference normalisation provide a systematic means of comparing the spectral selectivity of the stabilisation operators.	At a common full-checkerboard response, increasing the differential order of the coupled family reduces its relative response to lower-wavenumber pressure modes. The spectral crossover theorem further characterises the dependence of the coupled and directionally split responses on directional participation and the selected reference mode.
	
	\item
	A periodic verification study confirms the analytical spectral predictions and the stated equivalences between the tested implementations	to within the reported numerical tolerances. Manufactured-solution calculations demonstrate approximately second-order convergence of the root-mean-square displacement error on regular and irregular meshes. The separately represented pressure unknown, solved together with the displacement, also converges under refinement, with near-second-order cell-wise root-mean-square convergence on regular meshes.
	
	\item
	The proposed algebraically monolithic mixed	finite-volume formulation is solved using JFNK,	without explicit assembly of the exact coupled	Jacobian. A compact block-structured approximate Jacobian provides the preconditioning action, with reuse according to the reported benchmark settings. The numerical studies demonstrate that this relatively simple preconditioning approach supports the reported coupled calculations at finite bulk moduli, without establishing mesh-independent or bulk-modulus-independent iteration counts.
	
	\item
	The benchmark calculations demonstrate the applicability of the formulation to linear and nonlinear solid mechanics, including strongly near-incompressible hyperelasticity, anisotropic cardiac-type materials and active contraction. The pressure-stabilisation operator and the pressure and momentum stabilisation coefficients influence the coarse-mesh response, while differences generally decrease under refinement. The higher-order coupled pressure operators	exhibit greater spectral selectivity and, in the tested Cook's membrane configurations, the $m=2$ member is comparatively less sensitive to coefficient variation. These findings do not establish a universally optimal operator or stabilisation parameter.
	
\end{itemize}

The analysis and verification provide a basis for interpreting and comparing the pressure operators, while the coupled benchmarks establish their numerical behaviour for the configurations examined. Potential extensions include higher-order spatial discretisations and application of the mixed formulation within monolithic fluid--structure interaction.

\section*{Funding}

This work was supported by the European Research Council (Grant No.\ 101088740), and Research Ireland (Grant No. 21/RC/10295\_P2 and 21/SPP/3756). The funders had no role in the study design, data collection and analysis, decision to publish, or preparation of the manuscript.

\section*{Data Availability}

The codes presented are publicly available at \url{https://github.com/solids4foam/solids4foam}, and the cases and plotting scripts are available at \url{https://github.com/solids4foam/solid-benchmarks}.

\section*{Declaration of generative AI and AI-assisted technologies in the manuscript preparation process}

While preparing this work, the authors employed ChatGPT, Grammarly, and the Overleaf AI Assistant as writing aids. Additionally, ChatGPT/Codex and Claude Code coding agents supported the development of the solver implementation. The authors reviewed and revised the material as necessary and assume full responsibility for the content of the publication.

\section*{Acknowledgements}
This project has received funding from the European Research Council (ERC) under the European Union’s Horizon 2020 research and innovation programme (Grant Agreement No.~101088740).
In addition, financial support is gratefully acknowledged from I-Form, funded by Research Ireland (formerly Science Foundation Ireland; Grant No.~21/RC/10295\_P2), co-funded under the European Regional Development Fund and by I-Form industry partners, and from NexSys (Grant No.~21/SPP/3756).
Additionally, the authors wish to acknowledge the DJEI/DES/SFI/HEA Irish Centre for High-End Computing (ICHEC) for the provision of computational facilities and support (\url{https://www.ichec.ie}). Part of this work was carried out using the UCD ResearchIT Sonic cluster, which was funded by UCD IT Services and the UCD Research Office.

\printcredits

\bibliographystyle{unsrtnat}

\bibliography{cas-refs}

\appendix
\numberwithin{equation}{section}
\numberwithin{figure}{section}
\numberwithin{table}{section}

\section{Fourier analysis and normalisation of pressure stabilisation}
\label{app:fourier_stabilisation}

This appendix derives the spectral comparison introduced in Section~\ref{sec:pressureStabilisation}. The analysis assumes a periodic uniform orthogonal Cartesian grid with spacing $h$ in each of the $d$ coordinate directions. The coefficients are frozen and spatially constant. For $N_q$ periodic cells in direction $q$, the admissible wavenumbers satisfy $\theta_q=2\pi\ell_q/N_q$, with integer $\ell_q$. The exact Nyquist mode $\theta_q=\pi$ is therefore admissible only when $N_q$ is even. The Fourier analysis also applies to odd cell counts, but then the exact Nyquist mode is absent from the discrete spectrum. The symbol may still be evaluated at $\theta_q=\pi$ to define the reference normalisation.

The analysis concerns the isolated pressure-stabilisation operator. It does not establish stability or convergence of the full mixed pressure--displacement  discretisation.

\subsection{Directional symbols and the residual sign}

For the coordinate unit vector $\boldsymbol{e}_q$, define:
\begin{equation}
	\label{eq:appDirectionalLaplacian}
	\mathcal{L}_{q,h}[p]_{\boldsymbol{j}}
	=
	\frac{
		p_{\boldsymbol{j}+\boldsymbol{e}_q}
		-2p_{\boldsymbol{j}}
		+p_{\boldsymbol{j}-\boldsymbol{e}_q}
	}{h^2}.
\end{equation}
Substitution of the Fourier mode in Eq.~\eqref{eq:pressureFourierDefinitions} gives:
\begin{align}
	\label{eq:appDirectionalSymbol}
	\begin{array}{rcl}
	\lambda_q
	&=&
	\dfrac{
		e^{\mathrm{i}\theta_q}
		-2+
		e^{-\mathrm{i}\theta_q}}
	{h^2},\\[1em]
	&=&	-\dfrac{4}{h^2}\sin^2(\theta_q/2)
	=
	-\dfrac{4a_q}{h^2}.
	\end{array}
\end{align}
The directional operators commute on this grid. Consequently:
\begin{equation}
	\label{eq:appFamilySymbols}
	\lambda_{\mathrm{c},m}
	=
	\left(\sum_q\lambda_q\right)^{m+1}
	=
	(-1)^{m+1}\frac{4^{m+1}}{h^{2m+2}}A^{m+1},
	\quad
	\lambda_{\mathrm{s},m}
	=
	\sum_q\lambda_q^{m+1}
	=
	(-1)^{m+1}\frac{4^{m+1}}{h^{2m+2}}B_{m+1}.
\end{equation}

For either family, the residual contribution is $(-1)^{m}\tau\mathcal{L}^{(2m+2)}p$, with $\tau>0$. Its symbol is therefore:
\begin{equation}
	\label{eq:appSignedFamilySymbols}
	\lambda_{\mathcal{S}/V,\mathrm{c},m}
	=
	-\tau\frac{4^{m+1}}{h^{2m+2}}A^{m+1},
	\quad
	\lambda_{\mathcal{S}/V,\mathrm{s},m}
	=
	-\tau\frac{4^{m+1}}{h^{2m+2}}B_{m+1}.
\end{equation}
These symbols are non-positive, consistent with the pressure residual in Eq.~\eqref{eq:pressureEqnStabilisedIntensive}. They vanish only for the constant Fourier mode.

For the common Cartesian scaling $\tau=s_p r_A h^{2m}$, the signed symbols can be written as $-(s_p r_A/h^2)\rho$, with the numerical responses defined in Eq.~\eqref{eq:pressureNumericalResponses}. The unnormalised $m=0$ formulation, which contains the additional factor $\eta$, is considered separately in Section~\ref{app:legacyLaplacian}.

\subsection{Ordering before normalisation}

For integer $m\geq0$ and $a_q\geq0$:
\begin{equation}
	\label{eq:appRawOrdering}
	\left(\sum_q a_q\right)^{m+1}
	\geq
	\sum_q a_q^{m+1}.
\end{equation}
For $m\geq1$, the multinomial expansion contains all pure powers $a_q^{m+1}$ together with non-negative mixed products. At least one mixed product is strictly positive whenever two or more $a_q$ are non-zero. It follows that:
\begin{equation}
	\rho_{\mathrm{c},m}\geq\rho_{\mathrm{s},m},
\end{equation}
with equality for $m\geq1$ if and only if at most one directional contribution is non-zero. For $m=0$, the two mathematical families coincide.

For an $r$-directional Nyquist mode, $A=r$ and $B_{m+1}=r$, giving:
\begin{equation}
	\label{eq:appRawDirectionalNyquist}
	\rho_{\mathrm{c},m}=(4r)^{m+1},
	\quad
	\rho_{\mathrm{s},m}=4^{m+1} r,
	\quad
	\frac{\rho_{\mathrm{c},m}}{\rho_{\mathrm{s},m}}=r^{m}.
\end{equation}
For $m\geq1$ and a common physical prefactor, equal raw coefficients produce different responses when more than one direction participates.

\subsection{Reference normalisation and directional participation}

The reference factors in Eq.~\eqref{eq:pressureReferenceFactors} follow by setting $A=B_{m+1}=r_\star$ at the selected Nyquist reference. We first establish the bounds on the effective directional participation defined in Eq.~\eqref{eq:appEffectiveParticipation}. For a non-constant Fourier mode, at least one $a_q$ is positive, so $A>0$ and $B_{m+1}>0$. The definition is therefore well posed for integer $m\geq1$. The constant mode is excluded because $A=B_{m+1}=0$.

The following bounds hold:
\begin{equation}
	\label{eq:appParticipationBounds}
	1\leq r_{\mathrm{eff},m}\leq d.
\end{equation}
They follow from:
\begin{equation}
	B_{m+1}\leq A^{m+1}\leq d^{m}B_{m+1}.
\end{equation}
The first inequality is Eq.~\eqref{eq:appRawOrdering}. For the second, consider the strictly convex scalar function $f(x)=x^{m+1}$ on $x\geq0$, with integer $m\geq1$. Jensen's inequality, applied to the values $a_q$ with equal weights $1/d$, gives:
\begin{equation}
	\left(\frac{A}{d}\right)^{m+1}
	\leq
	\frac{B_{m+1}}{d}.
\end{equation}
For a non-constant mode, the lower bound is attained precisely when only one $a_q$ is non-zero, while the upper bound is attained precisely when all $a_q$ are equal. For an $r$-directional Nyquist mode, $r_{\mathrm{eff},m}=r$.

\paragraph{Proof of Theorem~\ref{thm:pressureSpectralCrossover}}

For a non-constant mode, $B_{m+1}>0$ and $r_\star>0$, so $\widetilde{\rho}_{\mathrm{s},m}^{(r_\star)}=B_{m+1}/r_\star>0$. The ratio of the two responses is therefore well defined. Using Eq.~\eqref{eq:pressureNormalisedFamilyResponses}:
\begin{align}
	\begin{array}{rcl}
	\dfrac{
		\widetilde{\rho}_{\mathrm{c},m}^{(r_\star)}
	}{
		\widetilde{\rho}_{\mathrm{s},m}^{(r_\star)}
	}
	&=&
	\dfrac{(A/r_\star)^{m+1}}{B_{m+1}/r_\star},
	\\[1.0em]
	&=&
	\dfrac{A^{m+1}}{r_\star^{m}B_{m+1}},
	\\[1.0em]
	&=&
	\dfrac{r_{\mathrm{eff},m}^{\,m}}{r_\star^{m}}
	=
	\left(
	\dfrac{r_{\mathrm{eff},m}}{r_\star}
	\right)^{m},
	\end{array}
\end{align}
where the last line uses Eq.~\eqref{eq:appEffectiveParticipation}. Equivalently, the difference between the normalised responses factors as:
\begin{equation}
\widetilde{\rho}_{c,m}^{(r_\star)}
-
\widetilde{\rho}_{s,m}^{(r_\star)}
=
\frac{B_{m+1}}{r_\star^{m+1}}
\left(
r_{\mathrm{eff},m}^{m}
-
r_\star^{m}
\right).
\end{equation}
The prefactor $B_{m+1}/r_\star^{m+1}$ is strictly positive. For fixed $m\geq1$, the function $x\mapsto x^{m}$ is strictly increasing on $x>0$. The response difference therefore has the same sign as $r_{\mathrm{eff},m}-r_\star$, proving the three orderings stated in the theorem.

For full-checkerboard normalisation, $r_\star=d$, the upper bound in Eq.~\eqref{eq:appParticipationBounds} gives $\widetilde{\rho}_{\mathrm{c},m}^{(d)} \leq\widetilde{\rho}_{\mathrm{s},m}^{(d)}$. Equality holds when all directional contributions are equal. For single-direction normalisation, $r_\star=1$, the lower bound instead gives $\widetilde{\rho}_{\mathrm{c},m}^{(1)}\geq\widetilde{\rho}_{\mathrm{s},m}^{(1)}$. Equality then requires only one non-zero directional contribution. For an intermediate reference, the surface $r_{\mathrm{eff},m}=r_\star$ separates the two orderings.

A scalar normalisation preserves the spectral shape of each individual operator while changing its magnitude. Consequently, the theorem compares responses under the stated reference scaling. Its interpretation as an equal-strength numerical comparison requires that scaling to be applied to the implemented operators, as discussed in Section~\ref{sec:pressureStabilisation}.

\subsection{Rhie--Chow difference-of-gradients construction}

Consider first one dimension, with centred cell gradients:
\begin{equation}
	g_j=\frac{p_{j+1}-p_{j-1}}{2h}.
\end{equation}
The compact face gradient and the arithmetic interpolation of the cell gradients give the difference:
\begin{equation}
	\label{eq:appRCFaceDifference}
	D_{j+1/2}
	=
	\frac{p_{j+1}-p_j}{h}
	-
	\frac{g_j+g_{j+1}}{2}.
\end{equation}
Taking its discrete divergence yields:
\begin{align}
	\label{eq:appRCDivergence}
	\frac{D_{j+1/2}-D_{j-1/2}}{h}
	&=
	-\frac{
		p_{j+2}-4p_{j+1}+6p_j-4p_{j-1}+p_{j-2}
	}{4h^2}
	\notag\\
	&=
	-\frac{h^2}{4}\mathcal{L}_{h}^{2}[p]_{j},
\end{align}
where $\mathcal{L}_h$ is the one-dimensional form of Eq.~\eqref{eq:appDirectionalLaplacian}. With $a=\sin^2(\theta/2)$, its symbol is therefore $-4a^2/h^2$.

On the stated Cartesian grid, the directional contributions add. For constant $r_A$, the pressure-residual contribution has symbol:
\begin{equation}
	\label{eq:appRCSymbol}
	\lambda_{\mathcal{S}/V,\mathrm{RC}}
	=
	-\frac{s_p r_A}{h^2}
	4\sum_{q=1}^{d}a_q^2.
\end{equation}
Consequently:
\begin{equation}
	\label{eq:appRCRawPrefactor}
	\rho_{\mathrm{RC}}=4B_2,
	\qquad
	\rho_{\mathrm{s},1}=16B_2,
	\qquad
	\rho_{\mathrm{s},1}=4\rho_{\mathrm{RC}}.
\end{equation}
After division by their respective reference responses:
\begin{equation}
	\label{eq:appRCNormalisedEquivalence}
	\widetilde{\rho}_{\mathrm{RC}}^{(r_\star)}
	=
	\widetilde{\rho}_{\mathrm{s},1}^{(r_\star)}
	=
	\frac{B_2}{r_\star}.
\end{equation}
This equivalence relies on the specified centred gradients, face interpolation, uniform orthogonal geometry, and constant coefficient. It does not identify the operators on arbitrary meshes or with arbitrary gradient reconstructions.

For any non-constant Fourier mode, comparison with the coupled fourth-order operator before normalisation gives:
\begin{equation}
	\label{eq:appRCRawCoupledRatio}
	\frac{\rho_{\mathrm{c},1}}{\rho_{\mathrm{RC}}}
	=
	4\frac{A^2}{B_2}
	=
	4r_{\mathrm{eff},1}
	\in[4,4d].
\end{equation}
Thus, at the same raw coefficient and common physical prefactor, the coupled fourth-order response is between four and $4d$ times the Cartesian Rhie--Chow response.

Under full-checkerboard normalisation:
\begin{align}
	\label{eq:appRCVarianceProof}
	\widetilde{\rho}_{\mathrm{RC}}^{(d)}
	-
	\widetilde{\rho}_{\mathrm{c},1}^{(d)}
	&=
	\frac{B_2}{d}
	-
	\left(\frac{A}{d}\right)^2
	\\
	&=
	\frac{1}{d}\sum_{q=1}^{d}(a_q-\overline{a})^2
	\geq0,
	\qquad \overline{a}=\frac{A}{d}.
\end{align}
The variance identity is the $m=1$, $r_\star=d$ case of Theorem~\ref{thm:pressureSpectralCrossover}.

\subsection{Dimensional examples}

In one dimension, the two mathematical families coincide at every order and their full-checkerboard-normalised response is:
\begin{equation}
	\widetilde{\rho}_{\mathrm{c},m}^{(1)}
	=
	\widetilde{\rho}_{\mathrm{s},m}^{(1)}
	=
	\sin^{2(m+1)}(\theta/2).
\end{equation}
At $\theta=\pi/2$, this response is $2^{-(m+1)}$.

Table~\ref{tab:appDirectionalResponses} gives directional Nyquist responses in two and three dimensions. The split response is independent of $m$ for these particular modes. The Rhie--Chow response equals that of split $m=1$.

\begin{table}[htbp]
	\centering
	\caption{Numerical responses under full-checkerboard normalisation for an $r$-directional Nyquist mode in $d$ dimensions.}
	\label{tab:appDirectionalResponses}
	\begin{tabular}{ccccc}
		\hline
		$d$ & $r$ &
		$\widetilde{\rho}_{\mathrm{c},1}^{(d)}$ &
		$\widetilde{\rho}_{\mathrm{c},2}^{(d)}$ &
		$\widetilde{\rho}_{\mathrm{s},m}^{(d)}
		=\widetilde{\rho}_{\mathrm{RC}}^{(d)}$
		\\
		\hline
		2 & 1 & $1/4$ & $1/8$ & $1/2$ \\
		2 & 2 & $1$ & $1$ & $1$ \\
		3 & 1 & $1/9$ & $1/27$ & $1/3$ \\
		3 & 2 & $4/9$ & $8/27$ & $2/3$ \\
		3 & 3 & $1$ & $1$ & $1$ \\
		\hline
	\end{tabular}
\end{table}

For example, in two dimensions the reference divisors for coupled $m=0,1,2$ are $8$, $64$, and $512$, respectively. The split $m=1$ divisor is $32$, while the Rhie--Chow divisor is $8$. In three dimensions, the corresponding values are $12$, $144$, $1728$, $48$, and $12$. These are the numerical factors in Eq.~\eqref{eq:pressureReferenceFactors}.

\subsection{Smooth-field behaviour and coefficient scaling}

For a fixed physical wavenumber vector $\boldsymbol{k}$, set $\theta_q=k_qh$. As $h\rightarrow0$:
\begin{equation}
	a_q
	=
	\frac{k_q^2h^2}{4}+\mathcal{O}(h^4).
\end{equation}
For fixed $m$, this gives:
\begin{equation}
	\label{eq:appSmoothNumericalResponses}
	\rho_{\mathrm{c},m}
	=
	h^{2m+2}|\boldsymbol{k}|^{2m+2}
	+
	\mathcal{O}(h^{2m+4}),
	\quad
	\rho_{\mathrm{s},m}
	=
	h^{2m+2}\sum_q k_q^{2m+2}
	+
	\mathcal{O}(h^{2m+4}).
\end{equation}
Similarly:
\begin{equation}
	\rho_{\mathrm{RC}}
	=
	\frac{h^4}{4}\sum_q k_q^4
	+
	\mathcal{O}(h^6).
\end{equation}

The coupled leading symbol depends only on $|\boldsymbol{k}|$, whereas the split leading symbol generally retains a directional dependence for $m\geq1$. Both discrete families also exhibit Cartesian-grid anisotropy at finite grid wavenumbers.

The decay of $\rho$ alone does not establish the refinement rate of the complete stabilisation. For the scaling $\lambda_{\mathcal{S}/V}=~-(s_pr_A/h^2)\rho$, fixed $s_p$, fixed material parameters, and $r_A=\mathcal{O}(h^2/\mu)$, Eq.~\eqref{eq:appSmoothNumericalResponses} gives an $\mathcal{O}(h^{2m+2})$ contribution for every operator without the factor $\eta$, including the normalised $m=0$ member in Eq.~\eqref{eq:normalisedMOneSymbol}, for which this is $\mathcal{O}(h^2)$. Division by a positive reference factor that is independent of $h$ does not change that exponent.

These statements concern the stated uniform-grid model. They do not supply a consistency proof for repeated uncorrected two-point operators on general non-orthogonal meshes.

\subsection{Unnormalised $m=0$ formulation with the additional mesh factor}
\label{app:legacyLaplacian}

The unnormalised convention of Section~\ref{sec:pressureStabilisation} applies the flux of Eq.~\eqref{eq:pressureStabilisationFaceFlux} for $m\geq1$. The implemented unnormalised $m=0$ formulation instead carries an additional dimensionless mesh factor:
\begin{equation}
	\label{eq:secondOrderPressureStabilisationFaceFlux}
	\phi_f^{(0)}
	=
	s_p^{\mathrm{raw}}\,\eta_f
	\left(\nabla_n p\right)_f,
	\quad
	\eta_f
	=
	\frac{\delta_f^{-2}}{\ell_0^2},
	\quad
	\ell_0=1\,\mathrm{m},
\end{equation}
where the fixed length $\ell_0$ makes $\eta_f$ dimensionless and is held constant under refinement. The factor is specific to this member: it is not part of the reference normalisation, and the normalised $m=0$ member of Eq.~\eqref{eq:normalisedMOneFaceFlux} omits it.

On the uniform reference grid, $\eta=(h/\ell_0)^2$ is constant and the symbol of the contribution per unit volume is:
\begin{equation}
	\label{eq:pressureImplementedMOneSymbol}
	\lambda_{\mathcal{S}/V,\mathrm{c},0}
	=
	-\frac{s_p^{\mathrm{raw}}r_A}{h^2}\eta\,\rho_{\mathrm{c},0}.
\end{equation}
With $r_A=h^2/(4d\mu)$, the full-checkerboard eigenvalue is $-s_p^{\mathrm{raw}}(h/\ell_0)^2/\mu$, which tends to zero under refinement, whereas the normalised members and the unnormalised members with $m\geq1$ retain non-zero, mesh-independent checkerboard eigenvalues at fixed coefficients and material properties. For a fixed smooth field, the additional factor of $h^2$ gives:
\begin{equation}
	\label{eq:secondOrderPressureStabilisationConsistency}
	\frac{\mathcal{S}_P}{V_P}
	=
	\mathcal{O}(h^4),
	\quad m=0
	\quad\text{(unnormalised, with $\eta_f$)},
\end{equation}
under the assumptions of Section~\ref{sec:pressureStabilisation}: the mesh-dependent factor $\eta$ changes both the refinement exponent and the absolute grid-scale response, whereas a mesh-independent reference factor changes only the magnitude. The strength of this member depends on physical lengths relative to $\ell_0$ rather than on the choice of units, since a consistent unit conversion also converts $\ell_0$ and leaves $h/\ell_0$ unchanged.

Preserving the contribution of this formulation on a particular uniform grid when changing to the normalised convention would require $s_p^\star=4r_\star\,\eta\,s_p^{\mathrm{raw}}$. Because $\eta_f$ depends on the mesh and may vary between faces, the two $m=0$ forms cannot generally be related by a mesh-independent rescaling of a single coefficient, in contrast to the conversion of Eq.~\eqref{eq:pressureCoefficientConversion} for $m\geq1$. In the induced-regularisation interpretation of Section~\ref{sec:pressureStabilisation}, the effective coefficient of this formulation on the uniform grid is $\tau_P=s_p^{\mathrm{raw}}r_A\eta$.

\subsection{Order dependence and large-order limits}

Raw and reference-normalised responses have different dependence on $m$. In one dimension, after removal of the common physical prefactor:
\begin{equation}
	\label{eq:appRawOrderDependence}
	\rho_m(\theta)
	=
	\left[4\sin^2(\theta/2)\right]^{m+1}.
\end{equation}
At fixed $\theta$ and common prefactor, this response decreases with $m$ for $0<|\theta|<\pi/3$, is independent of $m$ at $|\theta|=\pi/3$, and increases with $m$ for $\pi/3<|\theta|\leq\pi$. Thus, increasing differential order does not generally decrease the unnormalised response at every non-Nyquist mode.

For arbitrary reference $r_\star$, the coupled normalised response is $(A/r_\star)^{m+1}$. At fixed Fourier mode:
\begin{equation}
	\label{eq:appCoupledLargeOrder}
	\lim_{m\rightarrow\infty}
	\widetilde{\rho}_{\mathrm{c},m}^{(r_\star)}
	=
	\begin{cases}
		0, & A<r_\star,\\
		1, & A=r_\star,\\
		+\infty, & A>r_\star.
	\end{cases}
\end{equation}
For the split family, let $k_\pi$ be the number of directions with $a_q=1$. Since $a_q^{m+1}\rightarrow0$ for $a_q<1$:
\begin{equation}
	\label{eq:appSplitLargeOrder}
	\lim_{m\rightarrow\infty}
	\widetilde{\rho}_{\mathrm{s},m}^{(r_\star)}
	=
	\frac{k_\pi}{r_\star}.
\end{equation}
In particular, under full-checkerboard normalisation the coupled response tends to zero except at the full checkerboard, while the split response retains contributions from directions that are exactly at Nyquist frequency.

For a non-constant mode, let $a_{\max}=\max_q a_q>0$, and let $k_{\max}$ count the directions attaining this maximum. Since $B_{m+1}\sim k_{\max}a_{\max}^{m+1}$:
\begin{equation}
	\label{eq:appParticipationLargeOrder}
	\lim_{m\rightarrow\infty}r_{\mathrm{eff},m}
	=
	\frac{A}{a_{\max}}.
\end{equation}

These are limits of spectral response factors. At every finite $m$, both families retain a non-zero response to every non-constant Fourier mode. Neither the finite-order responses nor their large-order limits determine the pressure amplitudes obtained by solving the complete mixed system.

\section{Exact Jacobian blocks and preconditioning approximations}
\label{app:jacobianBlocks}

This appendix summarises the block linearisations of the exact Jacobian associated with the mixed pressure--displacement  residual and then identifies the compact-stencil approximations used to construct the assembled preconditioning operator. The distinction between the exact Jacobian and the preconditioning approximation is made explicit throughout.

The nonlinear residual is:
\begin{equation}
	\boldsymbol{R}(\boldsymbol{u},p)
	=
	\begin{pmatrix}
		\boldsymbol{R}_{\boldsymbol{u}}(\boldsymbol{u},p)
		\\
		R_p(\boldsymbol{u},p)
	\end{pmatrix},
\end{equation}
and the exact Jacobian is:
\begin{equation}
	\label{eq:appExactJacobian}
	\boldsymbol{J}
	=
	\frac{\partial\boldsymbol{R}}
	{\partial(\boldsymbol{u},p)}
	=
	\begin{pmatrix}
		\boldsymbol{J}_{\boldsymbol{u}\boldsymbol{u}}
		&
		\boldsymbol{J}_{\boldsymbol{u}p}
		\\
		\boldsymbol{J}_{p\boldsymbol{u}}
		&
		\boldsymbol{J}_{pp}
	\end{pmatrix}.
\end{equation}

The exact Jacobian in Eq.~\eqref{eq:appExactJacobian} is not assembled within the JFNK method. Instead, the following compact approximation is assembled solely for preconditioning:
\begin{equation}
	\tilde{\boldsymbol{J}}
	=
	\begin{pmatrix}
		\tilde{\boldsymbol{J}}_{\boldsymbol{u}\boldsymbol{u}}
		&
		\tilde{\boldsymbol{J}}_{\boldsymbol{u}p}
		\\
		\tilde{\boldsymbol{J}}_{p\boldsymbol{u}}
		&
		\tilde{\boldsymbol{J}}_{pp}
	\end{pmatrix}
	\approx
	\boldsymbol{J},
\end{equation}
is assembled solely for preconditioning. Accordingly, each subsection first identifies the corresponding exact Jacobian block and then states the compact approximation retained in $\tilde{\boldsymbol{J}}$.

Throughout this appendix, $J=\det(\boldsymbol{F})$ denotes the scalar Jacobian determinant of the deformation gradient, whereas $\boldsymbol{J}$ denotes the Jacobian matrix of the nonlinear residual.

\subsection{$\boldsymbol{J}_{\boldsymbol{u}\boldsymbol{u}}$ block}
\label{app:Juu_derivation}

The exact displacement--displacement block is:
\begin{equation}
	\boldsymbol{J}_{\boldsymbol{u}\boldsymbol{u}}
	=
	\frac{\partial\boldsymbol{R}_{\boldsymbol{u}}}
	{\partial\boldsymbol{u}}.
\end{equation}

Using the momentum-residual convention in Eq.~\eqref{eq:monolithicResidual}, define the current face area vector and its magnitude by:
\begin{equation}
\boldsymbol{a}_f
=
\left(J\boldsymbol{F}^{-\mathrm{T}}\right)_f
\cdot\boldsymbol{\Gamma}_f,
\qquad
A_f^{\mathrm{cur}}=|\boldsymbol{a}_f|.
\end{equation}
Consistent with the boundary treatment in the surface discretisation, the complete face-force contribution is:
\begin{equation}
	\label{eq:appFaceTraction}
	\boldsymbol{\tau}_f
	=
	\begin{cases}
		\boldsymbol{a}_f\cdot
		\left[
		\left(\boldsymbol{\sigma}_{\mathrm{dev}}\right)_f
		-p_f\boldsymbol{I}
		\right],
		&
		f\notin\mathcal{F}_P^{\mathrm{trac}},
		\\[0.5em]
		A_f^{\mathrm{cur}}\,
		\bar{\boldsymbol{T}}_f,
		&
		f\in\mathcal{F}_P^{\mathrm{trac}},
	\end{cases}
\end{equation}
where $\bar{\boldsymbol{T}}_f$ is the prescribed total Cauchy traction.

The momentum residual for cell $P$ may therefore be written schematically as:
\begin{equation}
	\label{eq:appRuGeneric}
	(\boldsymbol{R}_{\boldsymbol{u}})_P
	=
	\sum_{f\in\mathcal{F}_P}
	\boldsymbol{\tau}_f
	+
	\boldsymbol{f}_{\mathrm{b},P}V_P
	+
	\boldsymbol{\mathcal{D}}_P
	-
	\rho_PV_P
	\left(
	\frac{\partial^2\boldsymbol{u}}{\partial t^2}
	\right)_P.
\end{equation}

For a displacement perturbation $\delta\boldsymbol{u}$, with pressure held fixed, the exact Jacobian action is:
\begin{equation}
	\label{eq:appJuuExact}
	\left(
	\boldsymbol{J}_{\boldsymbol{u}\boldsymbol{u}}
	\delta\boldsymbol{u}
	\right)_P
	=
	\sum_{f\in\mathcal{F}_P}
	\delta\boldsymbol{\tau}_f
	+
	\delta\boldsymbol{\mathcal{D}}_P
	-
	\rho_PV_P
	\delta
	\left(
	\frac{\partial^2\boldsymbol{u}}{\partial t^2}
	\right)_P,
\end{equation}
where the reference-volume body force is taken to be independent of $\boldsymbol{u}$. The face-force variation includes the linearised boundary loading.

For faces on which traction is not prescribed, the variation contains both geometric and constitutive contributions:
\begin{align}
	\label{eq:appJuuTractionVariation}
	\delta\boldsymbol{\tau}_f
	=
	\left[
	\delta
	\left(
	J\boldsymbol{F}^{-\mathrm{T}}
	\right)_f
	\cdot
	\boldsymbol{\Gamma}_f
	\right]
	\cdot
	\left(
	\left(\boldsymbol{\sigma}_{\mathrm{dev}}\right)_f
	-
	p_f\boldsymbol{I}
	\right)+
	\left[
	\left(
	J\boldsymbol{F}^{-\mathrm{T}}
	\right)_f
	\cdot
	\boldsymbol{\Gamma}_f
	\right]
	\cdot
	\delta\left(\boldsymbol{\sigma}_{\mathrm{dev}}\right)_f.
\end{align}
On a prescribed-traction face, the corresponding variation is:
\begin{equation}
	\label{eq:appPrescribedTractionVariation}
	\delta\boldsymbol{\tau}_f
	=
	\delta A_f^{\mathrm{cur}}\,
	\bar{\boldsymbol{T}}_f
	+
	A_f^{\mathrm{cur}}\,
	\delta\bar{\boldsymbol{T}}_f.
\end{equation}
For a prescribed compressive pressure $\bar p_f$ acting normal to the deformed surface:
\begin{equation}
\bar{\boldsymbol{T}}_f
=
-\bar p_f
\frac{\boldsymbol{a}_f}{A_f^{\mathrm{cur}}},
\qquad
\boldsymbol{\tau}_f=-\bar p_f\boldsymbol{a}_f.
\end{equation}
Holding the prescribed pressure magnitude fixed during the displacement variation therefore gives:
\begin{equation}
	\label{eq:appFollowerPressureVariation}
	\delta\boldsymbol{\tau}_f
	=
	-\bar p_f
	\left[
	\delta\left(J\boldsymbol{F}^{-\mathrm{T}}\right)_f
	\cdot\boldsymbol{\Gamma}_f
	\right].
\end{equation}
Here $\bar p_f$ is an imposed boundary load, distinct from the pressure unknown $p$ of the coupled system. Equation~\eqref{eq:appFollowerPressureVariation} is the follower-load contribution to the exact displacement Jacobian.

The geometric contribution follows from Jacobi's formula:
\begin{equation}
	\delta J
	=
	J\boldsymbol{F}^{-\mathrm{T}}:\delta\boldsymbol{F},
	\quad
	\delta\boldsymbol{F}
	=
	(\nabla\delta\boldsymbol{u})^{\mathrm{T}},
\end{equation}
and from the variation of the inverse:
\begin{equation}
	\delta
	\left(
	\boldsymbol{F}^{-\mathrm{T}}
	\right)
	=
	-
	\boldsymbol{F}^{-\mathrm{T}}
	(\delta\boldsymbol{F})^{\mathrm{T}}
	\boldsymbol{F}^{-\mathrm{T}}.
\end{equation}
Hence:
\begin{equation}
	\label{eq:appDeltaJFinvT}
	\delta
	\left(
	J\boldsymbol{F}^{-\mathrm{T}}
	\right)
	=
	(\delta J)\boldsymbol{F}^{-\mathrm{T}}
	+
	J\,
	\delta
	\left(
	\boldsymbol{F}^{-\mathrm{T}}
	\right).
\end{equation}

The constitutive contribution requires the material or algorithmic tangent associated with the chosen constitutive law and may be written schematically as:
\begin{equation}
	\delta\boldsymbol{\sigma}_{\mathrm{dev}}
	=
	\mathbb{C}_{\mathrm{dev}}
	:
	\nabla\delta\boldsymbol{u}.
\end{equation}

Exact assembly of $\boldsymbol{J}_{\boldsymbol{u}\boldsymbol{u}}$ therefore requires the geometric and constitutive linearisations, the momentum-stabilisation derivative, and any displacement-dependent prescribed-load contribution.

For preconditioning purposes, the exact block is replaced by the compact diffusion-like operator described in Section~4.3.1. Its action may be written schematically as:
\begin{equation}
	\label{eq:appJuuApprox}
	\left(
	\tilde{\boldsymbol{J}}_{\boldsymbol{u}\boldsymbol{u}}
	\delta\boldsymbol{u}
	\right)_P
	\approx
	\sum_{f\in\mathcal{F}_P}
	\gamma_f
	\left(
	\delta\boldsymbol{u}_{N_f}
	-
	\delta\boldsymbol{u}_P
	\right)
	+
	\left(
	\text{inertial contributions}
	\right),
\end{equation}
where $\gamma_f$ is the face-based coefficient associated with the compact momentum approximation.

This approximation avoids explicit construction of the geometric and constitutive tangents while retaining the dominant compact elliptic structure of the displacement block. For the quasi-static benchmark cases considered in the present work, the inertial contribution vanishes.

\subsection{$\boldsymbol{J}_{\boldsymbol{u}p}$ block}
\label{app:Jup_derivation}

The exact displacement--pressure coupling block is:
\begin{equation}
	\boldsymbol{J}_{\boldsymbol{u}p}
	=
	\frac{\partial\boldsymbol{R}_{\boldsymbol{u}}}
	{\partial p}.
\end{equation}

For prescribed total tractions independent of the solved pressure field, the direct pressure contribution enters only through faces outside $\mathcal{F}_P^{\mathrm{trac}}$. Using Eq.~\eqref{eq:appFaceTraction}:
\begin{equation}
	\label{eq:appRupExact}
	\left(
	\boldsymbol{R}_{\boldsymbol{u}}^{(p)}
	\right)_P
	=
	-
	\sum_{f\in\mathcal{F}_P\setminus\mathcal{F}_P^{\mathrm{trac}}}
	p_f
	\left[
	\left(
	J\boldsymbol{F}^{-\mathrm{T}}
	\right)_f
	\cdot
	\boldsymbol{\Gamma}_f
	\right].
\end{equation}

For a pressure perturbation $\delta p$, with the displacement held fixed, the exact Jacobian action is therefore:
\begin{equation}
	\label{eq:appJupExact}
	\left(
	\boldsymbol{J}_{\boldsymbol{u}p}
	\delta p
	\right)_P
	=
	-
	\sum_{f\in\mathcal{F}_P\setminus\mathcal{F}_P^{\mathrm{trac}}}
	\delta p_f
	\left[
	\left(
	J\boldsymbol{F}^{-\mathrm{T}}
	\right)_f
	\cdot
	\boldsymbol{\Gamma}_f
	\right].
\end{equation}
No separate pressure-traction derivative is added on prescribed-traction faces, where the complete face force is specified by the boundary loading.

For an internal face shared by cells $P$ and $N_f$, the pressure perturbation is interpolated according to:
\begin{equation}
	\delta p_f
	=
	w_f\delta p_P
	+
	(1-w_f)\delta p_{N_f}.
\end{equation}
The exact block therefore retains deformation-dependent weights through $J\boldsymbol{F}^{-\mathrm{T}}$ together with the chosen face interpolation.

For the assembled preconditioning operator, this coupling is replaced by its small-deformation pressure-gradient form:
\begin{equation}
	\left(
	\boldsymbol{R}_{\boldsymbol{u}}^{(p)}
	\right)_P
	\approx
	-
	V_P
	(\nabla p)_P.
\end{equation}

The least-squares reconstruction is:
\begin{equation}
	\label{eq:appLSgrad}
	(\nabla p)_P
	=
	\sum_{f\in\mathcal{F}_P}
	\boldsymbol{a}_{Pf}
	\left(
	p_{N_f}-p_P
	\right).
\end{equation}
With this reconstruction, the compact preconditioning block acts as:
\begin{equation}
	\label{eq:appJupApprox}
	\left(
	\tilde{\boldsymbol{J}}_{\boldsymbol{u}p}
	\delta p
	\right)_P
	\approx
	-
	V_P
	\sum_{f\in\mathcal{F}_P}
	\boldsymbol{a}_{Pf}
	\left(
	\delta p_{N_f}
	-
	\delta p_P
	\right).
\end{equation}

In the small-deformation limit, $\boldsymbol{F}\rightarrow\boldsymbol{I}$ and $J\rightarrow1$, the pulled-back pressure traction reduces to the standard pressure-gradient coupling. Equation~\eqref{eq:appJupApprox} therefore preserves the leading displacement--pressure coupling while avoiding the deformation-dependent weights appearing in Eq.~\eqref{eq:appJupExact}.

\subsection{$\boldsymbol{J}_{p\boldsymbol{u}}$ block}
\label{app:Jpu_derivation}

The exact pressure--displacement  coupling block is:
\begin{equation}
	\boldsymbol{J}_{p\boldsymbol{u}}
	=
	\frac{\partial R_p}{\partial\boldsymbol{u}}.
\end{equation}

Using the discrete pressure residual from Eq.~\eqref{eq:monolithicResidual}:
\begin{equation}
	\label{eq:appPressureResidual}
	(R_p)_P
	=
	-
	V_P
	\left[
	\frac{p_P}{\kappa_P}
	+
	\frac{J_P^2-1}{2J_P}
	\right]
	+
	\mathcal{S}_P.
\end{equation}

The following expression assumes that the reference-mesh pressure-stabilisation operator and its coefficients, including $r_{A,f}$, are independent of the displacement unknowns. Under this assumption, the displacement dependence of Eq.~\eqref{eq:appPressureResidual} enters through the volumetric function:
\begin{equation}
	\phi(J)
	=
	\frac{J^2-1}{2J}
	=
	\frac{1}{2}
	\left(
	J-\frac{1}{J}
	\right).
\end{equation}

Differentiating with respect to $J$ gives:
\begin{equation}
	\frac{d\phi}{dJ}
	=
	\frac{1}{2}
	\left(
	1+\frac{1}{J^2}
	\right).
\end{equation}

For a displacement perturbation $\delta\boldsymbol{u}$, the exact Jacobian action is therefore:
\begin{equation}
	\label{eq:exact_Jacob_with_disp_pert}
	\left(
	\boldsymbol{J}_{p\boldsymbol{u}}
	\delta\boldsymbol{u}
	\right)_P
	=
	-
	V_P
	\frac{1}{2}
	\left(
	1+\frac{1}{J_P^2}
	\right)
	\delta J_P.
\end{equation}

Jacobi's formula gives:
\begin{equation}
	\delta J
	=
	J\boldsymbol{F}^{-\mathrm{T}}
	:
	\delta\boldsymbol{F},
	\quad
	\delta\boldsymbol{F}
	=
	(\nabla\delta\boldsymbol{u})^{\mathrm{T}}.
\end{equation}
Substituting this into Eq.~\eqref{eq:exact_Jacob_with_disp_pert} gives:
\begin{equation}
	\label{eq:appJpuExact}
	\left(
	\boldsymbol{J}_{p\boldsymbol{u}}
	\delta\boldsymbol{u}
	\right)_P
	=
	-
	V_P
	\frac{1}{2}
	\left(
	1+\frac{1}{J_P^2}
	\right)
	J_P
	\left[
	\boldsymbol{F}^{-\mathrm{T}}
	:
	(\nabla\delta\boldsymbol{u})^{\mathrm{T}}
	\right]_P.
\end{equation}
If the stabilisation coefficients depend on displacement, the exact action additionally contains $\delta_{\boldsymbol{u}}\mathcal{S}_P$. Holding these coefficients fixed when assembling the preconditioner omits that derivative from the preconditioning approximation; it does not remove it from the exact Jacobian of a state-dependent residual.

In the small-deformation limit:
\begin{equation}
	\boldsymbol{F}\approx\boldsymbol{I},
	\quad
	J\approx1,
\end{equation}
and Eq.~\eqref{eq:appJpuExact} reduces to:
\begin{equation}
	\left(
	\boldsymbol{J}_{p\boldsymbol{u}}
	\delta\boldsymbol{u}
	\right)_P
	\approx
	-
	V_P
	\nabla\cdot\delta\boldsymbol{u}.
\end{equation}

Accordingly, the preconditioning approximation is taken as the negative finite-volume divergence operator:
\begin{align}
		\left(
		\tilde{\boldsymbol{J}}_{p\boldsymbol{u}}
		\delta\boldsymbol{u}
		\right)_P
		\approx{}&
		-
		\sum_{f\in\mathcal{F}^{\mathrm{int}}_P}
		\boldsymbol{\Gamma}_f
		\cdot
		\left[
		w_f\delta\boldsymbol{u}_P
		+
		(1-w_f)\delta\boldsymbol{u}_{N_f}
		\right]
		-
		\sum_{f\in\mathcal{F}^{\mathrm{bnd}}_P}
		\boldsymbol{\Gamma}_f
		\cdot
		\delta\boldsymbol{u}_f,
\end{align}
where $\delta\boldsymbol{u}_f$ is determined from the corresponding linearised boundary condition.

Thus, $\tilde{\boldsymbol{J}}_{p\boldsymbol{u}}$ preserves the leading coupling between pressure and volumetric deformation while avoiding the deformation-dependent tensor weighting appearing in the exact finite-strain block.

\subsection{$\boldsymbol{J}_{pp}$ block}
\label{app:Jpp_derivation}

The exact pressure--pressure block is:
\begin{equation}
	\boldsymbol{J}_{pp}
	=
	\frac{\partial R_p}{\partial p}.
\end{equation}

Differentiating Eq.~\eqref{eq:appPressureResidual} with respect to pressure, and noting that $J_P$ depends on displacement but not on pressure, gives:
\begin{equation}
		\label{eq:appJppExact}
	\left(
	\boldsymbol{J}_{pp}
	\right)_{PQ}
	=
	-
	\frac{V_P}{\kappa_P}
	\delta_{PQ}
	+
	\frac{\partial\mathcal{S}_P}{\partial p_Q}.
\end{equation}

For the constant-coefficient analytical representation introduced in Eq.~\eqref{eq:generalisedPressureStabilisation}, the stabilisation
contribution is:
\begin{equation}
	\mathcal{S}_P
	=
	(-1)^{m}
	V_P\tau_P
	\mathcal{L}^{(2m+2)}[p]_P.
\end{equation}

Differentiating this representation at fixed $\tau_P$ gives:
\begin{equation}
	\label{eq:appJppGeneral}
	\frac{\partial\mathcal{S}_P}{\partial p_Q}
	=
	(-1)^{m}
	V_P\tau_P
	\frac{
		\partial\mathcal{L}^{(2m+2)}[p]_P
	}{
		\partial p_Q
	}.
\end{equation}

Equation~\eqref{eq:appJppExact} is the general expression for the exact pressure--pressure block. Equation~\eqref{eq:appJppGeneral} evaluates its stabilisation derivative for the stated constant-coefficient representation. It is exact for that representation when $\tau_P$ is independent of the pressure unknowns. If the stabilisation coefficients depend on pressure, their derivatives also contribute to the exact block.

The assembled pressure preconditioning block is deliberately simpler than the full derivative represented by Eqs.~\eqref{eq:appJppExact}--\eqref{eq:appJppGeneral}. Irrespective of the differential order $2(m+1)$ used for pressure stabilisation in the nonlinear residual, the preconditioner employs a compact second-order weighted Laplacian approximation with the non-orthogonal-corrected two-point coefficient $\hat{\delta}_f$ of Section~\ref{sec:momentumStabilisation}. We define the weighted Laplacian:
\begin{equation}
	\label{eq:appWeightedPressureLaplacian}
	\left[
	\mathcal{L}^{(2)}_{r_A} q
	\right]_P
	=
	\frac{1}{V_P}
	\sum_{f\in\mathcal{F}_P}
	|\Gamma_f|\,
	r_{A,f}\,
	\hat{\delta}_f
	\left(
	q_{N_f}-q_P
	\right).
\end{equation}
The corresponding entrywise pressure-block approximation is then:
\begin{equation}
	\label{eq:appJppApprox}
	\left(
	\widetilde{\boldsymbol{J}}_{pp}
	\right)_{PQ}
	=
	-
	\frac{V_P}{\kappa_P}
	\delta_{PQ}
	+
	s_{p,\mathrm{J}}
	\sum_{f\in\mathcal{F}_P}
	|\Gamma_f|\,
	r_{A,f}\,
	\hat{\delta}_f
	\left(
	\delta_{N_fQ}
	-
	\delta_{PQ}
	\right).
\end{equation}
Here, $s_{p,\mathrm{J}}$ is the pressure-stabilisation coefficient used in the approximate Jacobian. It is independent of the nonlinear-residual coefficient, $s_p^{\mathrm{raw}}$ or $s_p^\star$, and its default value is unity. Equation~\eqref{eq:appJppApprox} therefore consists of a negative diagonal compressibility contribution and a compact weighted-Laplacian contribution. Since the latter has a negative cell diagonal, the two terms have the same diagonal sign.

As the incompressible limit is approached, $1/\kappa_P\rightarrow0$, the compressibility contribution vanishes and the pressure block of the preconditioner becomes increasingly governed by the compact stabilisation approximation.

The exact displacement-mediated contribution to the Schur complement is not represented by Eq.~\eqref{eq:appJppApprox}; the latter is deliberately used as a low-cost compact pressure-block approximation for preconditioning. The Jacobian-vector products used by the Krylov method continue to represent the current nonlinear residual through the Jacobian-free finite-difference action.

\section{Manufactured body force}
\label{app:mms_body_force}

The manufactured displacement and material parameters are defined in Section~\ref{sec:mms_problem}. For compactness, write:
\begin{equation}
	\begin{array}{llll}
		s_x=\sin(k_xx),&
		s_y=\sin(k_yy),&
		s_z=\sin(k_zz),&\\[1em]
		c_x=\cos(k_xx),&
		c_y=\cos(k_yy),&
		c_z=\cos(k_zz),&
		K^2=k_x^2+k_y^2+k_z^2.
	\end{array}
\end{equation}
The wavenumbers $k_x$, $k_y$ and $k_z$ are those defined in the main text, so all trigonometric arguments are dimensionless.

For constant Lam\'e coefficients:
\begin{equation}
	\lambda=\kappa-\frac{2}{3}\mu,
	\quad
	\boldsymbol{\sigma}^{\mathrm{MMS}}
	=
	2\mu\boldsymbol{\epsilon}^{\mathrm{MMS}}
	+
	\lambda\,
	\mathrm{tr}
	\left[\boldsymbol{\epsilon}^{\mathrm{MMS}}\right]
	\boldsymbol{I}.
\end{equation}
This is equivalent to the mixed stress representation in Eq.~\eqref{eq:mmsStress}, with $p^{\mathrm{MMS}}=-\kappa\nabla\cdot \boldsymbol{u}^{\mathrm{MMS}}$.

The manufactured source is:
\begin{equation}
	\label{eq:appMMSSourceIdentity}
	\boldsymbol{b}^{\mathrm{MMS}}
	=
	\nabla\cdot\boldsymbol{\sigma}^{\mathrm{MMS}}
	=
	\mu\nabla^2\boldsymbol{u}^{\mathrm{MMS}}
	+
	(\lambda+\mu)
	\nabla\left(\nabla\cdot\boldsymbol{u}^{\mathrm{MMS}}\right).
\end{equation}
It is subtracted from the momentum equation, giving $\nabla\cdot\boldsymbol{\sigma} -\boldsymbol{b}^{\mathrm{MMS}}=\boldsymbol{0}$. Thus, the physical body force in the convention of Section~\ref{sec:Mathematical_Model} is $\boldsymbol{f}_\mathrm{b}=-\boldsymbol{b}^{\mathrm{MMS}}$.

Substitution of Eq.~\eqref{eq:mmsDisplacement} gives:
\begin{align}
	b_x^{\mathrm{MMS}}
	={}&
	-\left[\mu K^2+(\lambda+\mu)k_x^2\right]
	a_xs_xs_ys_z
	\nonumber\\
	&+
	(\lambda+\mu)k_xk_y a_yc_xc_ys_z
	+
	(\lambda+\mu)k_xk_z a_zc_xs_yc_z,
	\\
	b_y^{\mathrm{MMS}}
	={}&
	-\left[\mu K^2+(\lambda+\mu)k_y^2\right]
	a_ys_xs_ys_z
	\nonumber\\
	&+
	(\lambda+\mu)k_xk_y a_xc_xc_ys_z
	+
	(\lambda+\mu)k_yk_z a_zs_xc_yc_z,
	\\
	b_z^{\mathrm{MMS}}
	={}&
	-\left[\mu K^2+(\lambda+\mu)k_z^2\right]
	a_zs_xs_ys_z
	\nonumber\\
	&+
	(\lambda+\mu)k_xk_z a_xc_xs_yc_z
	+
	(\lambda+\mu)k_yk_z a_ys_xc_yc_z.
\end{align}

\section{Supplementary Cook's membrane momentum sensitivity}
\label{app:cooksMomentumSensitivity}

\begin{figure}[tbp]
	\centering
	\begin{subfigure}[t]{0.49\linewidth}\centering
		\includegraphics{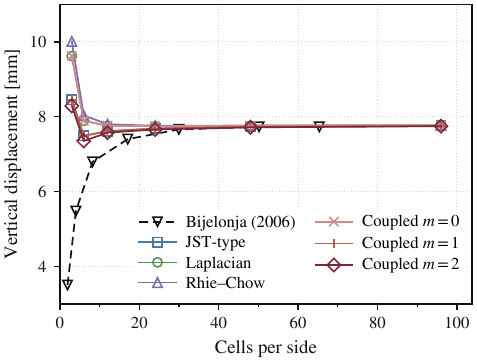}\caption{Upper-right corner displacement.}
		\label{fig:linear_cooks_refinement_sm01_a}
	\end{subfigure}\hfill
	\begin{subfigure}[t]{0.49\linewidth}\centering
		\includegraphics{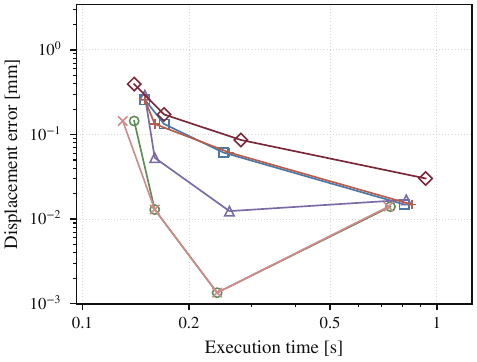}\caption{Execution time and displacement error.}
		\label{fig:linear_cooks_refinement_sm01_b}
	\end{subfigure}
	
	\caption{Structured Cook's membrane results at $s_p^\star=10$ and $s_{\mathrm{m}}=0.1$. The error reference is defined in Section~\ref{sec:linear_cooks_refinement}. Curve colours and symbols identify the same implementations in both panels. The published benchmark results of \citet{Bijelonja2006} appear in panel~(\subref{fig:linear_cooks_refinement_sm01_a}).}
		\label{fig:linear_cooks_refinement_sm01}
\end{figure}

\begin{figure}[tbp]
	\centering
	\begin{subfigure}[t]{0.49\linewidth}\centering
		\includegraphics{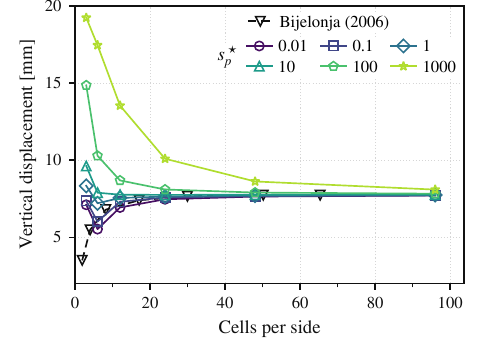}\caption{Coupled $m=0$.}
		\label{fig:linear_cooks_pressure_scale_sm01_a}
	\end{subfigure}\hfill
	\begin{subfigure}[t]{0.49\linewidth}\centering
		\includegraphics{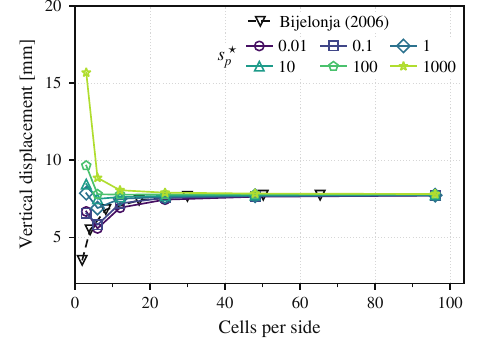}\caption{Coupled $m=1$.}
		\label{fig:linear_cooks_pressure_scale_sm01_b}
	\end{subfigure}

	\medskip
	\begin{subfigure}[t]{0.49\linewidth}\centering
		\includegraphics{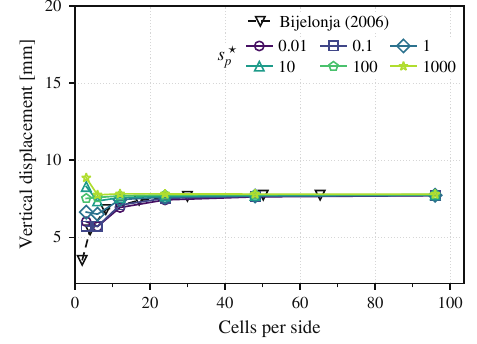}\caption{Coupled $m=2$.}
		\label{fig:linear_cooks_pressure_scale_sm01_c}
	\end{subfigure}\hfill
	\begin{subfigure}[t]{0.49\linewidth}\centering
		\includegraphics{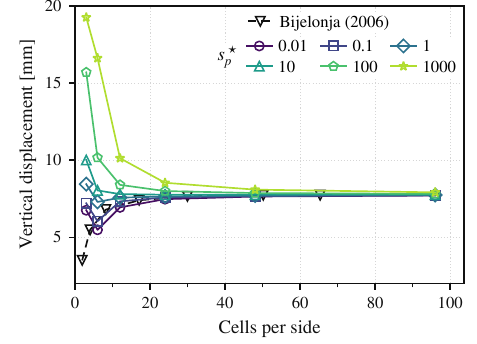}\caption{Rhie--Chow.}
		\label{fig:linear_cooks_pressure_scale_sm01_d}
	\end{subfigure}
	
	\caption{Pressure-coefficient sensitivity for linear Cook's membrane at $s_{\mathrm{m}}=0.1$. The legend values denote $s_p^\star=~0.01,0.1,1,10,100,1000$. The published benchmark results of \citet{Bijelonja2006} are included for comparison. The same Cartesian reference normalisation as in Figure~\ref{fig:linear_cooks_pressure_scale} is used.}
		\label{fig:linear_cooks_pressure_scale_sm01}
\end{figure}

This appendix presents the structured Cook's membrane results at $s_{\mathrm{m}}=0.1$ corresponding to the principal $s_{\mathrm{m}}=1$ comparisons in Sections~\ref{sec:linear_cooks_refinement} and~\ref{sec:linear_cooks_scale_factor}. Figure~\ref{fig:linear_cooks_refinement_sm01} repeats the mesh-refinement and cost--error comparison of Figure~\ref{fig:linear_cooks_refinement}, and Figure~\ref{fig:linear_cooks_pressure_scale_sm01} repeats the pressure-coefficient study of Figure~\ref{fig:linear_cooks_pressure_scale}. The mesh sequence and pressure-normalisation convention are unchanged.

Compared with $s_{\mathrm{m}}=1$, the reduced momentum coefficient changes the coarse-mesh displacement and its sensitivity to the pressure coefficient. The changes differ between operators, as discussed in Section~\ref{sec:linear_cooks_scale_factor}. The two momentum settings establish this dependence without identifying an optimal parameter pair.

\end{document}